\documentclass{article}

\usepackage{graphicx}
\usepackage{fullpage}
\usepackage{amsmath}
\usepackage{amsthm}
\usepackage{amssymb}
\usepackage{xcolor}
\usepackage{float}
\usepackage{algorithm}
\usepackage[colorlinks,linkcolor=blue, citecolor=blue]{hyperref}
\usepackage{threeparttable}
\usepackage{algpseudocode}
\usepackage{geometry}
\usepackage{array}
\usepackage{booktabs}
\usepackage{cite}
\usepackage{multirow}
\usepackage{enumitem}
\usepackage{subcaption}
\usepackage[capitalise]{cleveref}

\crefname{subsection}{Subsection}{Subsections}
\crefname{assumption}{Assumption}{Assumptions}
\Crefname{assumption}{Assumption}{Assumptions}
\crefname{condition}{Condition}{Conditions}
\Crefname{condition}{Condition}{Conditions}
\usepackage{abs}
\usepackage{bm}

\makeatletter
\def\theHALG@line{\arabic{algorithm}.\arabic{ALG@line}}
\makeatother

\newtheorem{theorem}{Theorem}[section]
\newtheorem{lemma}{Lemma}[section]
\newtheorem{assumption}{Assumption}[section]

\newtheorem{corollary}{Corollary}[section]
\newtheorem{remark}{Remark}[section]

\newcommand{\papertitle}{Adaptive Sampling Gradient Tracking Algorithms for Decentralized Stochastic Optimization}

\newcommand{\paperauthora}{Albert S. Berahas}
\newcommand{\paperauthoraaffiliation}{Department of Industrial and Operations Engineering, University of Michigan}
\newcommand{\paperauthoraemail}{albertberahas@gmail.com}
\newcommand{\paperauthorb}{Raghu Bollapragada}
\newcommand{\paperauthorbaffiliation}{Operations Research and Industrial Engineering Graduate Program, The University of Texas at Austin}
\newcommand{\paperauthorbemail}{raghu.bollapragada@utexas.edu}
\newcommand{\paperauthorc}{Wei Wang}

\newcommand{\paperauthorcemail}{weiw@utexas.edu}

\begin{document}
\title{\papertitle}

\author{\paperauthora\footnotemark[1]
    \and \paperauthorb\footnotemark[2]\ \footnotemark[3]
    \and \paperauthorc\footnotemark[2]}

\maketitle

\renewcommand{\thefootnote}{\fnsymbol{footnote}}
\footnotetext[1]{\paperauthoraaffiliation. (\href{mailto:\paperauthoraemail}{\nolinkurl{\paperauthoraemail}})}
\footnotetext[2]{\paperauthorbaffiliation. (\href{mailto:\paperauthorbemail}{\nolinkurl{\paperauthorbemail}}, \href{mailto:\paperauthorcemail}{\nolinkurl{\paperauthorcemail}})}
\footnotetext[3]{Corresponding author.}
\renewcommand{\thefootnote}{\arabic{footnote}}

\begin{abstract}
{In decentralized stochastic optimization over networks, each node has access only to a local stochastic objective function, and the nodes collectively minimize the global objective through local computations and information exchange (communication) with their neighbors. Specifically, we consider problems in which the local objective functions are expectations of stochastic functions. Gradient tracking methods have emerged as a popular class of algorithms for solving decentralized optimization problems due to their strong theoretical guarantees and robust empirical performance.
While their efficiency depends critically on balancing the costs of
computation and communication, existing stochastic gradient tracking methods typically offer limited flexibility in
managing this trade-off and either converge only to a neighborhood of the solution or converge to the solution at a slower rate than their deterministic counterparts. In this work, we propose a stochastic randomized gradient tracking framework that introduces flexibility through randomized communication and incorporates novel adaptive sampling conditions based on gradient tracking vectors to control the accuracy of local stochastic gradient estimates.
For strongly convex objectives, we establish linear convergence in expectation to the solution. Furthermore, we show that the proposed framework achieves an optimal computational complexity of $\mathcal{O}(1/\varepsilon)$ in terms of stochastic gradient evaluations and an optimal expected communication complexity of $\mathcal{O}(\log(1/\varepsilon))$ for obtaining an $\varepsilon$-accurate solution. Finally, numerical experiments on quadratic and binary classification logistic regression problems demonstrate the efficiency and effectiveness of the proposed framework.
}
\end{abstract}

\section{Introduction}\label{sec:introduction}
In this paper, we consider network-based decentralized stochastic optimization problems, where the goal is to minimize a global finite-sum objective whose component functions are expectations of stochastic functions available only locally at individual agents (nodes). Due to data storage, privacy, and communication limitations, it is often desirable to solve these problems without collecting all local information at a central node. Instead, nodes communicate with one another over the network, exchanging information only along its edges (i.e., between neighboring nodes). Such problems arise in many application areas, including sensor networks \cite{predd2007distributed, lopes2023distributed}, signal processing \cite{chen2015learning1,bazerque2009distributed}, multi-agent coordination \cite{cao2012overview,zhou2011multirobot}, and machine learning \cite{forero2010consensus,tsianos2012consensus}, as well as in related federated learning settings \cite{mcmahan2017communication,karimireddy2020scaffold,mitra2021linear,mishchenko2022proxskip}.

Gradient tracking methods have emerged as a popular class of algorithms for decentralized optimization due to their strong theoretical guarantees and robust empirical performance. These methods
involve two primary operations: (1) local computation at each node and (2) communication of local information with neighboring nodes. The
relative costs of these
operations can vary significantly across applications, motivating algorithmic frameworks that
allow flexibility in
balancing communication and computation
\cite{berahas2023balancing,berahas2023flexible}. In particular, randomized gradient tracking frameworks allow communication to be performed probabilistically, providing a mechanism to balance these two operations.
However, these frameworks
have primarily been developed for deterministic decentralized optimization and assume access to exact local gradients.

In stochastic settings, computing exact local gradients can be prohibitively expensive or impractical. Stochastic gradient tracking methods overcome this limitation by employing stochastic gradients to approximate the local gradients \cite{pu2021distributed}. However, the use of stochastic gradient approximations can affect the convergence properties of these methods: they may either converge only to a neighborhood of the solution at a rate comparable to that of their deterministic counterparts or converge to the solution at a slower rate. Specifically, the accuracy of these approximations affects convergence and, consequently, the computational and communication complexities of the algorithms.

In centralized settings, adaptive sampling methods have been proposed as an alternative to standard stochastic gradient approximations, in which the accuracy of the approximations is controlled dynamically based on information available from the current algorithmic iterates \cite{byrd2012sample,adaptivesamRaghu}. The underlying principle of these approaches is that less accurate approximations may suffice when the iterates are far from the solution, whereas their accuracy should improve as the iterates approach the solution. Such approaches overcome the limitations of stochastic approximation methods with uncontrolled accuracy and achieve theoretical convergence properties similar to those of their deterministic counterparts, while retaining computational costs comparable to those of standard stochastic approximation methods \cite{bollapragada2026convergence}. However, extending these approaches directly to decentralized settings is challenging, primarily because the information required to control the sampling accuracy is distributed across the network.

In this work, we propose an adaptive sampling-based stochastic randomized gradient tracking framework (\texttt{Ada-SRGTA}) for stochastic decentralized optimization, which incorporates randomized communication steps to provide flexibility in balancing communication and computation. We develop novel adaptive sampling conditions based on gradient tracking vectors to control the accuracy of local stochastic gradient estimates and establish theoretical convergence guarantees comparable to those of deterministic counterparts, albeit in expectation. Furthermore, we establish optimal computation and expected communication complexity bounds for the proposed framework and demonstrate its empirical performance through numerical experiments.

\subsection{Literature Review}\label{sec:literature}

We briefly review three lines of research related to our work: deterministic decentralized optimization, stochastic decentralized optimization, and adaptive sampling for stochastic optimization.

\paragraph{Deterministic decentralized optimization.}
Several classes of methods have been developed for solving decentralized optimization problems, with early works focusing on distributed gradient and subgradient methods that combine local gradient computations with consensus steps \cite{nedic2009distributed}. Gradient tracking methods, including EXTRA \cite{shi2015extra}, DIGing \cite{nedic2017achieving}, Aug-DGM \cite{xu2015augmented}, and ATC-DIGing \cite{nedic2017geometrically}, improve upon this behavior by introducing an additional auxiliary local variable at each node to track global gradient information. With constant step sizes, these methods achieve linear convergence for smooth strongly convex objectives. They have also been extended to directed and time-varying networks, as well as nonconvex objectives \cite{dilorenzo2016next,pu2020push,nedic2023abpushpull,sun2022distributed, scutari2019distributed}. More recently, Berahas et al. \cite{berahas2023balancing} developed a unified gradient tracking framework that accommodates different communication strategies and multiple communication and computation steps. This framework was subsequently extended to randomized communication in \cite{berahas2023flexible}. We adapt this framework to stochastic settings.

\paragraph{Stochastic decentralized optimization.}
Stochastic variants of classical deterministic decentralized algorithms, which incorporate stochastic estimates of the local gradients, have also been developed. Early works studied stochastic subgradient and related distributed methods under constraints, asynchronous updates, and different network assumptions \cite{ram2010distributed,srivastava2011distributed,bianchi2013convergence,nedic2016stochastic}. Stochastic variants of gradient tracking methods have also been developed, including distributed stochastic gradient tracking \cite{pu2021distributed,koloskova2021analysis}, S-AB for directed networks \cite{xin2019sab}, IC-GT for inexact communications \cite{Shah2025Inexact}, D-GET \cite{sun2020dget} for nonconvex objectives, and SAB-TV \cite{nguyen2023sabtv} for time-varying networks. For smooth strongly convex objectives over undirected networks, these methods generally achieve either linear convergence to a neighborhood of the solution or sublinear convergence to the exact solution. In the finite-sum setting, variance reduction techniques have been employed to achieve linear convergence to the solution \cite{MokhtariRibeiro2015DSA, xin2020gtsaga}. In this work, we consider the more general setting in which local objectives are expectations of stochastic functions and incorporate adaptive sampling-based variance reduction techniques to achieve optimal theoretical guarantees.

\paragraph{Adaptive sampling.}
Adaptive sampling methods that control the accuracy of stochastic approximations through the sample sizes used to construct them are well studied in centralized settings. Predetermined sample size schedules with different growth rates have been proposed for various problem classes, including convex, strongly convex, and nonconvex problems, to achieve optimal theoretical guarantees \cite{friedlander2012hybrid,pasupathy2018sampling}. Alternatively, statistical test-based sampling schemes use information from the algorithmic iterates to determine the sample sizes, automatically adapting the sampling rates to different problem settings and achieving optimal theoretical guarantees \cite{byrd2012sample,bollapragada2018progressive,adaptivesamRaghu,cartis2018global,bollapragada2026convergence,hashemi2014sampling}. While practical implementations of these schemes rely on approximations of the statistical tests, they have demonstrated superior and robust empirical performance compared with predetermined sampling schedules. These methods have also been extended to second-order methods \cite{olearyroseberry2026hessian,berahas2026negative,bollapragada2018progressive,bollapragada2019exact}, constrained settings \cite{xie2024constrained,bollapragada2026convergence,bollapragada2023augmented,berahas2022adaptiveSQP}, and derivative-free settings \cite{bollapragada2023adaptive,bollapragada2025derivative,shashaani2018astrodf}.

However, adaptive sampling methods have rarely been explored in decentralized settings. The works most closely related to ours are those of Lei et al. \cite{lei2020communication,lei2022variable}, who proposed stochastic gradient tracking methods with predetermined increasing sample size schedules and established optimal theoretical properties. These methods, however, do not accommodate different communication strategies or provide flexibility in balancing communication and computation. More importantly, their sampling schemes are not adaptive and instead employ uniform sample size growth rates across all local nodes. Such schemes do not account for differences in local algorithmic information and can therefore lead to inefficiencies, as demonstrated in our numerical experiments. In this work, we develop novel adaptive sampling schemes that tailor the sample size updates to algorithmic information available at each local node and incorporate them into flexible gradient tracking methods.

\subsection{Contributions}\label{sec:contributions}

The main contributions of this work can be summarized as follows.

\begin{enumerate}
    \item We propose \texttt{Ada-SRGTA}, a stochastic randomized gradient tracking framework with adaptive sampling. It builds on the \texttt{RGTA} framework introduced in \cite{berahas2023flexible} and retains the flexibility to control both the number of communication steps and the probability of communication. We develop novel adaptive conditions based on gradient tracking vectors and additional relaxation sequences to control the accuracy of local stochastic gradient approximations at each node. These relaxation sequences allow the conditions to encompass existing and new sampling schemes, including \emph{fixed} sampling, in which sample sizes remain constant; \emph{dynamic} sampling, in which sample sizes increase at geometric growth rates; and \emph{adaptive} sampling, in which sample sizes are adjusted based on local algorithmic information. Furthermore, this framework recovers the iterate update structures of several popular stochastic gradient tracking methods as special cases in \cref{tab:srgta_specializations}, including \texttt{Ada-SRGTA-1}~\cite{li2019s-diging,sun2020dget}, \texttt{Ada-SRGTA-2}~\cite{pu2021distributed}, and \texttt{Ada-SRGTA-3}~\cite{fainman2025Aug-DGM}.

    \item We establish linear convergence to a neighborhood of the solution for fixed accuracy settings, obtained by choosing constant relaxation sequences, and linear convergence to the solution for geometrically decreasing relaxation sequences, for smooth strongly convex objectives (see \cref{thm:lin_conv}). Our unified convergence analysis also allows for a direct theoretical comparison of the three specializations in \cref{tab:srgta_specializations} and establishes the theoretical advantages of \texttt{Ada-SRGTA-3} over the \texttt{Ada-SRGTA-1} and \texttt{Ada-SRGTA-2} variants. Furthermore, for geometrically decreasing relaxation sequences in our adaptive sampling conditions, we establish an iteration complexity of $\mathcal{O}(\log(1/\varepsilon))$, an expected communication complexity of $\mathcal{O}(\log(1/\varepsilon))$, and a stochastic gradient evaluation complexity of $\mathcal{O}(1/\varepsilon)$ for attaining an $\varepsilon$-accurate solution (see \cref{thm:complexity_results}). These results improve upon existing guarantees for standard stochastic gradient tracking methods, which either achieve convergence only to a neighborhood of the solution with similar complexity bounds (but only for sufficiently large $\varepsilon$), or achieve convergence to the solution with a weaker communication complexity of $\mathcal{O}(1/\varepsilon)$.

    \item We demonstrate the empirical performance of the \texttt{Ada-SRGTA} framework on quadratic and binary classification logistic regression problems. Our numerical experiments illustrate the benefits of adaptive sampling over other sampling strategies across different problem and network settings. We also demonstrate the benefits of the framework's flexibility and the robustness of the proposed adaptive sampling approaches through sensitivity analyses with respect to communication and adaptive sampling parameters.
\end{enumerate}

\subsection{Paper Organization}\label{sec:organization}
The remainder of the paper is organized as follows. In
\cref{sec:methods}, we describe the problem formulation and the proposed
algorithmic framework, while in \cref{sec:theory} we provide the convergence
and complexity analysis. In \cref{sec:practical}, we present the practical
implementation of the proposed algorithmic framework. Numerical experiments
are presented in \cref{sec:num_exp}, and finally, we present the concluding
remarks in \cref{sec:conclusion}.

\section{Problem Formulation and Algorithmic Framework}\label{sec:methods}
In this section, we first formulate the stochastic decentralized optimization problem and introduce the preliminary assumptions and notation used throughout the paper (\cref{sec:formulation}). We then develop the stochastic randomized gradient tracking framework by incorporating stochastic gradient estimators into the randomized gradient tracking algorithm introduced in \cite{berahas2023flexible} (\cref{sec:stochastic_tracking}). Next, we present an adaptive sampling strategy to control the accuracy of the stochastic gradient estimates
(\cref{sec:adaptive}). Finally, we combine the stochastic randomized gradient tracking framework with the adaptive sampling strategy to present the proposed algorithm (\cref{sec:proposed_algorithm}).
\subsection{Stochastic Decentralized Optimization Problem} \label{sec:formulation}

We consider the stochastic decentralized optimization problem of the form
\begin{equation}
\label{eq:stochastic_objective}
    \min_{x \in \mathbb{R}^d} \phi(x)
    := \frac{1}{n} \sum_{i=1}^{n} f_i(x),
    \qquad
    f_i(x):= \Embb_{\xi_i}[F_i(x,\xi_i)],
\end{equation}
where $n$ denotes the number of agents (nodes) in the network, $x\in\mathbb{R}^d$ is the decision variable, $\phi:\mathbb{R}^d\rightarrow\mathbb{R}$ is the global objective function, and $f_i:\mathbb{R}^d\rightarrow\mathbb{R}$ is the local objective function available only at node $i$. The function $f_i$ is defined as the expectation of the stochastic function $F_i:\mathbb{R}^d\times\Xi_i\rightarrow\mathbb{R}$ with respect to the random variable $\xi_i$, with associated probability space $(\Xi_i,\Omega_i,\mathcal{P}_i)$. Here, $\Embb_{\xi_i}[\cdot]$ denotes the expectation taken with respect to $\mathcal{P}_i$.

For any connected network $\mathcal{G}=(\mathcal{V},\mathcal{E})$, where $\mathcal{V}=\{1,\ldots,n\}$ is the set of nodes and $\mathcal{E}$ is the set of edges,
\eqref{eq:stochastic_objective} can be reformulated as a consensus optimization problem. Specifically, each node $i$ maintains a local copy $x_i\in\mathbb{R}^d$ of the decision variable $x$, and consensus among the local copies is enforced through constraints defined by the communication network. The resulting formulation is given by
\begin{equation}\label{eq:consensus_problem}
\begin{aligned}
    \min_{x_i\in\mathbb{R}^d}\quad
    & \bm{\phi}(\xmbf)
    :=\frac{1}{n}\sum_{i=1}^n f_i(x_i),
    \qquad
    f_i(x_i):=\Embb_{\xi_i}[F_i(x_i,\xi_i)]
    \\
    \text{s.t.}\quad
    &(\Wmbf\otimes I_d)\xmbf=\xmbf,
\end{aligned}
\end{equation}
where $\bm{\phi}:\mathbb{R}^{nd}\rightarrow\mathbb{R}$,
$\xmbf$ is the concatenation of the local variables $x_i\in\mathbb{R}^d$ for $i=1,\ldots,n$,
$I_d\in\mathbb{R}^{d\times d}$ denotes the identity matrix, and $\otimes$ denotes the Kronecker product. The matrix $\Wmbf\in\mathbb{R}^{n\times n}$ is a mixing matrix that reflects the communication topology and satisfies the following standard assumption.

\begin{assumption}
\label{assump:mixing_matrix}
The mixing matrix $\Wmbf$ satisfies the following properties:
\begin{itemize}
    \item $\Wmbf$ is symmetric;
    \item $\Wmbf$ is doubly stochastic, i.e.,
    $\Wmbf1_n=1_n$ and
    $1_n^\top\Wmbf=1_n^\top$, where $1_n=[1,\ldots,1]^\top\in\mathbb{R}^n$;
    \item $w_{ii}>0$ for all $i \in \mathcal{V}$, $w_{ij}>0$ whenever $(i,j)\in\mathcal{E}$ and $i\neq j$, and $w_{ij}=0$ whenever $(i,j)\notin\mathcal{E}$ and $i\neq j$.
\end{itemize}
\end{assumption}
Thus, every node assigns a positive weight to its own iterate and communicates only with its neighbors. Since the communication graph is connected, the eigenspace of $\Wmbf$ associated with eigenvalue one is $\operatorname{span}\{1_n\}$. Consequently, $(\Wmbf\otimes I_d)\xmbf=\xmbf$ is equivalent to $x_1=x_2=\cdots=x_n$, and hence problems \eqref{eq:stochastic_objective} and \eqref{eq:consensus_problem} are equivalent.

To describe the proposed iterative algorithmic framework, we introduce the following notation. The local copies of the decision and auxiliary variables for node $ i $ at iteration $ k $ are denoted by $ x_{i,k}\in \mathbb{R}^d $ and $ y_{i,k} \in \mathbb{R}^d $, respectively. The component-wise averages of all local decision and auxiliary variables are given by
$\bar{x}_k=\frac{1}{n}\sum_{i=1}^n x_{i,k}$ and $\bar{y}_k=\frac{1}{n}\sum_{i=1}^n y_{i,k}$,
respectively. We also define $\xbb_k=1_n\otimes\bar{x}_k$ and $\ybb_k=1_n\otimes\bar{y}_k$, which correspond to $n$ copies of the average decision and auxiliary variables, respectively. Furthermore, we use boldface notation to represent the concatenated vectors of local copies as follows:
\begin{equation*}
\xmbf_k=
    \begin{bmatrix}
        x_{1,k} \\
        x_{2,k} \\
        \vdots \\
        x_{n,k}
    \end{bmatrix}\in\mathbb{R}^{nd},\qquad \ymbf_k=
    \begin{bmatrix}
    y_{1,k} \\
    y_{2,k} \\
    \vdots \\
    y_{n,k}
    \end{bmatrix} \in \mathbb{R}^{nd}, \quad \nabla \fmbf(\xmbf_{k}) =
    \begin{bmatrix}
    \nabla f_1(x_{1,k}) \\
    \nabla f_2(x_{2,k}) \\
    \vdots \\
    \nabla f_n(x_{n,k})
\end{bmatrix} \in \mathbb{R}^{nd}.
\end{equation*}
In addition, the spectral radius of a square matrix $A$ is denoted by $\rho(A)$. Throughout the paper, matrix inequalities are interpreted component-wise, and $\|\cdot\|$ denotes the Euclidean norm unless stated otherwise.

To solve \eqref{eq:consensus_problem}, we assume that, at each node $i$, we have access to a stochastic gradient estimator of the local objective function gradient.
We assume that these estimators satisfy the following standard assumptions, which are frequently employed in the analysis of algorithms for stochastic centralized and decentralized optimization \cite{lan2012optimal, Liu2026DistOptSurvery, Shah2025Inexact, pu2021distributed, kungurtsev2021decentralizedasynchronousnonconvexstochastic, youpushi2025s-ppnonconvex}.

\bassumption
\label{assump:stochastic_gradients}
At each node $i$, the stochastic gradient is unbiased for every $x \in \mathbb{R}^d$. That is,
\begin{equation*}
\Embb_{\xi_i}\bigl[\nabla F_i(x,\xi_i)\mid x\bigr]=\nabla f_i(x),
\qquad \forall i=1,\ldots,n,\quad \forall x\in\mathbb{R}^d.
\end{equation*}
Moreover, the variance of the stochastic gradient is uniformly bounded. That is, there exist constants $\upsilon_i\in[0,\infty)$, $i=1,\ldots,n$, such that
\begin{equation*}
\Embb_{\xi_i}\bigl[\|\nabla F_i(x,\xi_i)-\nabla f_i(x)\|^2\mid x\bigr]\leq\upsilon_i^2,
\qquad \forall i=1,\ldots,n,\quad \forall x\in\mathbb{R}^d.
\end{equation*}
\eassumption

\subsection{A Stochastic Randomized Gradient Tracking Algorithm Framework}
\label{sec:stochastic_tracking}
We now describe the proposed stochastic randomized gradient tracking (\texttt{SRGTA}) framework. At each iteration $k$, we construct a subsampled gradient estimator at each node $i$ using a sample set $S_{i,k}$ consisting of i.i.d. samples of $\xi_i$ drawn from $\mathcal{P}_i$:

\begin{equation}\label{def:g_i_k}
g_{i,k}:=\nabla F_{S_{i,k}}(x_{i,k})
:=\frac{1}{|S_{i,k}|}\sum_{\xi\in S_{i,k}}\nabla F_i(x_{i,k},\xi),
\qquad \forall i=1,\ldots,n.
\end{equation}
If the sample sizes $|S_{i,k}|$ are determined before the corresponding sample sets are drawn, then \cref{assump:stochastic_gradients} implies that the subsampled gradient estimators are unbiased.

Let $\gmbf_k=\left[g_{1,k}^{\top},g_{2,k}^{\top},\ldots,g_{n,k}^{\top}\right]^{\top}\in\mathbb R^{nd}$ denote the stacked stochastic gradient estimators. We then consider the following generalized stochastic gradient tracking iteration, obtained by replacing the deterministic gradients of the local objective functions with the subsampled gradient estimators in the algorithmic framework proposed in \cite{berahas2023flexible}:
\begin{equation}\label{eq:stochastic_tracking_update}
\begin{aligned}
    \xmbf_{k+1}&=\Zmbf_1\xmbf_k-\alpha\Zmbf_2\ymbf_k,\\
    \ymbf_{k+1}&=\Zmbf_3\ymbf_k+\Zmbf_4(\gmbf_{k+1}-\gmbf_k),
\end{aligned}
\end{equation}
where $\alpha>0$ is the step size and $\Zmbf_\ell:=\Wmbf_\ell\otimes I_d\in\mathbb{R}^{nd\times nd}$ for $\ell=1,2,3,4$, with communication matrices $\Wmbf_\ell\in\mathbb{R}^{n\times n}$ \cite{berahas2023balancing,berahas2023flexible}. Each communication matrix is symmetric and doubly stochastic and represents the communication topology while satisfying a relaxed version of \cref{assump:mixing_matrix}, in which $w_{ij}\geq0$ is allowed whenever $(i,j)\in\mathcal{E}$, rather than requiring $w_{ij}>0$. Thus, the communication matrices may represent communication over subsets of the edges in $\mathcal{E}$.

We next incorporate the randomized communication mechanism proposed in \cite{berahas2023flexible}.
Let $\{\omega_k\}_{k\geq0}$ be a sequence of independent Bernoulli random variables satisfying
\begin{equation*}
\Pmbb(\omega_k=1)=p,\qquad p\in(0,1].
\end{equation*}
When $\omega_k=1$, the method performs $n_c\geq1$ communication steps and updates the iterates according to
\begin{equation}\label{eq:communication_update}
\begin{aligned}
    \xmbf_{k+1}&=\Zmbf_1^{n_c}\xmbf_k-\alpha\Zmbf_2^{n_c}\ymbf_k,\\
    \ymbf_{k+1}&=\Zmbf_3^{n_c}\ymbf_k+\Zmbf_4^{n_c}(\gmbf_{k+1}-\gmbf_k).
\end{aligned}
\end{equation}
Here, $\Zmbf_i^{n_c}=\Wmbf_i^{n_c}\otimes I_d$ for $i=1,2,3,4$ corresponds to performing $n_c$ communication steps.
When $\omega_k=0$, no communication is performed, and each node updates its variables locally according to
\begin{equation}\label{eq:local_update}
\begin{aligned}
    \xmbf_{k+1}&=\xmbf_k-\alpha\ymbf_k,\\
    \ymbf_{k+1}&=\ymbf_k+(\gmbf_{k+1}-\gmbf_k).
\end{aligned}
\end{equation}
Thus, at each iteration, the framework performs $n_c$ communication steps with probability $p$ and no communication with probability $1-p$. The parameters $p$ and $n_c$ therefore provide direct control over the communication effort. We refer to the resulting algorithmic framework as \texttt{SRGTA}. Several stochastic gradient tracking methods can be recovered from this framework through different choices of the communication matrices. These special cases are summarized in \cref{tab:srgta_specializations}.

\begin{table}[H]
\centering
\begin{threeparttable}
\caption{Special cases of the Stochastic Randomized Gradient Tracking Algorithmic Framework (\texttt{SRGTA}). Here $\Wmbf\in\mathbb{R}^{n\times n}$ is a mixing matrix.}
\label{tab:srgta_specializations}
\begin{tabular}{@{}l*{4}{>{\centering\arraybackslash}p{0.72cm}}l@{}}
\toprule
\multirow{2}{*}{Method}
& \multicolumn{4}{c}{Communication Matrices}
& Related algorithms in literature
\\
\cmidrule(lr){2-5}
& $\Wmbf_1$ & $\Wmbf_2$ & $\Wmbf_3$ & $\Wmbf_4$
& ($n_c=1$, $p=1$)
\\
\midrule
\texttt{SRGTA-1}
& $\Wmbf$ & $I_n$ & $\Wmbf$ & $I_n$
& S-DIGing~\cite{li2019s-diging}, D-GET~\cite{sun2020dget}
\\
\texttt{SRGTA-2}
& $\Wmbf$ & $\Wmbf$ & $\Wmbf$ & $I_n$
& DSGT~\cite{pu2021distributed}
\\
\texttt{SRGTA-3}
& $\Wmbf$ & $\Wmbf$ & $\Wmbf$ & $\Wmbf$
& Stochastic Aug-DGM (fixed $\Wmbf$)~\cite{fainman2025Aug-DGM}
\\
\bottomrule
\end{tabular}

\vspace{8pt}
\begin{tablenotes}[flushleft]
\footnotesize
\item[]Note. The stochastic Aug-DGM method~\cite{fainman2025Aug-DGM} allows periodic, time-varying mixing matrices for achieving finite-time consensus. \texttt{SRGTA-3} recovers its fixed-matrix update structure but does not capture the general finite-time consensus mechanism.
\end{tablenotes}
\end{threeparttable}
\end{table}

We next incorporate adaptive sampling conditions into the \texttt{SRGTA} framework to control the accuracy of the stochastic gradient estimates. To derive these adaptive sampling conditions and analyze the theoretical properties of the resulting framework, we introduce filtrations that distinguish the randomness arising from the randomized communication mechanism and the stochastic gradient sampling. Let $\mathcal{S}_k:=\left(S_{1,k},\ldots,S_{n,k}\right)$ denote the collection of sample sets across all nodes at iteration $k\geq0$. We define the initial filtrations as $\mathcal{F}_{-\frac{1}{2}} = \sigma({\xmbf_0})$ and $\mathcal{F}_{0} = \sigma(\xmbf_0, \mathcal{S}_0)$, and for $k\geq0$, define $\mathcal{F}_{k+\frac12}:= \sigma\left(
\xmbf_0,\mathcal{S}_0,\omega_0,\mathcal{S}_1,\omega_1,\ldots,\mathcal{S}_k,\omega_k\right)$ and $\mathcal{F}_{k+1}:=\sigma\left(\xmbf_0,\mathcal{S}_0,\omega_0,\mathcal{S}_1,\ldots,\omega_k,\mathcal{S}_{k+1}\right)$. Thus, the filtrations satisfy $\mathcal{F}_{-\frac12}\subseteq\mathcal{F}_0\subseteq\cdots\subseteq\mathcal{F}_k\subseteq\mathcal{F}_{k+\frac12}$, and, for any $k\geq0$, the iterates $(\{\xmbf_t,\ymbf_t\}_{t=0}^k)$ are $\mathcal{F}_k$-measurable and $(\{\xmbf_t,\ymbf_t\}_{t=0}^k,\xmbf_{k+1})$ are $\mathcal{F}_{k+\frac12}$-measurable.
The associated conditional expectations are denoted by
\begin{equation}\label{def:conditional_expectations}
\begin{aligned}
    \Embb_{-\frac{1}{2}}[\cdot] :=\Embb_{\mathcal{S}_{0}}[\cdot]
    &=\Embb[\cdot\mid\mathcal{F}_{-\frac{1}{2}}],\\
    \Embb_{k}[\cdot] :=\Embb_{\omega_k}[\cdot]
    =\Embb[\cdot\mid\mathcal{F}_k], \qquad
    &\Embb_{k+\frac{1}{2}}[\cdot] := \Embb_{\mathcal{S}_{k+1}}[\cdot]
    = \Embb\left[\cdot\,\middle|\,\mathcal{F}_{k+\frac{1}{2}}\right], \qquad \forall k\geq0,
\end{aligned}
\end{equation}
where $\Embb_k[\cdot]$ denotes conditional expectation over the randomized communication decision $\omega_k$ given $\mathcal{F}_k$
and $\Embb_{k+\frac12}[\cdot]$ denotes conditional expectation over the stochastic gradient sampling represented by $\mathcal{S}_{k+1}$ given $\mathcal{F}_{k+\frac12}$. Thus, this notation distinguishes the two sources of randomness in the proposed framework. In particular, conditioning on $\mathcal{F}_k$ precedes the realization of $\omega_k$, while conditioning on $\mathcal{F}_{k+\frac12}$ additionally reveals $\omega_k$.

Unless a conditional expectation is explicitly specified, $\Embb[\cdot]$ denotes expectation with respect to all sources of randomness. By the tower property, for any integrable random variable $Z$,
\begin{align}
\Embb[Z] = \Embb\left[\Embb[Z\mid\mathcal{F}_k]\right]
= \Embb\left[\Embb_k[Z]\right]
= \Embb\left[\Embb_k\left[\Embb_{k+\frac12}[Z]\right]\right].
\label{eq:tower_property}
\end{align}

\subsection{Adaptive Sampling}
\label{sec:adaptive}

We now describe the adaptive sampling mechanism used to control the accuracy of the stochastic gradient estimates. The main idea is to impose a condition on the stochastic gradient error relative to the magnitude of the gradient tracking variables, thereby obtaining convergence guarantees analogous to those of deterministic methods, albeit in expectation. We first state the proposed adaptive sampling condition.

\bcondition
\label{cond:relaxed_norm_test}
For the initial iterate, the gradient estimate $\gmbf_0$ is chosen such that
\begin{equation}\label{eq:initial_adaptive_condition}
\Embb_{-\frac12} \left[\|\gmbf_0-\nabla\fmbf(\xmbf_0)\|\right] \leq
\theta\Embb_{-\frac12}[\|\ymbf_0\|] + \gamma_0,
\end{equation}
where $\theta\in[0,1)$ and $\gamma_0\geq0$. For each $k\geq0$, the gradient estimate $\gmbf_{k+1}$
is chosen such that
\begin{equation} \label{eq:adaptive_condition}
\begin{aligned}
\Embb_{k+\frac12}\left[\|\gmbf_{k+1}-\nabla\fmbf(\xmbf_{k+1})\|\right]
&\leq \theta\min\left\{\Embb_{k+\frac12}[\|\ymbf_{k+1}\|],
    \Embb_{k+\frac12}[\|\ymbf_{k}\|]\right\} + \gamma_{k+1},
\end{aligned}
\end{equation}
where $\gamma_{k+1}\geq0$.
\econdition

\Cref{cond:relaxed_norm_test} ensures that the stochastic gradient error decreases relative to the conditional expected magnitudes of the gradient tracking variables, up to the additional upper-bounding sequence $\{\gamma_k\}$. This condition is designed to ensure that the gradient estimation error vanishes as the algorithm converges to an optimal solution and the gradient tracking variables converge to zero, thereby enabling convergence guarantees analogous to those of the deterministic counterparts. The sequence $\{\gamma_k\}$, which is specified later in the theoretical analysis, provides an additional degree of flexibility that can be exploited to improve sampling efficiency. Since $\ymbf_k$ is $\mathcal{F}_{k+\frac12}$-measurable,
$\Embb_{k+\frac12}[\|\ymbf_k\|]=\|\ymbf_k\|$.
We retain the symmetric form in \eqref{eq:adaptive_condition} for ease of exposition. We next motivate this condition and show how it can be satisfied through equivalent node-wise conditions, which in turn can be enforced by appropriately choosing the sample sizes $|S_{i,k+1}|$ at each node $i$.

Our adaptive sampling condition is inspired by the norm test used in centralized stochastic optimization \cite{byrd2012sample,bollapragada2026convergence}. In the centralized setting, a typical norm test requires the stochastic gradient error to satisfy
\begin{align}
\Embb_{k+\frac12}\left[\|\nabla\bar{\phi}_{k+1}-\nabla\phi(x_{k+1})\|^2\right]
&\leq\theta^2\|\nabla\phi(x_{k+1})\|^2,
\label{eq:centralized_norm_test}
\end{align}
where
$\nabla\bar{\phi}_{k+1}$ denotes the stochastic gradient estimator. The purpose of \eqref{eq:centralized_norm_test} is to ensure that the gradient estimation error is sufficiently small relative to the magnitude of the true gradient, thereby ensuring that the error vanishes as the iterates converge to a solution.

A direct node-wise extension of \eqref{eq:centralized_norm_test} to the decentralized setting would be
\begin{align}
\Embb_{k+\frac12}\left[\|g_{i,k+1}-\nabla f_i(x_{i,k+1})\|^2\right]
&\leq\theta^2\|\nabla f_i(x_{i,k+1})\|^2,
\qquad \forall i=1,\ldots,n.
\label{eq:local_gradient_norm_test}
\end{align}

However, this condition is not well suited to decentralized optimization because the individual local gradients do not, in general, vanish at a solution of the global problem. In particular, it is possible to have
$\sum_{i=1}^n\nabla f_i(x^*)=0$ while $\nabla f_i(x^*)\neq0$ for individual nodes at a global solution $x^*$. Consequently, the local gradient norm does not provide an appropriate measure of the desired sampling accuracy near a global solution.

Gradient tracking methods provide a natural alternative. The auxiliary variable $y_{i,k+1}$ serves as the local tracking direction and collectively tracks the global gradient. Since $y_{i,k+1}$ depends on the stochastic gradient sample $S_{i,k+1}$, it is not $\mathcal{F}_{k+\frac12}$-measurable. We therefore consider the following node-wise condition:
\begin{align}
\Embb_{k+\frac12}\left[\|g_{i,k+1}-\nabla f_i(x_{i,k+1})\|^2\right]
&\leq\theta^2\left(\Embb_{k+\frac12}[\|y_{i,k+1}\|]\right)^2,
\qquad \forall i=1,\ldots,n.
\label{eq:tracking_norm_test}
\end{align}

We slightly modify the right-hand side of this condition by using two consecutive tracking directions:
\begin{align}
\Embb_{k+\frac12}\left[\|g_{i,k+1}-\nabla f_i(x_{i,k+1})\|^2\right]
&\leq\theta^2\min\Bigl\{\bigl(\Embb_{k+\frac12}[\|y_{i,k+1}\|]\bigr)^2,
                       \bigl(\Embb_{k+\frac12}[\|y_{i,k}\|]\bigr)^2\Bigr\},
\quad \forall i=1,\ldots,n.
\label{eq:min_tracking_norm_test}
\end{align}

Condition~\eqref{eq:min_tracking_norm_test} implies condition~\eqref{eq:tracking_norm_test} and is therefore at least as stringent as \eqref{eq:tracking_norm_test}. Ideally, the right-hand side of the sampling condition would involve the global gradient $\nabla\phi$, which is not directly available at any individual node. Instead, this quantity is tracked by the auxiliary variables $y_{i,k+1}$ through the update rules in \eqref{eq:communication_update} and \eqref{eq:local_update}. The use of the minimum of two consecutive tracking directions provides a more stringent condition that accounts for the approximation of the global gradient by the local tracking variables and facilitates the establishment of the theoretical convergence results.

We further relax this condition by introducing an additional sequence $\gamma_{i,k+1}\geq0$ at each node. This relaxation avoids overly restrictive sampling requirements that may arise when the minimum of the two consecutive tracking terms on the right-hand side of \eqref{eq:min_tracking_norm_test} becomes arbitrarily small, even though the overall gradient tracking variables have not yet become sufficiently small. For all $i=1,\ldots,n$, the resulting condition is
\begin{align}
\Embb_{k+\frac12}\left[\|g_{i,k+1}-\nabla f_i(x_{i,k+1})\|^2\right]
&\leq\theta^2\min\Bigl\{\bigl(\Embb_{k+\frac12}[\|y_{i,k+1}\|]\bigr)^2,
                       \bigl(\Embb_{k+\frac12}[\|y_{i,k}\|]\bigr)^2\Bigr\}
    +\gamma_{i,k+1}^2.
\label{eq:relaxed_local_norm_test}
\end{align}

We next show that the node-wise condition \eqref{eq:relaxed_local_norm_test} is sufficient to satisfy \cref{cond:relaxed_norm_test}.

\begin{lemma}
\label{lem:sample_size_bound}
Suppose that, at each iteration $k\geq0$, the stochastic gradient estimate $\gmbf_{k+1}$ in \eqref{def:g_i_k} is constructed such that \eqref{eq:relaxed_local_norm_test} holds at each node $i$, with $\theta\in[0,1)$ and $\gamma_{i,k+1}\geq0$. If
$\sum_{i=1}^n\gamma_{i,k+1}^2\leq\gamma_{k+1}^2$
for some $\gamma_{k+1}\geq0$, then \eqref{eq:adaptive_condition} in \cref{cond:relaxed_norm_test} holds for all $k\geq0$. Furthermore, if \cref{assump:stochastic_gradients} holds, then \eqref{eq:adaptive_condition} is satisfied for all $k\geq0$ if
\begin{equation}
\label{eq:sample_size_bound}
|S_{i,k+1}|
\geq
\left\lceil
\tfrac{\upsilon_i^2}{
\theta^2\min\left\{\left(\Embb_{k+\frac12}[\|y_{i,k+1}\|]\right)^2,
\left(\Embb_{k+\frac12}[\|y_{i,k}\|]\right)^2\right\}
+\gamma_{i,k+1}^2}
\right\rceil,
\qquad \forall i=1,\ldots,n.
\end{equation}
\end{lemma}

\begin{proof}
Considering the stacked stochastic gradient estimation error, we obtain
\begin{align*}
&\Embb_{k+\frac12}\left[\|\gmbf_{k+1}-\nabla\fmbf(\xmbf_{k+1})\|\right]\\
&\quad\leq\left(\sum_{i=1}^n\Embb_{k+\frac12}
    \left[\|g_{i,k+1}-\nabla f_i(x_{i,k+1})\|^2\right]\right)^{1/2}\\
&\quad\leq\theta\left(\sum_{i=1}^n
    \min\left\{\bigl(\Embb_{k+\frac12}[\|y_{i,k+1}\|]\bigr)^2,
               \bigl(\Embb_{k+\frac12}[\|y_{i,k}\|]\bigr)^2\right\}\right)^{1/2}
    +\left(\sum_{i=1}^n\gamma_{i,k+1}^2\right)^{1/2}\\
&\quad\leq\theta\min\left\{
    \left(\sum_{i=1}^n\bigl(\Embb_{k+\frac12}[\|y_{i,k+1}\|]\bigr)^2\right)^{1/2},
    \left(\sum_{i=1}^n\bigl(\Embb_{k+\frac12}[\|y_{i,k}\|]\bigr)^2\right)^{1/2}
    \right\}+\gamma_{k+1}\\
&\quad\leq\theta\min\left\{
    \Embb_{k+\frac12}\left[\left(\sum_{i=1}^n\|y_{i,k+1}\|^2\right)^{1/2}\right],
    \Embb_{k+\frac12}\left[\left(\sum_{i=1}^n\|y_{i,k}\|^2\right)^{1/2}\right]
    \right\}+\gamma_{k+1}\\
&\quad=\theta\min\bigl\{\Embb_{k+\frac12}[\|\ymbf_{k+1}\|],
                    \Embb_{k+\frac12}[\|\ymbf_k\|]\bigr\}+\gamma_{k+1},
\end{align*}
where the first inequality follows from Jensen's inequality, the second inequality follows from \eqref{eq:relaxed_local_norm_test}, the third inequality is due to
$\sum_{i=1}^n\min\{a_i,b_i\}\leq\min\{\sum_{i=1}^n a_i,\sum_{i=1}^n b_i\}$
for any $a,b\in\mathbb{R}^n$ and
$\sum_{i=1}^n\gamma_{i,k+1}^2\leq\gamma_{k+1}^2$,
and the last inequality is due to Jensen's inequality applied to the Euclidean norm. Therefore, \eqref{eq:adaptive_condition} is satisfied.

Now, from \eqref{def:g_i_k} and \cref{assump:stochastic_gradients}, we have
\begin{align}
\Embb_{k+\frac12}\left[\|g_{i,k+1}-\nabla f_i(x_{i,k+1})\|^2\right]
&=\tfrac{\Embb_{\xi_i}\left[\|\nabla F_i(x_{i,k+1},\xi_i)-\nabla f_i(x_{i,k+1})\|^2
    \,\middle|\,x_{i,k+1}\right]}{|S_{i,k+1}|}\nonumber\\
&\leq\tfrac{\upsilon_i^2}{|S_{i,k+1}|}, \qquad \forall i=1,\ldots,n.
\label{eq:population_bound}
\end{align}
Substituting \eqref{eq:sample_size_bound} into \eqref{eq:population_bound} yields \eqref{eq:relaxed_local_norm_test}, which in turn implies \eqref{eq:adaptive_condition}.
\end{proof}

A similar sample size bound can be established for the initial iterate to satisfy \eqref{eq:initial_adaptive_condition}. We note that the sample size bound provided in \eqref{eq:sample_size_bound} from \cref{lem:sample_size_bound} is only a sufficient condition and is not necessary. Moreover, this bound can always be satisfied by choosing
$|S_{i,k+1}|=\lceil\upsilon_i^2/\gamma_{i,k+1}^2\rceil$
for all $i=1,\ldots,n$. In \cref{sec:practical}, we develop a practically implementable procedure for satisfying \cref{cond:relaxed_norm_test} using estimates of the population quantities. This approach is more efficient than using the potentially conservative sample size bounds in \eqref{eq:sample_size_bound} to determine the sample sizes.

\subsection{Proposed Algorithmic Framework: Ada-SRGTA}\label{sec:proposed_algorithm}
We now present the proposed algorithm, which incorporates the adaptive sampling strategy described in \cref{sec:adaptive} into the \texttt{SRGTA} framework, as summarized in \cref{alg:ada_srgta_theoretical}. The resulting framework is referred to as \texttt{Ada-SRGTA}. The three communication matrix specializations listed in \cref{tab:srgta_specializations} are correspondingly referred to as \texttt{Ada-SRGTA-1}, \texttt{Ada-SRGTA-2}, and \texttt{Ada-SRGTA-3}.
\begin{algorithm}[H]
\caption{\texttt{Ada-SRGTA}: Adaptive Sampling Stochastic Randomized Gradient Tracking Algorithm (Preliminary Version)}
\label{alg:ada_srgta_theoretical}
\begin{algorithmic}[1]
\Require Initial point $\xmbf_0\in\mathbb{R}^{nd}$; step size $\alpha>0$;
adaptive sampling parameters $\theta\in[0,1)$ and $\gamma_k\geq0$ for all $k$;
communication steps $n_c\geq1$; communication probability $p\in(0,1]$.

\State Construct $\gmbf_0$ using \eqref{def:g_i_k} such that \eqref{eq:initial_adaptive_condition} in \cref{cond:relaxed_norm_test} holds and set $\ymbf_0\gets\gmbf_0$.

\For{$k\gets0,1,2,\ldots$}
    \State Draw $\omega_k\sim\operatorname{Bernoulli}(p)$ ($\Pmbb(\omega_k=1)=p$).

    \If{$\omega_k=1$}
        \State $\xmbf_{k+1}\gets\Zmbf_1^{n_c}\xmbf_k-\alpha\Zmbf_2^{n_c}\ymbf_k$.
    \Else
        \State $\xmbf_{k+1}\gets\xmbf_k-\alpha\ymbf_k$.
    \EndIf

    \State Construct $\gmbf_{k+1}$ using \eqref{def:g_i_k} such that \eqref{eq:adaptive_condition} in \cref{cond:relaxed_norm_test} holds.

    \If{$\omega_k=1$}
        \State $\ymbf_{k+1}\gets\Zmbf_3^{n_c}\ymbf_k+\Zmbf_4^{n_c}(\gmbf_{k+1}-\gmbf_k)$.
    \Else
        \State $\ymbf_{k+1}\gets\ymbf_k+\gmbf_{k+1}-\gmbf_k$.
    \EndIf

\EndFor
\end{algorithmic}
\end{algorithm}

\begin{remark}\label{rmk:theoretical_algorithm}
We make the following remarks about \cref{alg:ada_srgta_theoretical}.
\begin{itemize}
    \item \textbf{Communication parameters ($n_c,p$):}
    The proposed \texttt{Ada-SRGTA} framework adapts the \texttt{RGTA} framework proposed in \cite{berahas2023flexible} to the stochastic setting considered in this paper while retaining the flexibility in the communication mechanism through the user-defined parameters $(n_c,p)$. Specifically, at each iteration, the algorithm performs either $n_c$ communication steps or no communication, with communication occurring with probability $p$. The \texttt{RGTA} framework is recovered when $\gmbf_k = \nabla \fmbf(\xmbf_k)$. The choice of the communication parameters depends on the relative costs of communication and computation, and can be optimized to minimize the overall computational cost using the complexity results established in \cref{sec:theory}.

   \item \textbf{Step size parameter ($\alpha$):}
    \Cref{alg:ada_srgta_theoretical} uses a constant step size $\alpha>0$, whose admissible range is characterized in the convergence analysis.

   \item \textbf{Adaptive sampling parameters ($\theta,\gamma_k$):}
    It is sufficient to choose the sample sizes according to the bound in \cref{lem:sample_size_bound} to satisfy the adaptive sampling condition at each iteration. We provide specific choices of these parameters in \cref{sec:theory}, which depend on the problem and network characteristics and enable linear convergence guarantees analogous to those of the deterministic counterparts (see \cref{thm:lin_conv}). In \cref{sec:practical}, we develop a practical implementation that selects the sample sizes adaptively using approximations of the relevant algorithmic quantities.

   \item \textbf{Fixed sample size methods:}
   Fixed sample size stochastic gradient tracking methods, with $|S_{i,k}|=b_i$ for all $i=1,\ldots,n$ and $k$, can be viewed as special cases of the \texttt{Ada-SRGTA} framework by setting $\theta=0$ and choosing $\gamma_{i,k}^2\geq\upsilon_i^2/b_i$ and subsequently choosing $\gamma_k$ such that $\gamma_k^2\geq\sum_{i=1}^n\gamma_{i,k}^2$. In view of \cref{assump:stochastic_gradients} and
   \cref{lem:sample_size_bound}, this choice satisfies the adaptive sampling condition in \cref{cond:relaxed_norm_test}. However, with a constant step size, fixed sample size methods generally converge only to a neighborhood of the solution (see \cref{thm:lin_conv} (i)), whereas the adaptive sampling strategy allows the stochastic gradient estimation error to decrease
   as the algorithm progresses, resulting in convergence to the solution (see \cref{thm:lin_conv} (ii)).

\end{itemize}
\end{remark}

\section{Theoretical Analysis}\label{sec:theory}
In this section, we establish the convergence and complexity properties of \cref{alg:ada_srgta_theoretical}. We begin by making the following assumptions on the objective functions for our analysis.

\bassumption
\label{assump:sc_smooth}
The global objective function $\phi : \mathbb{R}^d \to \mathbb{R}$ is $\mu$-strongly convex. Each component function $f_i : \mathbb{R}^d \to \mathbb{R}$ (for all $i \in  \{1, 2,\ldots, n\}$) has an $L$-Lipschitz continuous gradient.
That is, for all $x, x' \in \mathbb{R}^d$,
\begin{align*}
\phi(x')&\geq \phi(x)+\langle \nabla \phi(x),x'-x\rangle+\tfrac{\mu}{2}\|x'-x\|^2, \\
\|\nabla f_i(x)-\nabla f_i(x')\|&\leq L\|x-x'\|, \qquad \forall i=1,\ldots,n.
\end{align*}
\eassumption
By \cref{assump:sc_smooth}, the global minimizer of the optimization problem \eqref{eq:stochastic_objective} is unique, and we denote it by $x^*$.
For notational convenience, we define $e_{i,k}:= g_{i,k}-\nabla f_i(x_{i,k})$ to denote the error in the stochastic gradient estimate at node $i$ and iteration $k$, with $\embf_k =\left(e_{1,k}^{\top},e_{2,k}^{\top},\ldots,e_{n,k}^{\top}\right)^{\top}\in\mathbb{R}^{nd}$ denoting the stacked error. Thus,
\begin{equation}
\label{eq:sg_err}
   \embf_k = \gmbf_k-\nabla\fmbf(\xmbf_k), \qquad \forall k\geq0.
\end{equation}
Furthermore, we define
\begin{align*}
\left\|\Wmbf^{n_c}-\frac{1_n1_n^\top}{n}\right\|&= \beta^{n_c}, \qquad \left\|\Wmbf_i^{n_c}-\frac{1_n1_n^\top}{n}\right\| = \beta_i^{n_c}, \quad i=1,2,3,4,
\end{align*}
where $ \beta \in [0, 1) $ because $\Wmbf$ is a mixing matrix for a connected network, and $ \beta_i \in [0, 1] $ because $ \Wmbf_i $ for $ i = 1, 2, 3, 4 $ are symmetric, doubly stochastic matrices. Applying
these definitions to the concatenated vectors, $\Zmbf^{n_c}= \Wmbf^{n_c}\otimes I_{d}$ and $\Zmbf_i^{n_c} = \Wmbf_i^{n_c}\otimes I_{d}$ for $ i = 1, 2, 3, 4 $, we obtain
\begin{align}
\|\Zmbf^{n_c}-\Imbf\|&= \beta^{n_c}, \qquad \|\Zmbf_i^{n_c}-\Imbf\| = \beta_i^{n_c}, \quad i=1,2,3,4,
\label{eq:beta_z}
\end{align}
where $\Imbf = \frac{1_n1_n^\top}{n} \otimes I_d$.
We also define
\begin{align}
h_k&= \frac{1}{n}\sum_{i=1}^n \nabla f_i(x_{i,k}), \qquad
\bar{h}_k=\frac{1}{n}\sum_{i=1}^n \nabla f_i(\bar{x}_k)=\nabla \phi(\bar{x}_k), \qquad
\hat{h}_k=\frac{1}{n}\sum_{i=1}^n g_{i,k},
\label{eq:avg_grads}
\end{align}
where $\bar{x}_{k} = \frac{1}{n} \sum_{i=1}^n x_{i, k}$.%

By introducing the randomized communication scheme, the iterate update form in \cref{alg:ada_srgta_theoretical} can be expressed as
\begin{equation}
\label{eq:rand_update}
\begin{aligned}
\xmbf_{k+1}&= \Rmbf_1^{n_c}\xmbf_k-\alpha\Rmbf_2^{n_c}\ymbf_k, \\
\ymbf_{k+1}&= \Rmbf_3^{n_c}\ymbf_k+\Rmbf_4^{n_c}(\gmbf_{k+1}-\gmbf_k),
\end{aligned}
\end{equation}
where
$ \Rmbf_i^{n_c} = \Vmbf_i^{n_c} \otimes I_d \in \mathbb{R}^{nd \times nd} $ and $ \Vmbf_i \in \mathbb{R}^{n \times n} $, for all $ i = 1, 2, 3, 4 $, are random matrices defined as

\begin{align*}
(\Vmbf_1,\Vmbf_2,\Vmbf_3,\Vmbf_4)&= \begin{cases}
(\Wmbf_1,\Wmbf_2,\Wmbf_3,\Wmbf_4), & \text{with probability } p, \\
(I_n,I_n,I_n,I_n), & \text{with probability } 1-p.
\end{cases}
\end{align*}
Thus, these matrices are always symmetric and doubly stochastic. By \eqref{eq:beta_z} and $ \|I_{nd} - \Imbf\| = 1 $, it follows that, for all $i=1,2,3,4$,
\begin{align}
\Embb_k\left[\|\Rmbf_i^{n_c}-\Imbf\|\right]&= p\|\Zmbf_i^{n_c}-\Imbf\|+(1-p)\|I_{nd}-\Imbf\|= p\beta_i^{n_c}+(1-p).
\label{eq:rmat_norm_exp}
\end{align}
For the analysis, we also define the expected error vector
\begin{align}
r_k&= \Embb \begin{bmatrix}
\|\bar{x}_k-x^*\| \\
\|\xmbf_k-\xbb_k\| \\
\|\ymbf_k-\ybb_k\|
\end{bmatrix}, \qquad \forall k\geq0,
\label{eq:err_vec}
\end{align}
where $ x^* $ denotes the optimal solution, $ \bar{x}_k $, $ \bar{y}_k $ denote the averaged variables, and $\xbb_k$ and $\ybb_k$ denote their corresponding stacked vectors, respectively. Therefore, this error vector combines the expected optimization error with the expected consensus errors of $\xmbf_k$ and $ \ymbf_k$.

We next establish a key relationship between the error vectors at successive iterations that will be used in our convergence analysis.
\begin{lemma}
\label{lem:cond_rec}
Suppose \cref{assump:mixing_matrix,assump:stochastic_gradients,assump:sc_smooth} hold. If $\alpha\leq\frac{1}{L}$, then, for all $k\geq0$, the iterates generated by \cref{alg:ada_srgta_theoretical} satisfy
\begin{align*}
\Embb_k \begin{bmatrix}
\|\bar{x}_{k+1}-x^*\| \\
\|\xmbf_{k+1}-\xbb_{k+1}\| \\
\|\ymbf_{k+1}-\ybb_{k+1}\|
\end{bmatrix}&\leq A(n_c,p) \begin{bmatrix}
\|\bar{x}_k-x^*\| \\
\|\xmbf_k-\xbb_k\| \\
\|\ymbf_k-\ybb_k\|
\end{bmatrix}
+M_k(n_c,p,\embf),
\end{align*}
where
\begin{align}
A(n_c,p)&=
\begin{bmatrix}
1-\alpha\mu & \frac{\alpha L}{\sqrt{n}} & 0 \\
0 & \eta_1 & \alpha\eta_2 \\
\sqrt{n}\eta_4\alpha L^2 & p\beta_4^{n_c}L\|\Zmbf_1^{n_c}-I_{nd}\|+\eta_4\alpha L^2 & \eta_3+\eta_4\alpha L
\end{bmatrix},
\label{eq:cond_rec_mat} \\[1ex]
M_k(n_c,p,\embf)&=
\begin{bmatrix}
\frac{\alpha}{\sqrt{n}}\|\embf_k\| \\
0 \\
\Embb_k[\|\embf_{k+1}\|]+\eta_4(\alpha L+1)\|\embf_k\|
\end{bmatrix},
\label{eq:cond_err}
\end{align}
where $\eta_i=p\beta_i^{n_c}+(1-p)$ for all $i=1,2,3,4$, and $\embf_k$ is the error defined in \eqref{eq:sg_err}.
\end{lemma}

\bproof

Consider the average iterates $\bar{x}_k$ and $\bar{y}_k$. Using \eqref{eq:rand_update} and the fact that $\Vmbf_i\in\mathbb{R}^{n\times n}$ are doubly stochastic matrices for all $i\in\{1,2,3,4\}$, these iterates can be expressed as
\begin{align*}
\bar{x}_{k+1}&= \bar{x}_k-\alpha\bar{y}_k, \\
\bar{y}_{k+1}&= \bar{y}_k+\hat{h}_{k+1}-\hat{h}_k,
\end{align*}
where $\hat{h}_k$ is defined in \eqref{eq:avg_grads}. Telescoping the recursion for $\bar{y}_{i+1}$ from $i=0$ to $k-1$ with $\bar{y}_0=\hat{h}_0$ gives
\begin{align}
\bar{y}_k = \hat{h}_k.
\label{eq:ybar_tel}
\end{align}
We first consider the optimization error on the average iterates. Using \cref{assump:sc_smooth}, \eqref{eq:avg_grads}, and \eqref{eq:ybar_tel}, we get the following bound on the optimization error.
\begin{align}
\|\bar{x}_{k+1} - x^*\|&= \left\|\bar{x}_k - \alpha \bar{y}_k + \alpha \bar{h}_k - \alpha \bar{h}_k - x^*\right\| \nonumber \\
&\leq \left\|\bar{x}_k - \alpha \bar{h}_k - x^*\right\| + \alpha \|\bar{y}_k -\bar{h}_k\| \nonumber \\
&\leq (1 - \alpha \mu)\|\bar{x}_k - x^*\| + \alpha \|\bar{y}_k - \bar{h}_k\| \nonumber \\
&= (1 - \alpha \mu)\|\bar{x}_k - x^*\| + \alpha \|\hat{h}_k - h_k + h_k - \bar{h}_k\| \nonumber \\
&\leq (1 - \alpha \mu)\|\bar{x}_k - x^*\| + \alpha \|\hat{h}_k - h_k\| + \alpha \|h_k - \bar{h}_k \| \nonumber \\
&= (1 - \alpha \mu)\|\bar{x}_k - x^*\| + \alpha \left\|\frac{1}{n}\sum_{i=1}^n\bigl(g_{i,k}-\nabla f_i(x_{i,k})\bigr)\right\| \notag\\
&\quad + \alpha \frac{1}{n}\left\|\sum_{i=1}^n\bigl(\nabla f_i(x_{i,k})-\nabla f_i(\bar{x}_k)\bigr)\right\| \nonumber \\
&\leq (1 - \alpha \mu)\|\bar{x}_k - x^*\| + \frac{\alpha L}{n} \sum_{i=1}^n \|x_{i,k} - \bar{x}_k\| + \frac{\alpha}{n} \sum_{i=1}^n \left\|e_{i,k}\right\| \nonumber \\
&\leq (1 - \alpha \mu)\|\bar{x}_k - x^*\| + \frac{\alpha L}{\sqrt{n}} \| \xmbf_k - \xbb_k\| + \frac{\alpha}{\sqrt{n}} \|\embf_k\|,
\label{eq:opt_err_pre}
\end{align}
where the
second inequality is obtained by performing one gradient descent iteration on the global objective $\phi$ under \cref{assump:sc_smooth} at the average iterate $ \bar{x}_k $ with $ \alpha \leq \frac{1}{L}$~\cite[Theorem 2.1.14]{nesterov1998introductory},
and the last inequality is due to $ \sum_{i=1}^n \|x_{i,k} - \bar{x}_k\| \leq \sqrt{n} \|\xmbf_k - \xbb_k\|$ and $\sum_{i=1}^n \left\|e_{i,k}\right\| \leq \sqrt{n}\|\embf_k\|$.

Taking conditional expectation
in \eqref{eq:opt_err_pre} given $\Fcal_k$, and using the fact that $\bar{x}_k$, $\xmbf_k$, $\ymbf_k$, and $\embf_k$ are $\Fcal_k$-measurable, we obtain
\begin{align}
\Embb_k[\|\bar{x}_{k+1}-x^*\|]&\leq(1-\alpha\mu)\|\bar{x}_k-x^*\|+\frac{\alpha L}{\sqrt{n}}\|\xmbf_k-\xbb_k\| +\frac{\alpha}{\sqrt{n}}\|\embf_k\|.
\label{eq:opt_err_x}
\end{align}

Next, we consider the consensus error in $ \xmbf_k $. Using \eqref{eq:rand_update}, noting that $-\Imbf(\xmbf_k - \xbb_k) = 0$ and $-\Imbf(\ymbf_k - \ybb_k) = 0$, and $\Rmbf_1^{n_c} \xbb_k =  \xbb_k$ and  $\Rmbf_2^{n_c} \ybb_k =  \ybb_k$ since $\Vmbf_1$ and $\Vmbf_2$ are doubly stochastic
matrices, we obtain
\begin{align}
\|\xmbf_{k+1} - \xbb_{k+1}\|&= \|\Rmbf_1^{n_c} \xmbf_k - \alpha \Rmbf_2^{n_c} \ymbf_k - \Rmbf_1^{n_c} \xbb_k + \alpha \Rmbf_2^{n_c} \ybb_k - \Imbf(\xmbf_k - \xbb_k) + \Imbf(\ymbf_k - \ybb_k)\| \nonumber \\
&= \|(\Rmbf_1^{n_c} - \Imbf)(\xmbf_k - \xbb_k) - \alpha (\Rmbf_2^{n_c} - \Imbf)(\ymbf_k - \ybb_k)\| \nonumber \\
&\leq \|\Rmbf_1^{n_c} - \Imbf\| \|\xmbf_k - \xbb_k\| + \alpha \|\Rmbf_2^{n_c} - \Imbf\| \|\ymbf_k - \ybb_k\|.
\label{eq:pathwise_x_consensus}
\end{align}

Taking conditional expectation in \eqref{eq:pathwise_x_consensus} given $\Fcal_k$, and using the fact that $\xmbf_k$, $\xbb_k$, $\ymbf_k$, and $\ybb_k$ are $\Fcal_k$-measurable, together with \eqref{eq:rmat_norm_exp}, we obtain
\begin{align}
\Embb_k[\|\xmbf_{k+1}-\xbb_{k+1}\|]&\leq\Embb_k[\|\Rmbf_1^{n_c}-\Imbf\|]\|\xmbf_k-\xbb_k\| +\alpha\Embb_k[\|\Rmbf_2^{n_c}-\Imbf\|]\|\ymbf_k-\ybb_k\| \nonumber \\
&=\eta_1\|\xmbf_k-\xbb_k\|+\alpha\eta_2\|\ymbf_k-\ybb_k\|.
\label{eq:x_cons_err}
\end{align}
Finally, we consider the consensus error in $ \ymbf_{k}$. Using \eqref{eq:rand_update}, noting that $-\Imbf(\ymbf_k - \ybb_k) = 0$, and $\Rmbf_3^{n_c} \ybb_k =  \ybb_k$ since $\Vmbf_3$ is a doubly stochastic
matrix, we obtain
\begin{align}
\| \ymbf_{k+1} - \ybb_{k+1} \|&= \| \Rmbf_3^{n_c} \ymbf_k + \Rmbf_4^{n_c} (\gmbf_{k+1} - \gmbf_k) - \Rmbf_3^{n_c}\ybb_k - \Imbf (\gmbf_{k+1} - \gmbf_k) -\Imbf(\ymbf_k - \ybb_k)\| \nonumber\\
&\leq \| (\Rmbf_3^{n_c} - \Imbf)(\ymbf_k - \ybb_k) \| + \| (\Rmbf_4^{n_c} - \Imbf)(\gmbf_{k+1} - \gmbf_k)\| \nonumber\\
&\leq \| \Rmbf_3^{n_c} - \Imbf \| \| \ymbf_k - \ybb_k \| + \| \Rmbf_4^{n_c} - \Imbf \| \| \gmbf_{k+1} - \gmbf_k \|.
\label{eq:pathwise_y_consensus}
\end{align}
Using \eqref{eq:sg_err} and \cref{assump:sc_smooth}, the last term in \eqref{eq:pathwise_y_consensus} can be bounded as
\begin{align}
\| \gmbf_{k+1} -\gmbf_k \|&= \| \gmbf_{k+1}- \nabla\fmbf(\xmbf_{k+1}) +\nabla\fmbf(\xmbf_{k+1}) - \nabla\fmbf(\xmbf_{k}) + \nabla\fmbf(\xmbf_{k}) -\gmbf_k \| \nonumber \\
&\leq \|\embf_{k+1} \| + \| \nabla\fmbf(\xmbf_{k+1}) - \nabla\fmbf(\xmbf_{k}) \| + \|\embf_k\| \notag\\
&\leq L \| \xmbf_{k+1} - \xmbf_{k} \| + \|\embf_{k+1} \| + \|\embf_k\|.
\label{eq:gradient_estimate_difference}
\end{align}
Now, considering $\|\xmbf_{k+1}-\xmbf_k\|$, using \eqref{eq:rand_update} and noting that
$(\Rmbf_1^{n_c}-I_{nd})\xbb_k=0$, we obtain
\begin{align}
\|  \xmbf_{k+1} - \xmbf_{k} \|&= \| \Rmbf_1^{n_c} \xmbf_k - \alpha \Rmbf_2^{n_c} \ymbf_k - \xmbf_k - (\Rmbf_1^{n_c}-I_{nd})\xbb_k\| \notag\\
&= \| (\Rmbf_1^{n_c} - I_{nd})(\xmbf_k - \xbb_k) - \alpha \Rmbf_2^{n_c} \ymbf_k \| \notag\\
&\leq \| \Rmbf_1^{n_c} - I_{nd} \| \| \xmbf_k - \xbb_k \| + \alpha \| \Rmbf_2^{n_c} \| \| \ymbf_k + \ybb_k - \ybb_k \| \notag\\
&\leq \| \Rmbf_1^{n_c} - I_{nd} \| \| \xmbf_k - \xbb_k \| + \alpha \| \Rmbf_2^{n_c} \| \| \ymbf_k - \ybb_k \| + \alpha \| \Rmbf_2^{n_c} \| \| \ybb_k \|. \label{eq:iterate_difference}
\end{align}
Next, considering $ \|\ybb_k\| $, using \eqref{eq:avg_grads}, \eqref{eq:ybar_tel}, \cref{assump:sc_smooth}, and the inequalities $ \sum_{i=1}^n \|x_{i,k} - \bar{x}_k\| \leq \sqrt{n} \|\xmbf_k - \xbb_k\|$ and $\sum_{i=1}^n \left\|e_{i,k}\right\| \leq \sqrt{n}\|\embf_k\|$, and noting that $\frac{1}{n}\sum_{i=1}^n \nabla f_i(x^*)=0$ since $x^*$ is the optimal solution, we obtain
\begin{align}
\|\ybb_k\| &= \sqrt{n}\|\bar{y}_k\| = \sqrt{n}\|\hat{h}_k\| \notag\\
&= \sqrt{n} \Bigg\| \frac{1}{n} \sum_{i=1}^n g_{i,k} - \frac{1}{n} \sum_{i=1}^n \nabla f_i(x_{i,k}) + \frac{1}{n} \sum_{i=1}^n \nabla f_i(x_{i,k}) - \frac{1}{n} \sum_{i=1}^n \nabla f_i(\bar{x}_k) + \frac{1}{n} \sum_{i=1}^n \nabla  f_i(\bar{x}_k)\notag\\
    &\quad- \frac{1}{n} \sum_{i=1}^n \nabla f_i(x^*)\Bigg\|\notag\\
    &\leq  \frac{1}{\sqrt{n}} \sum_{i=1}^n \|e_{i,k} \|  + \frac{1}{\sqrt{n}} \sum_{i=1}^n \| \nabla f_i(x_{i,k}) -\nabla f_i(\bar{x}_k) \| + \frac{1}{\sqrt{n}} \sum_{i=1}^n \| \nabla f_i(\bar{x}_k) - \nabla f_i(x^*)\|\notag\\
    &\leq  \|\embf_k\| + \frac{L}{\sqrt{n}} \sum_{i=1}^{n}\| x_{i,k} - \bar{x}_k \| +  L \sqrt{n}\| \bar{x}_k - x^* \| \notag\\
&\leq  \|\embf_k\| + L \| \xmbf_k - \xbb_k \| +  L \sqrt{n}\| \bar{x}_k - x^* \|.  \label{eq:average_tracking_bound}
\end{align}
Therefore, combining \eqref{eq:pathwise_y_consensus}, \eqref{eq:gradient_estimate_difference}, \eqref{eq:iterate_difference}, and \eqref{eq:average_tracking_bound}, we obtain
\begin{align}
\| \ymbf_{k+1} - \ybb_{k+1} \|&\leq \alpha L^2 \| \Rmbf_4^{n_c} - \Imbf \| \| \Rmbf_2^{n_c} \| \sqrt{n} \| \bar{x}_k - x^* \| \notag\\
&\quad + \left(L \| \Rmbf_4^{n_c} - \Imbf \| \| \Rmbf_1^{n_c} - I_{nd} \| + \alpha L^2 \| \Rmbf_4^{n_c} - \Imbf \| \| \Rmbf_2^{n_c} \|\right) \| \xmbf_k - \xbb_k \| \notag\\
&\quad + \left(\| \Rmbf_3^{n_c} - \Imbf \| + \alpha L \| \Rmbf_4^{n_c} - \Imbf \| \| \Rmbf_2^{n_c} \|\right) \| \ymbf_k - \ybb_k \| \notag\\
&\quad + \| \Rmbf_4^{n_c} - \Imbf \| \left(\alpha L \| \Rmbf_2^{n_c} \| + 1\right) \| \embf_k \| + \| \Rmbf_4^{n_c} - \Imbf \| \| \embf_{k+1} \|.
\label{eq:y_consensus_expanded}
\end{align}
Taking conditional expectation in \eqref{eq:y_consensus_expanded} given $\Fcal_k$, and using the fact that $\xmbf_k$, $\xbb_k$, $\ymbf_k$, $\ybb_k$, and $\embf_k$ are $\Fcal_k$-measurable, we obtain
\begin{align}
\Embb_k[\|\ymbf_{k+1}-\ybb_{k+1}\|]&\leq\alpha L^2\sqrt{n}\Embb_k\left[\|\Rmbf_4^{n_c}-\Imbf\|\|\Rmbf_2^{n_c}\|\right]\|\bar{x}_k-x^*\| \nonumber\\
&\quad+\Embb_k\left[L\|\Rmbf_4^{n_c}-\Imbf\|\|\Rmbf_1^{n_c}-I_{nd}\|+\alpha L^2\|\Rmbf_4^{n_c}-\Imbf\|\|\Rmbf_2^{n_c}\|\right]\|\xmbf_k-\xbb_k\| \nonumber\\
&\quad+\Embb_k\left[\|\Rmbf_3^{n_c}-\Imbf\|+\alpha L\|\Rmbf_4^{n_c}-\Imbf\|\|\Rmbf_2^{n_c}\|\right]\|\ymbf_k-\ybb_k\| \nonumber\\
&\quad+\Embb_k\left[\|\Rmbf_4^{n_c}-\Imbf\|\left(\alpha L\|\Rmbf_2^{n_c}\|+1\right)\right]\|\embf_k\| +\Embb_k\left[\|\Rmbf_4^{n_c}-\Imbf\|\|\embf_{k+1}\|\right].
\label{eq:y_cons_half_bound}
\end{align}
Using \eqref{eq:y_cons_half_bound}, \eqref{eq:rmat_norm_exp}, and the identities
\begin{align*}
\Embb_k\left[\|\Rmbf_4^{n_c}-\Imbf\|\|\Rmbf_2^{n_c}\|\right]&=p\beta_4^{n_c}\|\Zmbf_2^{n_c}\|+(1-p)\|I_{nd}-\Imbf\|\|I_{nd}\|=\eta_4,\\
\Embb_k\left[\|\Rmbf_4^{n_c}-\Imbf\|\|\Rmbf_1^{n_c}-I_{nd}\|\right]&=p\beta_4^{n_c}\|\Zmbf_1^{n_c}-I_{nd}\| + (1-p)\|I_{nd}-\Imbf\|\|I_{nd} - I_{nd}\| = p\beta_4^{n_c}\|\Zmbf_1^{n_c}-I_{nd}\|,
\end{align*}
where we use $\|I_{nd}-\Imbf\|=\|I_{nd}\|=1$ and
$\|\Zmbf_2^{n_c}\|=1$ since $\Wmbf_2$ is doubly stochastic, together with the fact that
$\|\Rmbf_4^{n_c}-\Imbf\|\leq1$, we obtain
\begin{align}
\Embb_k[\|\ymbf_{k+1}-\ybb_{k+1}\|]&\leq\alpha L^2\eta_4\sqrt{n}\|\bar{x}_k-x^*\| +\left(p\beta_4^{n_c}L\|\Zmbf_1^{n_c}-I_{nd}\|+\alpha L^2\eta_4\right)\|\xmbf_k-\xbb_k\| \nonumber\\
&\quad+(\eta_3+\alpha L\eta_4)\|\ymbf_k-\ybb_k\| +\eta_4(\alpha L+1)\|\embf_k\| +\Embb_k\left[\|\Rmbf_4^{n_c}-\Imbf\|\|\embf_{k+1}\|\right] \nonumber\\
&\leq\alpha L^2\eta_4\sqrt{n}\|\bar{x}_k-x^*\| +\left(p\beta_4^{n_c}L\|\Zmbf_1^{n_c}-I_{nd}\|+\alpha L^2\eta_4\right)\|\xmbf_k-\xbb_k\| \nonumber\\
&\quad+(\eta_3+\alpha L\eta_4)\|\ymbf_k-\ybb_k\| +\eta_4(\alpha L+1)\|\embf_k\|+\Embb_k[\|\embf_{k+1}\|].
\label{eq:y_cons_err}
\end{align}

Combining \eqref{eq:opt_err_x},
\eqref{eq:x_cons_err}, and \eqref{eq:y_cons_err}
yields the desired result.%
\eproof
\Cref{lem:cond_rec} leaves the stochastic gradient errors $\embf_k$ and $\embf_{k+1}$ explicit. We next use \cref{cond:relaxed_norm_test} to bound these errors and derive a recurrence for the full expected error vector $r_k$.
\begin{lemma}
\label{lem:err_rec}
Suppose \cref{assump:mixing_matrix,assump:stochastic_gradients,assump:sc_smooth} hold, and the stochastic gradient estimation error satisfies \cref{cond:relaxed_norm_test} with $\theta\in[0,1)$ and $\gamma_k\geq0$. For $r_k$ defined in \eqref{eq:err_vec}, if $\alpha\leq\frac{1}{L}$, then, for all $k\geq0$, the iterates generated by \cref{alg:ada_srgta_theoretical} satisfy
\begin{align}
r_{k+1} \leq P(n_c,p,\theta) r_k + Q_k(n_c,p,\theta,\gamma),
\label{eq:rk_rec}
\end{align}
where
\begin{align}
P(n_c,p,\theta) &= \begin{bmatrix}
1 - \alpha \mu + \frac{ \alpha\theta L }{1-\theta}  & \frac{\alpha L}{\sqrt{n}(1-\theta) } & \frac{\alpha \theta}{\sqrt{n}(1-\theta) } \\
0 & \eta_1 & \alpha \eta_2 \\
\sqrt{n}L\hat{\eta}_4
    & Lp\beta_4^{n_c}\|\Zmbf_1^{n_c}-I_{nd}\| + L\hat{\eta}_4
    & \eta_3+\hat{\eta}_4
\end{bmatrix}, \label{eq:p_mat}\\[1ex]
Q_k(n_c,p,\theta,\gamma)&=
\begin{bmatrix}
\displaystyle \tfrac{\alpha}{\sqrt{n}(1-\theta)}\gamma_k \\[1ex]
0 \\[1ex]
\displaystyle \tfrac{\theta+\eta_4(\alpha L+1)}{1-\theta}\gamma_k +\gamma_{k+1}
\end{bmatrix},
\label{eq:q_vec}
\end{align}
where $\eta_i = p \beta_i^{n_c} + (1 - p)$ for all $i = 1, 2, 3, 4$, and $\hat{\eta}_4 = \frac{\eta_4\alpha L+(1+\eta_4)\theta}{1-\theta}$.
\end{lemma}

\bproof

We first bound the expected error of $\embf_k$ for any $k\geq0$. For the initial iterate, taking full expectations in \eqref{eq:initial_adaptive_condition} of \cref{cond:relaxed_norm_test}, and using \eqref{eq:sg_err} and the tower property, we obtain
\begin{align*}
\Embb[\|\embf_0\|]&\leq\theta\Embb[\|\ymbf_0\|]+\gamma_0.
\end{align*}
For $k\geq1$, applying \eqref{eq:adaptive_condition} at iteration $k-1$, and then taking full expectations and using \eqref{eq:sg_err} and the tower property, we obtain
\begin{align*}
\Embb[\|\embf_k\|] &= \Embb[\Embb_{k-\frac12}[\|\embf_k\|]]\\
&\leq \theta\Embb\left[\min\left\{\Embb_{k-\frac12}[\|\ymbf_k\|],\Embb_{k-\frac12}[\|\ymbf_{k-1}\|]\right\}\right]+\gamma_k\\
&\leq \theta\Embb[\Embb_{k-\frac12}[\|\ymbf_k\|]] +\gamma_k = \theta\Embb[\|\ymbf_k\|] + \gamma_k.
\end{align*}
Hence, for all $k\geq0$,
\begin{align}
\Embb[\|\embf_k\|]&\leq\theta\Embb[\|\ymbf_k\|]+\gamma_k.
\label{eq:ek_relax_full}
\end{align}
Now, considering $\Embb[\|\ymbf_k\|]$, using the triangle inequality and taking full expectations in \eqref{eq:average_tracking_bound}, we obtain
\begin{align}
\Embb[\|\ymbf_k\|]&\leq \Embb[\|\ymbf_k-\ybb_k\|] + \Embb[\|\ybb_k\|] \notag\\
&\leq\Embb[\|\ymbf_k-\ybb_k\|]+L\Embb[\|\xmbf_k-\xbb_k\|]+\sqrt{n}L\Embb[\|\bar{x}_k-x^*\|] +\Embb[\|\embf_k\|].
\label{eq:yk_cond_bound}
\end{align}

Combining \eqref{eq:ek_relax_full} and \eqref{eq:yk_cond_bound} and rearranging terms yields
\begin{align}
\Embb[\|\embf_k\|]&\leq\tfrac{\sqrt{n}\theta L}{1-\theta}\Embb[\|\bar{x}_k-x^*\|]+\tfrac{\theta L}{1-\theta}\Embb[\|\xmbf_k-\xbb_k\|] +\tfrac{\theta}{1-\theta}\Embb[\|\ymbf_k-\ybb_k\|] +\tfrac{1}{1-\theta}\gamma_k.
\label{eq:ek_bound}
\end{align}
Therefore, taking full expectation in \eqref{eq:opt_err_x} and substituting \eqref{eq:ek_bound} yields
\begin{align}
\Embb[\|\bar{x}_{k+1}-x^*\|]&\leq\left(1-\alpha\mu+\tfrac{\alpha\theta L}{1-\theta}\right)\Embb[\|\bar{x}_k-x^*\|] +\tfrac{\alpha L}{\sqrt{n}(1-\theta)}\Embb[\|\xmbf_k-\xbb_k\|] \nonumber\\
&\quad+\tfrac{\alpha\theta}{\sqrt{n}(1-\theta)}\Embb[\|\ymbf_k-\ybb_k\|] +\tfrac{\alpha}{\sqrt{n}(1-\theta)}\gamma_k.
\label{eq:opt_err_gamma}
\end{align}
Similarly, taking full expectation in \eqref{eq:x_cons_err} yields
\begin{align}
\Embb[\|\xmbf_{k+1}-\xbb_{k+1}\|]&\leq\eta_1\Embb[\|\xmbf_k-\xbb_k\|]+\alpha\eta_2\Embb[\|\ymbf_k-\ybb_k\|].
\label{eq:x_cons_gamma}
\end{align}
Finally, taking full expectation in \eqref{eq:y_cons_err} yields
\begin{align}
\Embb[\|\ymbf_{k+1}-\ybb_{k+1}\|]&\leq\sqrt{n}\alpha L^2\eta_4\Embb[\|\bar{x}_k-x^*\|] +\left(Lp\beta_4^{n_c}\|\Zmbf_1^{n_c}-I_{nd}\|+\alpha L^2\eta_4\right)\Embb[\|\xmbf_k-\xbb_k\|] \nonumber\\
&\quad+(\eta_3+\alpha L\eta_4)\Embb[\|\ymbf_k-\ybb_k\|] +\eta_4(\alpha L+1)\Embb[\|\embf_k\|] +\Embb[\|\embf_{k+1}\|].
\label{eq:yk1_cons_pre}
\end{align}
Now, considering the error $\Embb[\|\embf_{k+1}\|]$ for any $k\geq0$, taking the full expectation in \eqref{eq:adaptive_condition} of \cref{cond:relaxed_norm_test} at iteration $k$ and using the tower property, we obtain
\begin{align}
\Embb[\|\embf_{k+1}\|] &= \Embb[\Embb_{k+\frac12}[\|\embf_{k+1}\|]] \notag\\
&\leq \theta\Embb\left[\min\left\{\Embb_{k+\frac12}[\|\ymbf_{k+1}\|],\Embb_{k+\frac12}[\|\ymbf_k\|]\right\}\right]+\gamma_{k+1} \notag\\
&\leq\theta\Embb[\|\ymbf_k\|]+\gamma_{k+1}.
\label{eq:ek1_relax}
\end{align}
Combining \eqref{eq:yk_cond_bound}, \eqref{eq:yk1_cons_pre}, and \eqref{eq:ek1_relax}, we obtain
\begin{align}
\Embb[\|\ymbf_{k+1}-\ybb_{k+1}\|]&\leq\left(\sqrt{n}\alpha L^2\eta_4+\sqrt{n}\theta L\right)\Embb[\|\bar{x}_k-x^*\|] \nonumber\\
&\quad+\left(Lp\beta_4^{n_c}\|\Zmbf_1^{n_c}-I_{nd}\|+\alpha L^2\eta_4+\theta L\right)\Embb[\|\xmbf_k-\xbb_k\|] \nonumber\\
&\quad+(\eta_3+\alpha L\eta_4+\theta)\Embb[\|\ymbf_k-\ybb_k\|] +\left(\theta+\eta_4(\alpha L+1)\right)\Embb[\|\embf_k\|] +\gamma_{k+1}.
\label{eq:y_cons_pre_ek}
\end{align}
Substituting \eqref{eq:ek_bound} into \eqref{eq:y_cons_pre_ek} and using $\hat{\eta}_4 = \frac{\eta_4\alpha L+(1+\eta_4)\theta}{1-\theta}$, we obtain
\begin{align}
\Embb[\|\ymbf_{k+1}-\ybb_{k+1}\|]&\leq\sqrt{n}L\hat{\eta}_4\Embb[\|\bar{x}_k-x^*\|] \nonumber\\
&\quad+\left(Lp\beta_4^{n_c}\|\Zmbf_1^{n_c}-I_{nd}\|+L\hat{\eta}_4\right)\Embb[\|\xmbf_k-\xbb_k\|] \nonumber\\
&\quad+\left(\eta_3+\hat{\eta}_4\right)\Embb[\|\ymbf_k-\ybb_k\|] +\frac{\theta+\eta_4(\alpha L+1)}{1-\theta}\gamma_k +\gamma_{k+1}.
\label{eq:y_cons_gamma}
\end{align}
Combining \eqref{eq:opt_err_gamma}, \eqref{eq:x_cons_gamma}, and \eqref{eq:y_cons_gamma} with the definition of $r_k$ given in \eqref{eq:err_vec} yields \eqref{eq:rk_rec}--\eqref{eq:q_vec}.

\eproof

\begin{remark}
\Cref{lem:err_rec} utilizes \cref{cond:relaxed_norm_test} to establish the recursive bound for $r_k$. We note that it is not necessary to control the stochastic gradient error $\Embb_{k+\frac12}[\|\embf_{k+1}\|]$ relative to the minimum of $\Embb_{k+\frac12}[\|\ymbf_{k+1}\|]$ and $\Embb_{k+\frac12}[\|\ymbf_k\|]$, as specified in \eqref{eq:adaptive_condition} of \cref{cond:relaxed_norm_test}. In fact, one could instead use only the term $\Embb_{k+\frac12}[\|\ymbf_{k+1}\|]$, i.e.,
\[
\Embb_{k+\frac12}[\|\embf_{k+1}\|] \leq \theta\Embb_{k+\frac12}[\|\ymbf_{k+1}\|] +\gamma_{k+1},
\]
which leads to the full expectation bound $\Embb[\|\embf_{k+1}\|]\leq\theta\Embb[\|\ymbf_{k+1}\|] +\gamma_{k+1}$
instead of \eqref{eq:ek1_relax}. However, using such a bound leads to a more complex form of the matrix $P(n_c,p,\theta)$ and imposes more stringent requirements on the parameter $\theta$ to establish convergence. Thus, we impose the condition using the minimum form, which has also been found to be effective in our numerical experiments. Furthermore, when deterministic gradients are employed, i.e., there is no stochastic gradient estimation error ($\theta=0$ and $\gamma_k=0$), we recover the results established for the deterministic setting in \cite[Lemma 2]{berahas2023flexible}.
\end{remark}

The recursive bound in \cref{lem:err_rec} provides the basis for analyzing the convergence of the \texttt{Ada-SRGTA} framework. In particular, we focus on the spectral radius of $P(n_c,p,\theta)$, denoted by $\rho(P(n_c,p,\theta))$, and the norm of $Q_k(n_c,p,\theta,\gamma)$. We first characterize the effects of the algorithmic parameters $n_c$, $p$, $\theta$, and $\{\gamma_k\}$ on these quantities in the following theorem.
\begin{theorem}
\label{thm:parameter_effect}
Suppose the conditions of \cref{lem:err_rec} hold. Then, for any $n_c\geq1$,
\begin{align*}
\rho\left(P(n_c+1,p,\theta)\right)&\leq \rho\left(P(n_c,p,\theta)\right), \qquad \|Q_k(n_c+1,p,\theta,\gamma)\| \leq \|Q_k(n_c,p,\theta,\gamma)\|.
\end{align*}
Moreover, for any $0\leq\theta<\theta'<1$,
\begin{align*}
\rho\left(P(n_c,p,\theta)\right)&\leq \rho\left(P(n_c,p,\theta')\right), \qquad \|Q_k(n_c,p,\theta,\gamma)\| \leq \|Q_k(n_c,p,\theta',\gamma)\|.
\end{align*}
Finally, for any $ 0<p\leq p'\leq1$,
\begin{equation*}
\|Q_k(n_c,p',\theta,\gamma)\| \leq \|Q_k(n_c,p,\theta,\gamma)\|.
\end{equation*}
In addition, $\|Q_k(n_c,p,\theta,\gamma)\|$
is nondecreasing in each of $\gamma_k$ and $\gamma_{k+1}$.
\end{theorem}
\begin{proof}
We first consider the matrix $P(n_c,p,\theta)$. As $n_c$ increases, each $\eta_i=p\beta_i^{n_c}+1-p$ is nonincreasing. Therefore, $P(n_c+1,p,\theta)\leq P(n_c,p,\theta)$. Since $P(n_c,p,\theta)\geq0$, it follows from \cite[Corollary 8.1.19]{horn2012matrix} that $\rho(P(n_c+1, p,\theta)) \leq \rho(P(n_c, p,\theta))$. Similarly, for $0\leq\theta<\theta'<1$, each entry of $P(n_c,p,\theta)$ is nondecreasing in $\theta$. Hence, $P(n_c, p,\theta) \leq P(n_c, p,\theta')$, and, again by \cite[Corollary 8.1.19]{horn2012matrix}, $\rho(P(n_c, p,\theta)) \leq \rho(P(n_c, p,\theta'))$.

Next, consider $Q_k(n_c,p,\theta,\gamma)$. From its definition in
\eqref{eq:q_vec}, its entries are nonincreasing in $n_c$ and
nondecreasing in $\theta$. Moreover, since
$\eta_4=p\beta_4^{n_c}+1-p$ is nonincreasing in $p$, the entries of
$Q_k(n_c,p,\theta,\gamma)$ are nonincreasing in $p$. Finally, the
entries of $Q_k(n_c,p,\theta,\gamma)$ are nondecreasing in each of
$\gamma_k$ and $\gamma_{k+1}$. Since $Q_k(n_c,p,\theta,\gamma)\geq0$,
the stated monotonicity results for its norm follow directly.
\end{proof}
\begin{remark}
\Cref{thm:parameter_effect} establishes that increasing the number of communications $(n_c)$ and decreasing the stochastic gradient estimation error (i.e., reducing $\theta$) have a monotonic effect on improving the quantities $\rho(P(n_c,p,\theta))$ and $\|Q_k(n_c,p,\theta,\gamma)\|$. However, a similar monotonicity result cannot be established for the effect of the communication probability
$p$ on $\rho(P(n_c,p,\theta))$. This is because the $(3,2)$-th entry of $P(n_c,p,\theta)$, given by $[P(n_c,p,\theta)]_{3,2} =Lp\beta_4^{n_c}\|\Zmbf_1^{n_c}-I_{nd}\|+L\hat{\eta}_4$, contains two terms with opposing dependence on $p$: the first term is nondecreasing in $p$, whereas $\hat{\eta}_4$ is nonincreasing in $p$. Thus, the overall effect of $p$ on this entry, and consequently on $\rho(P(n_c,p,\theta))$, cannot be characterized monotonically in general. In contrast, $\|Q_k(n_c,p,\theta,\gamma)\|$ has a monotonic dependence on all the algorithmic parameters $n_c$, $p$, $\theta$, $\gamma_k$, and $\gamma_{k+1}$.
\end{remark}

Using \cref{lem:err_rec}, we now provide the explicit forms of the matrices $P(n_c,p,\theta)$ and $Q_k(n_c,p,\theta,\gamma)$ for the three specializations of \cref{alg:ada_srgta_theoretical}: \texttt{Ada-SRGTA-1}, \texttt{Ada-SRGTA-2}, and \texttt{Ada-SRGTA-3}, corresponding to the communication matrix specializations listed in \cref{tab:srgta_specializations}, and characterize their relative performance in terms of their spectral radii and norms.

\begin{corollary}
\label{cor:srgta_cases}
Suppose the conditions of \cref{lem:err_rec} are satisfied. Consider the specializations of \cref{alg:ada_srgta_theoretical} obtained by choosing the communication matrices according to
\cref{tab:srgta_specializations}. Then, the corresponding matrices $P(n_c,p,\theta)$ and $Q_k(n_c,p,\theta,\gamma)$ are defined as follows.
\begin{align}
\texttt{Ada-SRGTA-1}:\quad
P_1(n_c,p,\theta)&=
\begin{bmatrix}
1-\alpha\mu+\frac{\alpha\theta L}{1-\theta} & \frac{\alpha L}{\sqrt{n}(1-\theta)} & \frac{\alpha\theta}{\sqrt{n}(1-\theta)} \\
0 & \eta & \alpha \\
\sqrt{n}L\frac{\alpha L+2\theta}{1-\theta} & 2Lp+L\frac{\alpha L+2\theta}{1-\theta} & \eta+\frac{\alpha L+2\theta}{1-\theta}
\end{bmatrix},
\nonumber\\
Q_{1,k}(n_c,p,\theta,\gamma)&=
\begin{bmatrix}
\frac{\alpha}{\sqrt{n}(1-\theta)}\gamma_k \\
0 \\
\frac{1+\theta+\alpha L}{1-\theta}\gamma_k +\gamma_{k+1}
\end{bmatrix},
\label{eq:srgta1_pq}
\\[1ex]
\texttt{Ada-SRGTA-2}:\quad
P_2(n_c,p,\theta)&=
\begin{bmatrix}
1-\alpha\mu+\frac{\alpha\theta L}{1-\theta} & \frac{\alpha L}{\sqrt{n}(1-\theta)} & \frac{\alpha\theta}{\sqrt{n}(1-\theta)} \\
0 & \eta & \alpha\eta \\
\sqrt{n}L\frac{\alpha L+2\theta}{1-\theta} & 2Lp+L\frac{\alpha L+2\theta}{1-\theta} & \eta+\frac{\alpha L+2\theta}{1-\theta}
\end{bmatrix},
\nonumber\\
Q_{2,k}(n_c,p,\theta,\gamma)&=
\begin{bmatrix}
\frac{\alpha}{\sqrt{n}(1-\theta)}\gamma_k \\
0 \\
\frac{1+\theta+\alpha L}{1-\theta}\gamma_k +\gamma_{k+1}
\end{bmatrix},
\label{eq:srgta2_pq}
\\[1ex]
\texttt{Ada-SRGTA-3}:\quad
P_3(n_c,p,\theta)&=
\begin{bmatrix}
1-\alpha\mu+\frac{\alpha\theta L}{1-\theta} & \frac{\alpha L}{\sqrt{n}(1-\theta)} & \frac{\alpha\theta}{\sqrt{n}(1-\theta)} \\
0 & \eta & \alpha\eta \\
\sqrt{n}L \frac{\eta\alpha L+(1+\eta)\theta}{1-\theta}
& 2Lp\beta^{n_c} + L \frac{\eta\alpha L+(1+\eta)\theta}{1-\theta}
& \eta+ \frac{\eta\alpha L+(1+\eta)\theta}{1-\theta}
\end{bmatrix},
\nonumber\\
Q_{3,k}(n_c,p,\theta,\gamma)&=
\begin{bmatrix}
\frac{\alpha}{\sqrt{n}(1-\theta)}\gamma_k \\
0 \\
\frac{\theta+\eta(\alpha L+1)}{1-\theta}\gamma_k +\gamma_{k+1}
\end{bmatrix},
\label{eq:srgta3_pq}
\end{align}
where $\eta=p\beta^{n_c}+(1-p)$. Furthermore, if the three specializations use the same step size
$\alpha$, then
\begin{align}
\rho\big(P_1(n_c,p,\theta)\big)&\geq \rho\big(P_2(n_c,p,\theta)\big) \geq \rho\big(P_3(n_c,p,\theta)\big),
\label{eq:rhocomp_adamethods}\\
\|Q_{1,k}(n_c,p,\theta,\gamma)\|&= \|Q_{2,k}(n_c,p,\theta,\gamma)\| \geq \|Q_{3,k}(n_c,p,\theta,\gamma)\|.
\label{eq:normcomp_adamethods}
\end{align}
\end{corollary}

\bproof
For \texttt{Ada-SRGTA-1}, \texttt{Ada-SRGTA-2}, and \texttt{Ada-SRGTA-3}, the parameters in \cref{lem:err_rec} satisfy

\begin{align*}
(\eta_1,\eta_2,\eta_3,\eta_4)&= \begin{cases}
(\eta,1,\eta,1), & \texttt{Ada-SRGTA-1}, \\
(\eta,\eta,\eta,1), & \texttt{Ada-SRGTA-2}, \\
(\eta,\eta,\eta,\eta), & \texttt{Ada-SRGTA-3}.
\end{cases}
\end{align*}

Moreover, $\beta_4^{n_c}=1$ for \texttt{Ada-SRGTA-1} and \texttt{Ada-SRGTA-2}, whereas
$\beta_4^{n_c}=\beta^{n_c}$ for \texttt{Ada-SRGTA-3}. Substituting these quantities
into \eqref{eq:p_mat} and \eqref{eq:q_vec}, together with $\|\Zmbf_1^{n_c}-I_{nd}\|\leq 2$, yields the matrices given in \eqref{eq:srgta1_pq}, \eqref{eq:srgta2_pq}, and \eqref{eq:srgta3_pq} for \texttt{Ada-SRGTA-1}, \texttt{Ada-SRGTA-2}, and \texttt{Ada-SRGTA-3}, respectively.

Next, we observe that, for fixed $\alpha$,
$P_1(n_c,p,\theta)\geq P_2(n_c,p,\theta)\geq P_3(n_c,p,\theta)\geq0$. Therefore, by \cite[Corollary 8.1.19]{horn2012matrix}, we obtain
\eqref{eq:rhocomp_adamethods}. Furthermore, since $0\leq\eta_i\leq1$, we have
$Q_{1,k}(n_c,p,\theta,\gamma) =Q_{2,k}(n_c,p,\theta,\gamma) \geq Q_{3,k}(n_c,p,\theta,\gamma)$, which yields \eqref{eq:normcomp_adamethods}.
\eproof

We next establish the main theoretical convergence result for two choices of the adaptive sampling relaxation sequence $\{\gamma_k\}$.
\begin{theorem}
\label{thm:lin_conv}
Suppose \cref{assump:mixing_matrix,assump:stochastic_gradients,assump:sc_smooth} hold, and the stochastic gradient estimation error satisfies \cref{cond:relaxed_norm_test}. If $n_c\geq1$, $0<p<1$,  $\beta_1,\beta_3<1$, and
\begin{align}
0\leq\theta &< \tfrac{\mu}{(\mu+L)+ c_0\mu},
\label{eq:lin_theta_bound}\\
0<\alpha &< \tfrac{1}{L}\min\left\{1, \tfrac{(1-\theta)(1-\eta_3)-(1+\eta_4)\theta}{\eta_4}, \tfrac{c_3}{2\eta_2\eta_4(\mu+L)} \left(\sqrt{1+\tfrac{4c_2(1-\eta_1)\eta_2\eta_4(\mu+L)}{c_3^2}}-1\right)\right\},
\label{eq:lin_alpha_bound}
\end{align}
where $\eta_i=p\beta_i^{n_c}+(1-p)$ for $i=1,2,3,4$, and
\begin{equation}\label{eq:def_consts}
\begin{aligned}
c_0&:=\tfrac{1+\eta_4}{1-\eta_3}, \quad c_1 := \mu-L\tfrac{\theta}{1-\theta}, \quad c_2 := c_1(1-\theta)(1-\eta_3)-\mu\theta(1+\eta_4),\\
c_3 &:= 2c_1(1-\theta)\eta_2p\beta_4^{n_c}+(\mu+L)(1+\eta_4)\eta_2\theta +\mu(1-\eta_1)\eta_4.
\end{aligned}
\end{equation}
Then $\rho(P(n_c,p,\theta))<1$. Furthermore, define
\begin{equation}\label{eq:def_consts_5}
c_5:=\tfrac{\alpha}{\sqrt{n}(1-\theta)} +\tfrac{\theta+\eta_4(\alpha L+1)}{1-\theta}.
\end{equation}
For every $\delta>0$ such that $q:= \rho(P(n_c,p,\theta)) + \delta < 1$, there exists a constant $C_{\delta}>0$ such that the iterates generated by \cref{alg:ada_srgta_theoretical} satisfy the following:
\begin{enumerate}
\item[\textnormal{(i)}] If $\{\gamma_k\}$ is uniformly bounded, i.e., $0\leq\gamma_k\leq\bar\gamma$ for all $k\geq0$, for some $\bar\gamma\geq0$, then
\begin{align}
\|r_k\|&\leq C_\delta q^k\|r_0\| +C_{\bar\gamma}(1-q^k)\bar\gamma,\qquad \forall k\geq0,
\label{eq:fixed_gamma}
\end{align}
where $C_{\bar\gamma}:=C_\delta(c_5+1)/(1-q)>0$. Consequently, $\limsup_{k\to\infty}\|r_k\|\leq C_{\bar\gamma}\bar\gamma$.
\item[\textnormal{(ii)}] If, for some $0\leq a<1$,
$0\leq\gamma_k\leq a^k\gamma_0$ for all $k\geq0$, then
\begin{align}
\|r_k\|&\leq\begin{cases}
C_a\max\{a,q\}^k(\|r_0\|+\gamma_0), & a\neq q,\\[5pt]
C_\delta q^k\|r_0\|+C_\gamma kq^k\gamma_0, & a=q,
\end{cases} \qquad \forall k\geq0,
\label{eq:rk_lin_rate}
\end{align}
where $C_a:=C_\delta\max\left\{1,\frac{c_5+a}{|q-a|}\right\}>0$ for $a\neq q$, and
$C_\gamma:=C_\delta(c_5+q)/q>0$ for $a=q$.
Consequently, $\lim_{k\to\infty}\|r_k\|=0$ for every $0\leq a<1$.
\end{enumerate}
\end{theorem}
\bproof
Let $\widetilde P(n_c,p,\theta) = P(n_c,p,\theta)$ except that $[\widetilde P(n_c,p,\theta)]_{3,2} = 2Lp\beta_4^{n_c} + L \hat{\eta}_4$. That is, $\widetilde P(n_c,p,\theta)$ is obtained by replacing $Lp\beta_4^{n_c}\|\Zmbf_1^{n_c}-I_{nd}\|$ with $2Lp\beta_4^{n_c}$ in its $(3,2)$ entry. Since $\|\Zmbf_1^{n_c}-I_{nd}\|\leq2$, we have
$0\leq P(n_c,p,\theta)\leq\widetilde P(n_c,p,\theta)$. Therefore, by \cite[Corollary 8.1.19]{horn2012matrix},
$\rho(P(n_c,p,\theta))\leq\rho(\widetilde P(n_c,p,\theta))$. Moreover, $\widetilde P(n_c,p,\theta)$ is nonnegative and irreducible because $0<p<1$ and $\alpha>0$. Following \cite[Lemma 5]{pu2021distributed} and the Perron--Frobenius theorem \cite[Theorem 8.4.4]{horn2012matrix}, it suffices to show that the diagonal entries of $\widetilde P(n_c,p,\theta)$ are less than one and that $\det(I_3-\widetilde P(n_c,p,\theta))>0$ to guarantee that $\rho(\widetilde P(n_c,p,\theta))<1$, which in turn guarantees that $\rho(P(n_c,p,\theta))<1$.

We first show that the constants defined in \eqref{eq:def_consts} are positive and finite. Since $\beta_3<1$ and $n_c\geq1$, we have $\eta_3<1$. Moreover, \eqref{eq:lin_theta_bound} implies that $\theta<1$, so $c_0$ and $c_1$ are finite. Consequently, $c_2$ and $c_3$ are also finite. Since $\eta_4\geq0$, we have $c_0>0$. Furthermore, \eqref{eq:lin_theta_bound} implies that $\theta<\frac{\mu}{\mu+L}$, and hence $c_1>0$. For $c_2$, using its definition and simplifying, we obtain
\begin{equation*}
c_2 = c_1(1-\theta)(1-\eta_3)- \mu\theta(1+\eta_4) = \mu(1 - \eta_3) - \theta((\mu + L)(1-\eta_3) + \mu(1+\eta_4)) > 0,
\end{equation*}
where the final inequality follows from \eqref{eq:lin_theta_bound}. Finally, since $p>0$ and $\beta_1<1$, we have $\eta_1<1$. Together with $\eta_2,\eta_4>0$, this implies that $c_3>0$.

We next consider the diagonal entries of $\widetilde P(n_c,p,\theta)$. Since $c_1>0$, the first diagonal entry satisfies
\begin{align*}
  [\widetilde P(n_c, p,\theta)]_{1,1} = 1 - \alpha\left(\mu - \tfrac{\theta L}{1-\theta}\right) = 1 - \alpha c_1 < 1.
\end{align*}
The second diagonal entry satisfies
$[\widetilde P(n_c, p,\theta)]_{2,2} = \eta_1<1$ because $\beta_1<1, n_c\geq1$, and  $p>0$. By the second bound in \eqref{eq:lin_alpha_bound}, the third diagonal entry satisfies
\begin{align*}
[\widetilde P(n_c, p,\theta)]_{3,3} = \eta_3+\tfrac{\eta_4\alpha L+(1+\eta_4)\theta}{1-\theta}<1.
\end{align*}

We now consider the determinant of $I_3-\widetilde P(n_c,p,\theta)$. Using the constants defined in \eqref{eq:def_consts} and grouping the terms according to powers of $\alpha$, we obtain
\begin{align*}
\det(I_3-\widetilde P(n_c,p,\theta))&={}\alpha c_1
    \left[(1-\eta_1)(1-\eta_3-\hat{\eta}_4)
    -\alpha\eta_2\left(2Lp\beta_4^{n_c}+L\hat{\eta}_4\right)\right]\\
&\quad -\tfrac{\alpha^2\eta_2L^2}{1-\theta}\hat{\eta}_4
    -\tfrac{\alpha\theta L(1-\eta_1)}{1-\theta}\hat{\eta}_4\\
&=\tfrac{\alpha}{1-\theta}\left[(1-\eta_1)c_2 -Lc_3\alpha-\eta_2\eta_4L^2(\mu+L)\alpha^2\right]\\
&= -\tfrac{\eta_2\eta_4(\mu+L)L^2\alpha}{1-\theta}\left[(\alpha - \alpha_l)(\alpha - \alpha_u)\right],
\end{align*}
where
\begin{align*}
\alpha_l &=-\tfrac{c_3}{2\eta_2\eta_4 L(\mu+L)} \left(\sqrt{1+\tfrac{4(1-\eta_1)c_2\eta_2\eta_4(\mu+L)}{c_3^2}}+1\right),\\
\alpha_u &= \tfrac{c_3}{2\eta_2\eta_4 L(\mu+L)} \left(\sqrt{1+\tfrac{4(1-\eta_1)c_2\eta_2\eta_4(\mu+L)}{c_3^2}}-1\right).
\end{align*}
Since $c_2,c_3>0$ and $\eta_1<1$, we have $\alpha_l<0<\alpha_u$. By \eqref{eq:lin_alpha_bound}, $0<\alpha<\alpha_u$. Therefore, $\det(I_3-\widetilde P(n_c,p,\theta))>0$, which implies that $\rho(P(n_c,p,\theta))<1$.

From \cref{lem:err_rec}, unrolling the recursion $r_{k+1}\leq P(n_c,p,\theta)r_k+Q_k(n_c,p,\theta,\gamma)$ yields
\begin{align}
r_k&\leq P(n_c,p,\theta)^kr_0 +\sum_{i=0}^{k-1}P(n_c,p,\theta)^{k-1-i}Q_i(n_c,p,\theta,\gamma).
\label{eq:rk_unrolled}
\end{align}
By \cite[Corollary 5.6.13]{horn2012matrix}, for any $\delta>0$
satisfying $q=\rho(P(n_c,p,\theta))+\delta<1$, there exists a constant $C_\delta>0$ such that
\begin{align}
\|P(n_c,p,\theta)^j\|&\leq C_\delta q^j,\qquad j\geq0.
\label{eq:p_pow_bound}
\end{align}
Furthermore, by \eqref{eq:q_vec}, \eqref{eq:def_consts_5}, and $\|\cdot\| =\|\cdot\|_2\leq\|\cdot\|_1$, we have
\begin{align}
\|Q_i(n_c,p,\theta,\gamma)\|&\leq c_5\gamma_i+\gamma_{i+1}.
\label{eq:qi_bound}
\end{align}
Combining \eqref{eq:rk_unrolled}--\eqref{eq:qi_bound}, we obtain
\begin{align}
\|r_k\|&\leq C_\delta q^k\|r_0\| +C_\delta\sum_{i=0}^{k-1}q^{k-1-i}(c_5\gamma_i+\gamma_{i+1}).
\label{eq:rk_norm_unroll}
\end{align}

For case (i), $c_5\gamma_i+\gamma_{i+1}\leq(c_5+1)\bar\gamma$.
Thus, using \eqref{eq:rk_norm_unroll} and $C_{\bar\gamma}=\tfrac{C_\delta(c_5+1)}{1-q}>0$, we obtain
\begin{align*}
\|r_k\|&\leq C_\delta q^k\|r_0\| +C_\delta(c_5+1)\bar\gamma\sum_{i=0}^{k-1}q^{k-1-i}= C_\delta q^k\|r_0\| +C_{\bar\gamma}(1-q^k)\bar\gamma.
\end{align*}
This proves \eqref{eq:fixed_gamma}, and taking the limit superior yields $\limsup_{k\to\infty}\|r_k\|\leq C_{\bar\gamma}\bar\gamma$.

For case (ii), $\gamma_i\leq a^i\gamma_0$ and
$\gamma_{i+1}\leq a^{i+1}\gamma_0$. Thus,
\begin{align}
C_\delta\sum_{i=0}^{k-1}q^{k-1-i}(c_5\gamma_i+\gamma_{i+1})
&\leq C_\delta(c_5+a)\gamma_0
\sum_{i=0}^{k-1}q^{k-1-i}a^i\notag\\
&=C_\delta(c_5+a)\gamma_0\begin{cases}
\dfrac{q^k-a^k}{q-a}, & a\neq q,\\[5pt]
kq^{k-1}, & a=q.
\end{cases}
\label{eq:q_sum_bound}
\end{align}
For $a\neq q$, the geometric sum is bounded by
$\max\{a,q\}^k/|q-a|$. Since $q^k\leq\max\{a,q\}^k$, combining
this bound with \eqref{eq:rk_norm_unroll} and the definition of $C_a$
yields the first case of \eqref{eq:rk_lin_rate}. For $a=q$, the sum
equals $kq^{k-1}$, yielding the second case of \eqref{eq:rk_lin_rate}, with $C_\gamma$ as defined in the statement.
Since $\max\{a,q\}<1$ and $kq^k\to0$, we have $\lim_{k\to\infty}\|r_k\|=0$.
\eproof

\begin{remark}
We make a few remarks about \cref{thm:lin_conv}.
\begin{itemize}
\item \textbf{Convergence behavior:} We established convergence results for two choices of the sequence $\{\gamma_k\}$. When $\gamma_k=\bar\gamma$ is fixed, the stochastic gradient estimation error need not vanish. This setting includes fixed sample size methods, for which we establish linear convergence to a neighborhood of the solution. The size of this neighborhood depends on $\bar\gamma$, $\alpha$, and $\theta$; smaller values of these parameters yield a smaller neighborhood.
When $\gamma_k$ decays geometrically with factor $0\leq a<1$,
the method converges linearly to the solution, with a rate governed by
$\max\{a,q\}$ when $a\neq q$ and by $kq^k$ when $a=q$. These results are analogous to those established in centralized stochastic optimization \cite{bottou2018optimization}.

\item \textbf{Conditions on $\beta_1,\beta_3,n_c,p$:}
The sufficient conditions for establishing linear convergence, either to a neighborhood or to the solution, require only $\beta_1,\beta_3<1$. This indicates that the communication matrices $\Wmbf_1$ and $\Wmbf_3$ must represent connected networks, whereas no corresponding restrictions are imposed on $\Wmbf_2$ and $\Wmbf_4$. Furthermore, the number of communication steps must satisfy $n_c\geq1$, and the communication probability must satisfy $p>0$. Thus, a positive probability of communication is sufficient. We also impose the restriction $p<1$ to ensure that $P(n_c,p,\theta)$ is irreducible. When $p=1$, depending on the choice of communication matrices, $P(n_c,p,\theta)$ may be reducible. In that case, a reduced matrix can be analyzed using a similar approach; we omit those details for brevity.

\item \textbf{Conditions on $\theta,\alpha$:}
The upper bound on $\theta$ in \eqref{eq:lin_theta_bound} depends on the problem constants $\mu$ and $L$ and the communication parameters $\eta_3$ and $\eta_4$, and is strictly less than $1$. The bound decreases as either $\eta_3$ or $\eta_4$ increases. Conversely, decreasing these communication parameters permits a larger value of $\theta$. Although the bound is sufficient for establishing convergence, in practice, one may use less restrictive values of $\theta$ in $[0,1)$. In the numerical experiments in \cref{sec:num_exp}, we use such relaxed values and demonstrate that the methods still converge. This suggests that the theoretical bounds are sufficient but may not be necessary or tight. The upper bound on $\alpha$ in \eqref{eq:lin_alpha_bound} also depends on the aforementioned problem and communication parameters, as well as on $\theta$. In general, decreasing $\theta$ and the communication parameters $\eta_i$ permits a larger step size. This effect can be characterized more explicitly for the special cases of \cref{alg:ada_srgta_theoretical}, as discussed next.

\item \textbf{Special cases:} \textnormal{\texttt{Ada-SRGTA-1}, \texttt{Ada-SRGTA-2}, and \texttt{Ada-SRGTA-3}.}
We now discuss the conditions on $\theta$ and $\alpha$ for the specializations of \cref{alg:ada_srgta_theoretical} obtained by choosing the communication matrices according to \cref{tab:srgta_specializations}. We observe that the upper bound on $\theta$ in \eqref{eq:lin_theta_bound} is less restrictive for \texttt{Ada-SRGTA-3}, for which $\eta_4=\eta$, than for \texttt{Ada-SRGTA-1} and \texttt{Ada-SRGTA-2}, for which $\eta_4=1$. Furthermore, increasing $p$ or $n_c$ decreases $\eta$, generally allowing larger step sizes. This effect is most pronounced for \texttt{Ada-SRGTA-3}, where $\eta$ appears in the denominators of both the second and third terms in the step size bound in \eqref{eq:lin_alpha_bound} because $\eta_4=\eta$. Consequently, when communication is sufficiently frequent, the bound $1/L$ can become the dominant restriction, allowing a step size comparable to that of centralized gradient descent. The effect is less pronounced for \texttt{Ada-SRGTA-2}, where $\eta_2=\eta$ appears in the denominator of the third term in the step size bound, and least pronounced for \texttt{Ada-SRGTA-1}. We provide the complete conditions on $\theta$ and $\alpha$ in \cref{cor:step_cond} in the appendix.
\end{itemize}
\end{remark}

In \cref{thm:lin_conv}, we established sufficient conditions on the adaptive sampling parameter $\theta$ and the step size $\alpha$ under which \cref{alg:ada_srgta_theoretical} converges linearly to a neighborhood of the solution or to the solution itself. We now derive an upper bound on the convergence rate for sufficiently small values of the adaptive sampling parameter $\theta\geq0$ and the step size $\alpha>0$.

\begin{theorem}
\label{thm:gen_rate}
Suppose \cref{assump:mixing_matrix,assump:stochastic_gradients,assump:sc_smooth} hold, and the stochastic gradient estimation error satisfies \cref{cond:relaxed_norm_test}. If $n_c \geq 1$, $0<p<1$,  $0<\alpha\leq \frac{1}{L}$, and
\begin{align}
0\leq\theta <\tfrac{\mu}{\mu+L},%
\label{eq:gen_rate_theta_bound}
\end{align}
then
\begin{align}
\rho(P(n_c,p,\theta)) \leq \lambda_u&:= \max \left\{ 1- \tfrac{ \alpha c_1 }{2}, \hat{\lambda} + \sqrt{ \tfrac{ 2 L\hat{\eta}_4 \left( \theta \left|1-\alpha c_1 - \eta_1\right| + \eta_2 \right) }{ (1-\theta)c_1 } } \right\},
\label{eq:gen_rate_upper_bound}
\end{align}
where
\begin{align}
\hat{\lambda}&= \tfrac{1}{2} \left( \eta_1+\eta_3 + \hat{\eta}_4 \right) + \tfrac{1}{2} \sqrt{ \left( \eta_1-\eta_3 - \hat{\eta}_4 \right)^2 + 4\alpha L\hat{\eta}_4\left(\eta_2 +\tfrac{\theta}{1-\theta} \right)  + 8\alpha\eta_2pL\beta_4^{n_c}  },
\label{eq:gen_rate_lam_hat}
\end{align}
$\eta_i=p\beta_i^{n_c}+(1-p)$ for all $i=1,2,3,4$,
$\hat{\eta}_4 = \frac{\eta_4\alpha L+(1+\eta_4)\theta}{1-\theta}$, and $c_1 = \mu - L\tfrac{\theta}{1-\theta}$, as defined in \eqref{eq:def_consts}.
\end{theorem}
\bproof
Let $\widetilde P(n_c,p,\theta) = P(n_c,p,\theta)$ except that $[\widetilde P(n_c,p,\theta)]_{3,2} = 2Lp\beta_4^{n_c} + L \hat{\eta}_4$. Since $\|\Zmbf_1^{n_c}-I_{nd}\|\leq2$, we have
$0\leq P(n_c,p,\theta)\leq\widetilde P(n_c,p,\theta)$. Therefore, by \cite[Corollary 8.1.19]{horn2012matrix},
$\rho(P(n_c,p,\theta))\leq\rho(\widetilde P(n_c,p,\theta))$. Since $\widetilde P(n_c,p,\theta)$ is nonnegative and irreducible, by the
Perron--Frobenius theorem \cite[Theorem 8.4.4]{horn2012matrix}, its
spectral radius is an eigenvalue and is a positive real number.
Following a similar approach to \cite{qu2017harnessing}, we show that
$\lambda_u$ is an upper bound on the largest eigenvalue by showing
that the characteristic equation is nonnegative at $\lambda_u$ and
increasing for all values greater than $\lambda_u$.

We first consider the characteristic polynomial. Using $c_1 = \mu - L \tfrac{\theta}{1-\theta}$ and rearranging terms, we obtain
\begin{align}
\chi(\lambda)&= \det\left( \lambda I_3-\widetilde P(n_c,p,\theta) \right) \nonumber\\
&= \left( \lambda-1 + \alpha c_1 \right) \det \begin{bmatrix}
\lambda-\eta_1 & -\alpha\eta_2 \\
-2pL\beta_4^{n_c} - L\hat{\eta}_4
& \lambda-\eta_3 - \hat{\eta}_4
\end{bmatrix}  - \sqrt{n}L \hat{\eta}_4 \det \begin{bmatrix}
-\tfrac{\alpha L}{\sqrt{n}(1-\theta)} & -\tfrac{\alpha\theta}{\sqrt{n}(1-\theta)} \\
\lambda-\eta_1 & -\alpha\eta_2
\end{bmatrix} \nonumber\\
&= \left( \lambda-1 + \alpha c_1 \right) (\lambda-\eta_1) \left( \lambda-\eta_3 - \hat{\eta}_4 \right)  - \left( \lambda-1 + \alpha c_1\right) \left( 2pL\beta_4^{n_c} + L\hat{\eta}_4  \right) \alpha\eta_2 \nonumber\\
&\quad -   \hat{\eta}_4\eta_2\tfrac{\alpha^2L^2}{(1-\theta)} -  \hat{\eta}_4\tfrac{\alpha L \theta}{1-\theta}(\lambda-\eta_1) \nonumber\\
&= \left( \lambda-1 + \alpha c_1 \right) \psi(\lambda) - \tfrac{ \hat{\eta}_4\alpha L }{ 1-\theta } c_6,
\label{eq:g_rate}
\end{align}
where
\begin{align}
\psi(\lambda)&= \lambda^2 - \lambda \left( \eta_1+\eta_3 + \hat{\eta}_4 \right) + \eta_1 \left( \eta_3 + \hat{\eta}_4  \right) - \hat{\eta}_4\tfrac{\alpha L \theta }{ (1-\theta)} - \left( 2pL\beta_4^{n_c} + \hat{\eta}_4L \right)\alpha\eta_2 ,
\label{eq:q_rate}
\end{align}
and
\begin{align}
c_6&= \theta \left( 1-\alpha c_1 \right) + \alpha L\eta_2 - \theta\eta_1.
\label{eq:rate_remainder_constant}
\end{align}

Let the roots of the quadratic function $\psi(\lambda)$ be denoted by $\lambda_1$ and $\lambda_2$.
Then, using \eqref{eq:gen_rate_lam_hat}, we have the larger root of $\psi(\lambda)$ as
\begin{align}
\max\{\lambda_1,\lambda_2\}
&= \tfrac{1}{2} \left( \eta_1+\eta_3 + \hat{\eta}_4 \right) \nonumber \\
&\quad + \tfrac{1}{2} \sqrt{ \left( \eta_1+\eta_3 + \hat{\eta}_4 \right)^2 - 4 \eta_1 \eta_3 - 4 \eta_1\hat{\eta}_4 + 4\alpha L \hat{\eta}_4\left(\eta_2 + \tfrac{\theta}{1-\theta}\right) + 8\alpha\eta_2pL\beta_4^{n_c} }
\nonumber \\
&= \tfrac{1}{2} \left( \eta_1+\eta_3 + \hat{\eta}_4 \right) + \tfrac{1}{2} \sqrt{ \left( \eta_1-\eta_3 - \hat{\eta}_4 \right)^2 + 4\alpha L\hat{\eta}_4\left(\eta_2 +\tfrac{\theta}{1-\theta} \right)  + 8\alpha\eta_2pL\beta_4^{n_c}} \nonumber \\
&= \hat{\lambda}.
\label{eq:q_root}
\end{align}
Therefore, for any $\lambda \geq\max\left\{ 1-\alpha c_1, \hat{\lambda} \right\}$, $\chi(\lambda)$ is increasing and is lower bounded by
\begin{align}
\chi(\lambda)&\geq \left( \lambda-1 + \alpha c_1 \right) (\lambda-\hat{\lambda})^2-\tfrac{ \hat{\eta}_4 \alpha L}{1-\theta} c_6.
\label{eq:g_lower}
\end{align}
It follows that
\begin{align}
\chi(\lambda_u)&\geq \left( \lambda_u-1 + \alpha c_1 \right) (\lambda_u-\hat{\lambda})^2 -\tfrac{ \hat{\eta}_4 \alpha L}{1-\theta} c_6 \nonumber\\
&\geq \left( 1 - \tfrac{ \alpha c_1}{2} -1 + \alpha c_1 \right) \tfrac{ 2 L\hat{\eta}_4 \left( \theta \left|1-\alpha c_1 - \eta_1\right| + \eta_2 \right) }{ (1-\theta)c_1 }  - \tfrac{ \hat{\eta}_4 \alpha L}{1-\theta} c_6 \nonumber\\
&= \tfrac{\hat{\eta}_4 \alpha L \left( \theta \left| 1-\alpha c_1 - \eta_1\right| + \eta_2\right)}{1-\theta} - \tfrac{ \hat{\eta}_4 \alpha L(\theta(1 -\alpha c_1-\eta_1)+ \alpha L \eta_2)}{1-\theta} \nonumber \\
&\geq \eta_2\hat{\eta}_4\tfrac{\alpha L}{ (1-\theta)} (1-\alpha L)\geq0,
\label{eq:g_lam_u}
\end{align}
where the second inequality follows from the definition of
$\lambda_u$ in \eqref{eq:gen_rate_upper_bound}, and the final inequality follows from $\alpha L\leq1$.
Therefore, $\rho(P(n_c,p,\theta)) \leq \rho(\widetilde P(n_c,p,\theta)) \leq \lambda_u$.
\eproof
\begin{remark}
We emphasize that \cref{thm:gen_rate} is derived independently of the sufficient conditions in \cref{thm:lin_conv}. Its main purpose is to establish explicit upper bounds on the convergence rate constants in terms of the problem parameters $L$ and $\mu$, the network parameters $\eta_i$, $i\in\{1,2,3,4\}$, and the algorithmic parameters $\alpha$ and $\theta$. The upper bound $\lambda_u$ is the maximum of two terms. The first, $1-\frac{\alpha c_1}{2}$, is analogous to the rate constant for centralized gradient descent with adaptive sampling \cite{adaptivesamRaghu,bollapragada2026convergence}, while the second, $\hat{\lambda}+\sqrt{\frac{2L\hat{\eta}_4\left(\theta|1-\alpha c_1-\eta_1|+\eta_2\right)}{(1-\theta)c_1}}$, captures the effects of network connectivity and communication in the decentralized setting.

Although \cref{thm:gen_rate} does not explicitly require the communication matrices $\Wmbf_1$ and $\Wmbf_3$ to correspond to connected networks, this requirement is implicit whenever the bound $\lambda_u<1$ is used to establish linear convergence. Indeed, \eqref{eq:gen_rate_lam_hat} implies
\[
\lambda_u
\geq \hat{\lambda}
\geq \frac{\eta_1+\eta_3+|\eta_1-\eta_3|}{2}
=\max\{\eta_1,\eta_3\}.
\]
Thus, $\lambda_u<1$ requires $\eta_1,\eta_3<1$. Since $\eta_i=p\beta_i^{n_c}+(1-p)$ and $0<p<1$, this implies $\beta_1,\beta_3<1$, so $\Wmbf_1$ and $\Wmbf_3$ must correspond to connected networks. We also note that the sufficient conditions on $\alpha$ and $\theta$ for ensuring $\lambda_u<1$ can be more restrictive than those in \cref{thm:lin_conv}. Finally, setting $\theta=0$ recovers the convergence rate bounds established for the deterministic setting in \cite[Theorem 7]{berahas2023flexible}.
\end{remark}
Using \cref{thm:gen_rate}, we now derive upper bounds on the convergence rate constants for the three specializations of \cref{alg:ada_srgta_theoretical}: \texttt{Ada-SRGTA-1}, \texttt{Ada-SRGTA-2}, and \texttt{Ada-SRGTA-3}. These bounds facilitate a comparison of the theoretical convergence rates of the three methods.

\begin{corollary}
\label{cor:srgta_rate_bounds}
Suppose the conditions of \cref{thm:gen_rate} hold. Consider the specializations of \cref{alg:ada_srgta_theoretical} obtained by choosing the communication matrices as specified in \cref{tab:srgta_specializations}. Then, for each $i\in\{1,2,3\}$, the spectral radius of the corresponding matrix $P_i(n_c,p,\theta)$ defined in \cref{cor:srgta_cases} satisfies
\begin{equation}
\rho(P_i(n_c,p,\theta)) \leq \lambda_{u,i}:= \max \left\{ 1 - \tfrac{\alpha c_1}{2}, \tilde{\lambda}_i\right\},
\end{equation}
where $c_1=\mu-L\frac{\theta}{1-\theta}$, and the upper bounds $\tilde{\lambda}_i$, for $i\in\{1,2,3\}$, are given as follows:
\begin{equation}\label{eq:lambdahat_methods}
\begin{aligned}
        \mbox{\texttt{Ada-SRGTA-1:}}      \,
            \tilde{\lambda}_{1} &< \eta + \sqrt{\alpha L} \left(3 + \sqrt{2\hat{\kappa}}\right) + \tfrac{\sqrt{\alpha L \theta}}{1-\theta}\left(4.5 + 2\sqrt{2\hat{\kappa}}\right) + \tfrac{2\sqrt{\theta \hat{\kappa}}}{1-\theta} + \tfrac{\theta}{1 - \theta}\left(3.5 + 2\sqrt{\hat{\kappa}}\right) \\
        \mbox{\texttt{Ada-SRGTA-2:}}      \,
            \tilde{\lambda}_{2} &< \eta + \sqrt{\alpha L} \left(3 + \sqrt{2\hat{\kappa}\eta}\right) + \tfrac{\sqrt{\alpha L \theta}}{1-\theta}\left(4.5 + 2\sqrt{2\hat{\kappa}}\right) + \tfrac{2\sqrt{\theta \hat{\kappa} \eta}}{1-\theta} + \tfrac{\theta}{1 - \theta}\left(3.5 + 2\sqrt{\hat{\kappa}}\right) \\
         \mbox{\texttt{Ada-SRGTA-3:}}     \,
            \tilde{\lambda}_{3} &< \eta\left(1 + \sqrt{\alpha L} \left(3 + \sqrt{2\hat{\kappa}}\right)\right) + \tfrac{\sqrt{\alpha L \theta \eta}}{1-\theta}\left(4.5 + 2\sqrt{2\hat{\kappa}}\right) + \tfrac{2\sqrt{\theta \hat{\kappa} \eta}}{1-\theta} + \tfrac{\theta}{1 - \theta}\left(3.5 + 2\sqrt{\hat{\kappa}}\right), \\
\end{aligned}
\end{equation}
where $\eta = p\beta^{n_c} + 1 - p$ and $\hat{\kappa}:= \tfrac{L}{c_1}$.
\end{corollary}
\bproof
Since the conditions of \cref{thm:gen_rate} hold, we can substitute the corresponding values of $\beta_i$ and $\eta_i$, for $i\in\{1,2,3,4\}$, for each method to obtain an upper bound on its spectral radius. All three methods satisfy $\beta_1=\beta_3=\beta$ and $\eta_1=\eta_3=\eta$. Before deriving the bounds for the individual methods, we introduce some simplifications that preserve the essential dependence on the step size $\alpha$, the network parameter $\eta$, and the adaptive sampling parameter $\theta$. Throughout the proof, we use the inequality
\begin{equation}\label{eq:gen_sqrt}
    \sqrt{a + b} \leq \sqrt{a} + \sqrt{b}, \qquad \forall a,b\geq 0.
\end{equation}
Substituting $\eta_1=\eta_3=\eta$ into \eqref{eq:gen_rate_lam_hat} yields
\begin{align}
  \hat{\lambda} &= \eta + \tfrac{1}{2}\hat{\eta}_4 + \tfrac{1}{2}\sqrt{ \hat{\eta}_4^2 + 4\alpha L \hat{\eta}_4\left(\eta_2 + \tfrac{\theta}{1-\theta}\right) + 8 \alpha\eta_2 pL\beta_4^{n_c}} \nonumber \\
  &\leq \eta + \hat{\eta}_4 + \tfrac{\sqrt{\alpha L}}{1-\theta} \sqrt{ \eta_2\eta_4 \alpha L + \eta_4 \alpha L \theta + 2\theta^2 + 2\theta\eta_2 + 2\eta_2\beta_4^{n_c}} \nonumber \\
  &\leq \eta + \tfrac{\eta_4 \alpha L + 2\theta}{1-\theta} +  \tfrac{\sqrt{\alpha L}}{1-\theta} \sqrt{ 3\eta_2\eta_4 + \eta_4\theta +2\theta^2 + 2\theta\eta_2} \nonumber \\
  &\leq \eta + \tfrac{\sqrt{\alpha L}}{1-\theta}\left(\eta_4 + \sqrt{3\eta_2\eta_4}\right) + \tfrac{\sqrt{\alpha L \theta (2\eta_2 + \eta_4)}}{1-\theta} + \tfrac{3.5\theta}{1-\theta}\nonumber \\
  &=\eta + \sqrt{\alpha L}\left(\eta_4 + \sqrt{3\eta_2\eta_4}\right) + \tfrac{\sqrt{\alpha L \theta}}{1-\theta}\left(\sqrt{\theta}\left(\eta_4 + \sqrt{3\eta_2\eta_4}\right) + \sqrt{2\eta_2 + \eta_4}\right) + \tfrac{3.5\theta}{1-\theta} \nonumber
  \\
  &\leq \eta + \sqrt{\alpha L}\left(\eta_4 + \sqrt{3\eta_2\eta_4}\right) + \tfrac{\sqrt{\alpha L \theta}}{1-\theta}\left(\eta_4 + \sqrt{3\eta_2\eta_4} + \sqrt{2\eta_2 + \eta_4}\right) + \tfrac{3.5\theta}{1-\theta}, \label{eq:lambda_hat_bound}
\end{align}
where the first inequality follows from $p\leq 1$, $1-\theta\leq 1$, $1+\eta_4\leq 2$, and \eqref{eq:gen_sqrt}, the second inequality follows from $\alpha L\leq 1$, $1+\eta_4\leq 2$, and $\beta_4^{n_c}\leq\eta_4$, the third inequality follows from $\alpha L\leq 1$ and \eqref{eq:gen_sqrt}, and the final inequality follows from $\sqrt{\theta}\leq 1$.

We next bound the remaining square-root term in \eqref{eq:gen_rate_upper_bound} as follows.
\begin{align}
\sqrt{ \tfrac{ 2 L\hat{\eta}_4 \left( \theta \left|1-\alpha c_1 - \eta_1\right| + \eta_2 \right) }{ (1-\theta)c_1 } } &\leq \tfrac{\sqrt{2\hat{\kappa}(\alpha L \eta_4 + 2\theta)(\theta + \eta_2)}}{1-\theta} \nonumber \\
&\leq \tfrac{\sqrt{2\hat{\kappa}}}{1-\theta}\left(\sqrt{\alpha L \eta_2 \eta_4} + \sqrt{\alpha L \eta_4 \theta + 2\theta^2 + 2\theta \eta_2}\right) \nonumber \\
&=\sqrt{2\hat{\kappa}\alpha L \eta_2 \eta_4} + \tfrac{\sqrt{2\hat{\kappa}}}{1-\theta}\left(\theta\sqrt{\alpha L \eta_2 \eta_4} + \sqrt{\alpha L \eta_4 \theta + 2\theta^2 + 2\theta \eta_2}\right) \nonumber \\
&\leq \sqrt{2\hat{\kappa}\alpha L \eta_2 \eta_4} + \tfrac{2\sqrt{2\alpha L \theta \hat{\kappa}\eta_4}}{1-\theta} + \tfrac{2\sqrt{\theta\eta_2\hat{\kappa}}}{1-\theta}+ \tfrac{2\theta\sqrt{\hat{\kappa}}}{1-\theta}
\label{eq:rate_sqrt_bound}
\end{align}
where the first inequality follows from $\hat{\kappa}=\frac{L}{c_1}$, $\left|1-\alpha c_1-\eta_1\right|\leq 1$ (since $0\leq \alpha c_1,\eta_1\leq 1$), and $1+\eta_4\leq 2$, and the second and last inequalities follow from \eqref{eq:gen_sqrt}. Combining \eqref{eq:lambda_hat_bound} and \eqref{eq:rate_sqrt_bound} yields
\begin{align}
  \hat{\lambda} +   \sqrt{ \tfrac{ 2 L\hat{\eta}_4 \left( \theta \left|1-\alpha c_1 - \eta_1\right| + \eta_2 \right) }{ (1-\theta)c_1 } } &\leq \eta + \sqrt{\alpha L}\left(\eta_4 + \sqrt{3\eta_2\eta_4} + \sqrt{2\hat{\kappa}\eta_2\eta_4}\right) \nonumber \\
  &\quad + \tfrac{\sqrt{\alpha L \theta}}{1-\theta}\left(\eta_4 + \sqrt{3\eta_2\eta_4} + \sqrt{ 2 \eta_2 + \eta_4} + 2\sqrt{2\hat{\kappa}\eta_4}\right) \nonumber \\
  &\quad + \tfrac{2\sqrt{\theta\eta_2\hat{\kappa}}}{1-\theta} + \tfrac{\theta}{1-\theta}\left(3.5 + 2\sqrt{\hat{\kappa}}\right)
\label{eq:combined_rate_bound}
\end{align}
Finally, substituting the corresponding values of $\eta_2$ and $\eta_4$ for each method and using $\eta\leq 1$ gives the stated bounds.
\eproof

\begin{remark}
We make the following remarks about \cref{cor:srgta_rate_bounds}.
\begin{itemize}
    \item \textbf{Dependence on $n_c$, $p$, and $\theta$:}
    The upper bounds $\lambda_{u,i}$, for $i\in\{1,2,3\}$, are nonincreasing in $n_c$ and $p$, and nondecreasing in $\theta$. Thus, increasing the communication effort through $n_c$ and $p$, or improving the stochastic gradient accuracy by decreasing $\theta$, reduces the upper bounds on the convergence rate constants. These improvements, however, come at the expense of increased communication and stochastic gradient computation costs.

    \item \textbf{Relative ordering of convergence rates:}
    All three methods share the same first term, $1-\frac{\alpha c_1}{2}$, in the maximum defining their upper bounds on the convergence rate constants. Moreover, \cref{cor:srgta_rate_bounds} confirms that these bounds preserve the relative ordering
    $\lambda_{u,1}\geq\lambda_{u,2}\geq\lambda_{u,3}$
    for fixed $(n_c,p,\theta)$ and a common step size $\alpha$, consistent with the ordering established in \cref{cor:srgta_cases}. The dependence on $\eta$ is also progressively stronger from \texttt{Ada-SRGTA-1} to \texttt{Ada-SRGTA-2} to \texttt{Ada-SRGTA-3}, with \texttt{Ada-SRGTA-3} exhibiting the most favorable dependence. In particular, when the network is fully connected ($\eta=0$) and $\theta=0$, the upper bound for \texttt{Ada-SRGTA-3} reduces to the centralized gradient descent rate constant $1-\frac{\alpha\mu}{2}$.

    \item \textbf{The case $p=1$:}
    As discussed earlier, we impose $p<1$ to ensure that the matrices $P_i(n_c,p,\theta)$ are irreducible under the stated network assumptions. If these matrices remain irreducible at $p=1$, the results above apply directly. Otherwise, when a matrix becomes reducible, the analysis can be simplified by considering an appropriate reduced matrix. For example, for a fully connected network ($\beta=0$), the matrices $P_2(n_c,p,\theta)$ and $P_3(n_c,p,\theta)$ associated with \texttt{Ada-SRGTA-2} and \texttt{Ada-SRGTA-3}, respectively, are reducible at $p=1$. A reduced-matrix analysis can then establish analogous conclusions regarding the effects of $n_c$, $p$, and $\theta$.
\end{itemize}
\end{remark}

We now establish the iteration, communication, and stochastic gradient evaluation complexity bounds for \cref{alg:ada_srgta_theoretical}.
\begin{theorem}[Complexity bounds]
\label{thm:complexity_results}
Suppose \cref{assump:mixing_matrix,assump:stochastic_gradients,assump:sc_smooth} hold, and the parameters of \cref{alg:ada_srgta_theoretical} satisfy the conditions of \cref{thm:lin_conv}. Let $q=\rho(P(n_c,p,\theta))+\delta<1$, and choose $\gamma_k=\gamma_0 a^k$, where $\gamma_0>0$ and $q<a<1$. Let the node-wise relaxation parameters be given by
\begin{align}
\gamma_{i,k}^2 &= \tau_i\gamma_0^2a^{2k},
\qquad \forall i=1,\ldots,n,\quad \forall k\geq0,
\label{eq:complexity_local_gamma}
\end{align}
where $\tau_i\in[0,1]$ satisfies $\sum_{i=1}^n\tau_i=1$ and
$\tau_i>0$ whenever $\upsilon_i>0$, with $\upsilon_i$ defined in
\cref{assump:stochastic_gradients}. At each node and iteration, we choose $|S_{i,k}|$ as the smallest positive integer for which \cref{cond:relaxed_norm_test} holds. Then, for every sufficiently small $\varepsilon>0$, the number of iterations ($K_\varepsilon$) required to obtain an iterate satisfying
\begin{align}
\|r_{K_\varepsilon}\|^2 &\leq\varepsilon,
\label{eq:complexity_error_accuracy}
\end{align}
is $\mathcal{O}(\log(1/\varepsilon))$. The expected number of communication rounds is $\mathcal{O}(pn_c\log(1/\varepsilon))$, and the total number of stochastic gradient evaluations is $\mathcal{O}(1/\varepsilon)$.
\end{theorem}

\begin{proof}
Since the conditions of \cref{thm:lin_conv} hold and $a>q$, from the first case of \eqref{eq:rk_lin_rate}, we have
\begin{align}
\|r_k\| &\leq C_a a^k\left(\|r_0\|+\gamma_0\right), \qquad \forall k\geq0,
\label{eq:complexity_geometric_decay}
\end{align}
where $C_a$ is defined in \cref{thm:lin_conv} and is independent of $k$ and $\varepsilon$. Therefore, for any
\begin{equation*}
k \geq \tfrac{1}{2}\log_{1/a}\left(\tfrac{C_a^2\left(\|r_0\|+\gamma_0\right)^2}{\varepsilon}\right),
\end{equation*}
we have
\begin{align*}
    \|r_k\|^2
    &\leq C_a^2a^{2k}\left(\|r_0\|+\gamma_0\right)^2
    \leq \varepsilon.
\end{align*}
Consequently, the smallest iteration index required to satisfy $\|r_k\|^2\leq\varepsilon$ satisfies
\begin{align}
    K_\varepsilon &\leq \left\lceil\tfrac{1}{2}\log_{1/a}
    \left(\tfrac{C_a^2\left(\|r_0\|+\gamma_0\right)^2}{\varepsilon}\right)\right\rceil
    =\mathcal{O}(\log(1/\varepsilon)).
\end{align}
The expected number of communication rounds required to achieve this accuracy is given by
\begin{align}
\Embb\!\left[n_c\sum_{k=0}^{K_\varepsilon-1}\omega_k\right]
&=pn_cK_\varepsilon
=\mathcal{O}\!\left(pn_c\log(\tfrac{1}{\varepsilon})\right).
\label{eq:complexity_geometric_communications}
\end{align}

We note that, by \cref{lem:sample_size_bound}, \cref{cond:relaxed_norm_test} holds for any sample sizes $|S_{i,k}|$ at each node and iteration $k\geq 1$ that satisfy the bound in \eqref{eq:sample_size_bound}. Since we choose the minimum sample sizes, we have
\begin{align}
|S_{i,k}| &\leq 1+\tfrac{\upsilon_i^2}{\gamma_{i,k}^2}
=1+\tfrac{\upsilon_i^2}{\tau_i\gamma_0^2a^{2k}},
\quad \forall k \geq 1.
\label{eq:complexity_local_sample_bound}
\end{align}
The same bound also holds for $k=0$. Consequently, the total number of stochastic gradient evaluations required to achieve the desired accuracy is bounded by
\begin{align}
\sum_{k=0}^{K_\varepsilon}\sum_{i=1}^n|S_{i,k}| &\leq n(K_\varepsilon+1)
+\left(\sum_{i=1}^n\tfrac{\upsilon_i^2}{\tau_i\gamma_0^2}\right)
\sum_{k=0}^{K_\varepsilon}a^{-2k}\notag\\
&\leq n(K_\varepsilon+1)
+\left(\sum_{i=1}^n\tfrac{\upsilon_i^2}{\tau_i\gamma_0^2}\right)
\tfrac{a^{-2(K_\varepsilon+1)}-1}{a^{-2}-1}
=\mathcal{O}\!\left(\tfrac{1}{\varepsilon}\right).
\label{eq:complexity_geometric_gradients}
\end{align}
\end{proof}

\begin{remark}
The complexity results established in \cref{thm:complexity_results} apply to geometrically decaying relaxation sequences $\gamma_k$, with the individual node-wise components $\gamma_{i,k}$ determined by the fractions $\tau_i$ of $\gamma_k^2$, as specified in \eqref{eq:complexity_local_gamma}. The optimal choice of these fractions that minimizes the upper bound on the total number of stochastic gradient evaluations in \eqref{eq:complexity_geometric_gradients} is
$\tau_i=\tfrac{\upsilon_i}{\sum_{j=1}^n\upsilon_j}$.
We note that these complexity results improve upon the existing results for fixed sample size methods by achieving an improved expected communication complexity of $\mathcal{O}(pn_c\log(1/\varepsilon))$, compared with $\mathcal{O}(1/\varepsilon)$, while maintaining the same stochastic gradient evaluation complexity of $\mathcal{O}(1/\varepsilon)$ \cite{pu2021distributed,koloskova2021analysis,di2024double,
Shah2025Inexact,huang2026accelerated}. These results demonstrate the effectiveness of adaptive sampling approaches in decentralized settings. Finally, we note that the complexity bounds are established for $\gamma_0>0$ and are consistent with those for geometrically increasing sample sizes, since both fall within the same class of methods. As discussed in \cref{sec:adaptive}, the sequence $\{\gamma_k\}$ is introduced to avoid overly restrictive sampling requirements when the right-hand side of the adaptive sampling condition becomes arbitrarily small, even when the iterates are far from a solution. However, in practice, we typically do not activate this sequence and instead choose $\gamma_k=0$, since its use is generally needed only in such unfavorable scenarios, which rarely occur. We demonstrate the practical advantages of this fully adaptive approach ($\theta\neq 0$, $\gamma_k=0$) through our numerical experiments.
\end{remark}

\section{Practical Algorithmic Framework}\label{sec:practical}
\begin{samepage}
In this section, we develop a practical implementation of the proposed algorithmic framework in \cref{alg:ada_srgta_theoretical}. Our theoretical results focus on the general expectation formulation, for which implementing \cref{cond:relaxed_norm_test}, described in \cref{sec:adaptive}, is challenging because
it involves population variances and conditional expected tracking norms that are not directly available in practice. Consequently, neither using these exact quantities to determine the sample size at each node nor employing the potentially pessimistic upper bounds discussed after \cref{lem:sample_size_bound} is practical. Instead, motivated by adaptive sampling strategies in centralized optimization \cite{adaptivesamRaghu,bollapragada2018progressive,bollapragada2026convergence}, we approximate these unknown quantities using sampled information locally available at each node.
\par
\end{samepage}

We first develop the practical sampling rule for the general expectation formulation, which is the primary setting considered in our theoretical analysis. We then discuss the finite-sum setting as a special case. In this setting, sampling uniformly without replacement introduces a finite-population correction to the variance expression, which can be incorporated into the practical sample size update.

For the general expectation formulation, consider $k\geq1$ and suppose that $S_{i,k}$ consists of independent samples drawn from the distribution of $\xi_i$, with its size selected before the samples are drawn. Under \cref{assump:stochastic_gradients}, which ensures that the stochastic gradient variance is bounded, the estimator $g_{i,k}$ defined in \eqref{def:g_i_k} satisfies

\begin{align}
\Embb_{k-\frac{1}{2}}\bigl[\|g_{i,k}-\nabla f_i(x_{i,k})\|^2\bigr]
&=\tfrac{\Embb_{\xi_i}[\|\nabla F_i(x_{i,k},\xi_i) - \nabla f_i(x_{i,k})\|^2 \mid x_{i,k}]}{|S_{i,k}|},
\qquad \forall i=1,\ldots,n.
\label{eq:batch_variance}
\end{align}
Consequently, the node-wise sampling condition \eqref{eq:relaxed_local_norm_test} is satisfied if
\begin{align}
\tfrac{\Embb_{\xi_i}[\|\nabla F_i(x_{i,k},\xi_i) - \nabla f_i(x_{i,k})\|^2 \mid x_{i,k}]}{|S_{i,k}|}
&\leq \theta^2\min\Bigl\{\bigl(\Embb_{k-\frac{1}{2}}[\|y_{i,k}\|]\bigr)^2,\|y_{i,k-1}\|^2\Bigr\}
+\gamma_{i,k}^2.
\label{eq:exact_norm_test}
\end{align}
Here, $\gamma_{i,k}\geq0$ is the node-wise relaxation parameter introduced in \cref{sec:methods}, with $\sum_{i=1}^n\gamma_{i,k}^2\leq\gamma_k^2$. Neither the population variance nor the conditional expected tracking norm in \eqref{eq:exact_norm_test} is directly available in practice. We therefore approximate both quantities using information available at the current iteration.

We approximate the population variance using the current sample $S_{i,k}$:
\begin{align}
\Embb_{\xi_i}[\|\nabla F_i(x_{i,k},\xi_i) - \nabla f_i(x_{i,k})\|^2 \mid x_{i,k}]
&\approx\frac{1}{|S_{i,k}|-1}\sum_{\xi\in S_{i,k}}
\|\nabla F_i(x_{i,k},\xi)-g_{i,k}\|^2,
\quad |S_{i,k}|\geq2.
\label{eq:sample_variance}
\end{align}
Replacing the conditional expected tracking norm by its realized value yields the following
practical decentralized norm test at each node $i$ and each iteration $k$:
\begin{align}
\frac{1}{|S_{i,k}|(|S_{i,k}|-1)}\sum_{\xi\in S_{i,k}}
\|\nabla F_i(x_{i,k},\xi)-g_{i,k}\|^2
&\leq\theta^2\min\{\|y_{i,k}\|^2,\|y_{i,k-1}\|^2\}+\gamma_{i,k}^2.
\label{eq:practical_norm_test}
\end{align}
All quantities in \eqref{eq:practical_norm_test} correspond to iteration $k$. This test approximates
the node-wise condition \eqref{eq:exact_norm_test}, but does not verify it exactly, since the population
quantities have been replaced by sample-based estimates.

If \eqref{eq:practical_norm_test} is satisfied, the current sample size is retained. Otherwise, we use
the variance estimate at iteration $k$ to predict a larger size. Assuming that the gradient variance
does not change significantly between successive iterates, we obtain the following lagged sample size
update:
\begin{align}
|S_{i,k+1}|
&=\max\Biggl\{|S_{i,k}|,\left\lceil
\tfrac{\tfrac{1}{|S_{i,k}| - 1}\sum_{\xi\in S_{i,k}}\|\nabla F_i(x_{i,k},\xi)-g_{i,k}\|^2}
{\bigl(\theta^2\min\{\|y_{i,k}\|^2,\|y_{i,k-1}\|^2\}+\gamma_{i,k}^2\bigr)}
\right\rceil\Biggr\}.
\label{eq:batch_size_update}
\end{align}
In particular, the sampling tolerance is indexed by $k$ in both \eqref{eq:practical_norm_test}
and \eqref{eq:batch_size_update}; it is the sample size \emph{implementation} that is lagged, because
the current information is used to determine $|S_{i,k+1}|$. Thus, \eqref{eq:batch_size_update}
is a prediction rather than an exact enforcement of the theoretical condition at iteration $k+1$.

We now specialize the preceding development to finite-sum problems, where node $i$ has access to $n_i$ data points and
\begin{align}
f_i(x)&:=\frac{1}{n_i}\sum_{j=1}^{n_i} F_{i,j}(x),
\label{eq:prob_finite_sum}
\end{align}
with $F_{i,j}:\mathbb{R}^d\rightarrow\mathbb{R}$. This formulation can be viewed as a special case of the general expectation setting by letting $\xi_i$ be uniformly distributed over the index set $\{1,\ldots,n_i\}$ and defining $F_i(x,\xi_i):=F_{i,\xi_i}(x)$. In this case, samples are drawn uniformly without replacement, which introduces a finite-population correction in the variance of the sample gradient estimator. Specifically, \eqref{eq:batch_variance} becomes

\begin{align}
\Embb_{k-\frac{1}{2}}\bigl[\|g_{i,k}-\nabla f_i(x_{i,k})\|^2\bigr]
&= \tfrac{n_i-|S_{i,k}|}{n_i-1}
\tfrac{\tfrac{1}{n_i}\sum_{j=1}^{n_i}\|\nabla F_{i,j}(x_{i,k}) - \nabla f_i(x_{i,k})\|^2}{|S_{i,k}|}.
\label{eq:finite_sum_variance}
\end{align}
Using the sample variance in \eqref{eq:sample_variance} to estimate the population variance, and approximating the finite-population correction by $1-|S_{i,k}|/n_i$, we obtain the following variance estimate:
\begin{align*}
\widehat{\operatorname{Var}}_{\xi_i}(\nabla F_i(x_{i,k},\xi_i))
&:=\tfrac{1}{|S_{i,k}|-1}\sum_{\xi\in S_{i,k}}
\|\nabla F_{i,\xi}(x_{i,k})-g_{i,k}\|^2.
\end{align*}
The resulting lagged sample size update is

\begin{align}
|S_{i,k+1}|
&= \min\Biggl\{n_i,\max\Biggl\{|S_{i,k}|,
\left\lceil\tfrac{\widehat{\operatorname{Var}}_{\xi_i}(\nabla F_i(x_{i,k},\xi_i))}
{\theta^2\min\{\|y_{i,k}\|^2,\|y_{i,k-1}\|^2\}+\gamma_{i,k}^2
+\tfrac{1}{n_i}\widehat{\operatorname{Var}}_{\xi_i}(\nabla F_i(x_{i,k},\xi_i))}
\right\rceil\Biggr\}\Biggr\}.
\label{eq:finite_sum_batch_update}
\end{align}
The sample size is capped at $n_i$, ensuring that the method uses the exact local gradient when all data points are selected. The same initialization and lagged update safeguards discussed for the general expectation setting apply here.
The resulting procedure is summarized in \cref{alg:ada_srgta_practical}.
\begin{algorithm}[H]
\caption{\texttt{Ada-SRGTA}: Adaptive Sampling Stochastic Randomized Gradient Tracking Algorithm (Practical Implementation)}
\label{alg:ada_srgta_practical}
\begin{algorithmic}[1]
\Require Initial point $\xmbf_0\in\mathbb{R}^{nd}$; initial sample sizes $|S_{i,0}|\geq2$;
step size $\alpha>0$; adaptive parameter $\theta\in[0,1)$ and node-wise parameters $\gamma_{i,k}\geq0$;
communication steps $n_c\geq1$; communication probability $p\in(0,1]$.
\State Draw a sample set $S_{i,0}$ and compute $g_{i,0}$ by \eqref{def:g_i_k} for each node $i$;
set $\ymbf_0\gets\gmbf_0$.
\State Set $|S_{i,1}|\gets|S_{i,0}|$ for all $i=1,\ldots,n$.
\For{$k\gets0,1,2,\ldots$}
    \If{$k\geq1$}
        \State At each node $i$, evaluate \eqref{eq:practical_norm_test}
        (with the finite-population correction for finite-sum problems).
        \If{\eqref{eq:practical_norm_test} is not satisfied at node $i$}
            \State Choose $|S_{i,k+1}|$ using \eqref{eq:batch_size_update}
            (or \eqref{eq:finite_sum_batch_update} for finite-sum problems).
        \Else
            \State $|S_{i,k+1}|\gets|S_{i,k}|$.
        \EndIf
    \EndIf
    \State Draw $\omega_k\sim\operatorname{Bernoulli}(p)$.
    \If{$\omega_k=1$}
        \State $\xmbf_{k+1}\gets\Zmbf_1^{n_c}\xmbf_k-\alpha\Zmbf_2^{n_c}\ymbf_k$.
    \Else
        \State $\xmbf_{k+1}\gets\xmbf_k-\alpha\ymbf_k$.
    \EndIf
    \State Draw a sample set $S_{i,k+1}$ of size $|S_{i,k+1}|$ and compute $g_{i,k+1}$ by
    \eqref{def:g_i_k} for all nodes $i$.
    \If{$\omega_k=1$}
        \State $\ymbf_{k+1}\gets\Zmbf_3^{n_c}\ymbf_k+\Zmbf_4^{n_c}(\gmbf_{k+1}-\gmbf_k)$.
    \Else
        \State $\ymbf_{k+1}\gets\ymbf_k+\gmbf_{k+1}-\gmbf_k$.
    \EndIf
\EndFor
\end{algorithmic}
\end{algorithm}

\begin{remark}
We make the following remarks about the practical \cref{alg:ada_srgta_practical}, in addition to the remarks made in \cref{rmk:theoretical_algorithm} for the theoretical \cref{alg:ada_srgta_theoretical}.
\begin{itemize}
    \item \textbf{Initialization and adaptive sampling.}
    Each node initializes $|S_{i,0}|\geq2$ and sets $|S_{i,1}|=|S_{i,0}|$. Starting from iteration $k=1$, the practical norm test \eqref{eq:practical_norm_test} is used together with \eqref{eq:batch_size_update} to determine the sample size $|S_{i,k+1}|$ based on the information available at iteration $k$. The new sample $S_{i,k+1}$ is then drawn and used to compute $g_{i,k+1}$. This one-iteration lag avoids repeated gradient evaluations within an iteration, but does not guarantee exact satisfaction of \eqref{eq:exact_norm_test} at the next iteration. Sample sizes are selected independently across nodes, and the parameters $\{\gamma_{i,k}\}$ provide the node-wise relaxation introduced in \cref{sec:methods}. The choice $\gamma_{i,k}=0$ used in \cref{sec:num_exp} is a special case. For finite-sum problems, the sample size is capped at $n_i$, the total number of data points available at node $i$.

    \item \textbf{Theory vs. practice.}
    There is a gap between theory and practice due to the approximations of quantities used in the practical implementation, a procedure commonly employed in centralized settings \cite{bollapragada2026convergence,adaptivesamRaghu}. However, these approximations become increasingly accurate as the algorithm progresses and the sample sizes grow. Moreover, the numerical results demonstrate that the practical variant is efficient in practice. Such gaps between theory and practice are common in adaptive methods \cite{jin2024high,adaptivesamRaghu,paquette2020stochastic,chen2018stochastic}. More generally, it is common in stochastic optimization for algorithmic quantities to depend on unknown problem-specific quantities, such as bounds on population variances or Lipschitz constants. For instance, the step size bound in \cite[Theorem 4.6]{bottou2018optimization} depends on problem-specific quantities that are typically unknown.
\end{itemize}
\end{remark}

\section{Numerical Experiments}\label{sec:num_exp}
In this section, we illustrate the empirical performance of the proposed algorithmic framework using the practical implementation in \cref{alg:ada_srgta_practical}, described in \cref{sec:practical}. We implement the methods in
MATLAB\footnote{Our code will be made publicly available upon publication of the manuscript.} and evaluate their performance on finite-sum optimization problems.

\subsection{Experimental Setup}
\label{sec:experimental_setup}

We implement three methods, \texttt{Ada-SRGTA-1}, \texttt{Ada-SRGTA-2}, and \texttt{Ada-SRGTA-3}, obtained by choosing the communication matrices according to \cref{tab:srgta_specializations}. For each method, we compare three sampling strategies:
\begin{itemize}
    \item \textit{Adaptive} ($\theta$ constant, $\gamma_k=0$): Sample sizes are chosen adaptively to satisfy the practical adaptive sampling test in \eqref{eq:practical_norm_test}, with $|S_0|=2$. Unless otherwise specified, we set $\theta=0.9$, a value commonly used in centralized settings \cite{adaptivesamRaghu}.

    \item \textit{Dynamic} ($\theta=0$, $\gamma_k=\gamma_0 a^k$): Sample sizes increase geometrically according to a prescribed growth factor $r$, i.e., $|S_k|=r^k$, with $|S_0|=1$. This corresponds to a geometrically decreasing sequence $\{\gamma_k\}$. We report results for two\footnote{Although we considered four values of $r$: $1.01$, $1.05$, $1.1$, and $1.2$, we report only the minimum and maximum values to make the plots easier to read.} values of $r$: $1.01$ and $1.2$.

    \item \textit{Fixed} ($\theta=0$, $\gamma_k=\gamma_0$): Sample sizes are fixed at $|S_k|=\nu\%$ of the total number of data points, corresponding to a constant value of $\gamma_k$. We consider four values of $\nu$: $1$, $20$, $50$, and $100$.
\end{itemize}
Unless otherwise specified, we set $n_c=1$ and $p=0.7$. We also conduct sensitivity analyses with respect to the parameters $\theta$, $n_c$, and $p$. For each problem instance, we tune the constant step size $\alpha$ over the candidate set $\{2^{-t}:t=-3,-2,\ldots,20\}$ and select the value that yields the best empirical performance.

We consider two classes of problems: synthetic strongly convex quadratic problems (\cref{sec:quadratic}) and binary classification logistic regression problems using the \texttt{a9a} and \texttt{ijcnn1} datasets~\cite{CC01a} (\cref{sec:logistic}). All experiments are conducted over networks of $n=10$ nodes. For logistic regression, we consider three network topologies characterized by distinct mixing matrices $\Wmbf$: (1) a fully connected network ($\beta=0$) where every node communicates with all other nodes using equal weights, with $\Wmbf=\frac{1_n1_n^\top}{n}$. This topology is analogous to a centralized client-server architecture; (2) a connected star network ($\beta=0.95$) where one central node communicates with all other nodes, while the remaining nodes communicate only with the central node; (3) a connected line network ($\beta=0.998$) where the nodes are arranged in a line, with each interior node connected to its two neighbors and each endpoint connected to one neighbor. The star and line topologies represent networks with lower connectivity, as reflected by their larger values of $\beta$. For the quadratic problems, we conduct experiments using a star network. We also note that the performance of \cref{alg:ada_srgta_practical} with multiple communication steps is equivalent to that of the same algorithm over a network with higher connectivity (i.e., lower $\beta$).

We evaluate the methods using two performance metrics: (1) the full gradient norm $\|\nabla\phi(\bar{x}_k)\|$, where $\bar{x}_k$ denotes the average of the local iterates $x_{i,k}$ across all nodes, and (2) the consensus error $\|\xmbf_k-\xbb_k\|$. We omit the consensus error in the auxiliary variable $\ymbf_k$, namely, $\|\ymbf_k-\ybb_k\|^2$, because it provides no additional significant insight into the relative performance of the methods. We also omit consensus error plots for fully connected networks. In this setting, communication steps sharply reduce the consensus error.

We report both metrics against the total number of stochastic gradient evaluations (``Computations'') and the number of communication rounds (``Communications''), where one communication round corresponds to all nodes sharing information with their neighbors according to the network topology. For the quadratic problems, we obtain the optimal solution $x^*$ analytically. For logistic regression, we approximate $x^*$ by running centralized gradient descent until the stopping criterion $\|\nabla\phi(x^*)\|\leq 10^{-8}$ is satisfied. In all experiments, we initialize the iterate at each node to $x_{i,0}=[0,\ldots,0]^\top\in\mathbb{R}^d$ for all $i=1,\ldots,n$.

\subsection{Quadratic Problems}\label{sec:quadratic}
We first consider distributed quadratic problems of the form
\begin{align}
\label{eq:prob_quad}
\phi(x) &= \frac{1}{n}\sum_{i=1}^n f_i(x),
\qquad
f_i(x) := \frac{1}{n_i}\sum_{j=1}^{n_i}
\left(\frac{1}{2}x^\top Q_{i,j}x+b_{i,j}^\top x\right),
\quad i=1,\ldots,n.
\end{align}
We set $n=10$, $n_i=5000$, and $d=10$. Each $b_{i,j}\in\mathbb{R}^{d}$ is generated by independently sampling its entries from a uniform distribution on $[-10^{-3},10^{-3}]$. To construct the positive definite diagonal matrices $Q_{i,j}\succ 0$, we first generate diagonal matrices $Q_i$ whose diagonal entries $q_{i,\ell}$ are sampled from a log-uniform distribution on $[10^{-2},10^2]$. We then perturb these entries according to
\[
(Q_{i,j})_{\ell\ell}
=\max\left\{ q_{i,\ell}+\sqrt{v_{i,\ell}}Z_{i,j,\ell},\,\delta\right\},
\qquad Z_{i,j,\ell}\sim\mathcal{N}(0,1),
\]
where $\delta>0$ is a small clipping threshold and
\[
v_{i,\ell}=
\left(\sigma_i-\tfrac{d(10^{-3})^2}{3}\right)
\tfrac{q_{i,\ell}^2}{\sum_{r=1}^dq_{i,r}^2}.
\]
This construction induces different levels of stochastic gradient variance across nodes. Specifically, $\sigma_i$ increases monotonically with the node index and spans approximately six orders of magnitude, from $9.97\times10^{-2}$ at node 1 to $2.44\times10^5$ at node 10. The estimated variance levels are reported in \cref{tab:quad_dispersion}.

\begin{table}[H]
\centering
\caption{Estimated stochastic gradient variance levels $\sigma_i^{\mathrm{est}}$ at the reference point $x=[1,\ldots,1]^\top\in\mathbb{R}^d$ for each node $i$ in the quadratic problem \eqref{eq:prob_quad}.}
\label{tab:quad_dispersion}

\footnotesize
\setlength{\tabcolsep}{3pt}
\renewcommand{\arraystretch}{1.05}

\resizebox{\linewidth}{!}{%
\begin{tabular}{*{5}{c c}}
\toprule
Node $i$ & $\sigma_i^{\mathrm{est}}$ &
Node $i$ & $\sigma_i^{\mathrm{est}}$ &
Node $i$ & $\sigma_i^{\mathrm{est}}$ &
Node $i$ & $\sigma_i^{\mathrm{est}}$ &
Node $i$ & $\sigma_i^{\mathrm{est}}$ \\
\midrule
1  & $9.967\times 10^{-2}$ &
2  & $1.011\times 10^{1}$  &
3  & $8.609\times 10^{1}$  &
4  & $5.066\times 10^{2}$  &
5  & $8.713\times 10^{2}$  \\
6  & $4.568\times 10^{3}$  &
7  & $7.241\times 10^{3}$  &
8  & $2.555\times 10^{4}$  &
9  & $5.077\times 10^{4}$  &
10 & $2.444\times 10^{5}$  \\
\bottomrule
\end{tabular}%
}
\end{table}

\begin{figure}[H]
\centering

\begin{subfigure}{1.0\linewidth}
    \centering
    \includegraphics[width=\linewidth]{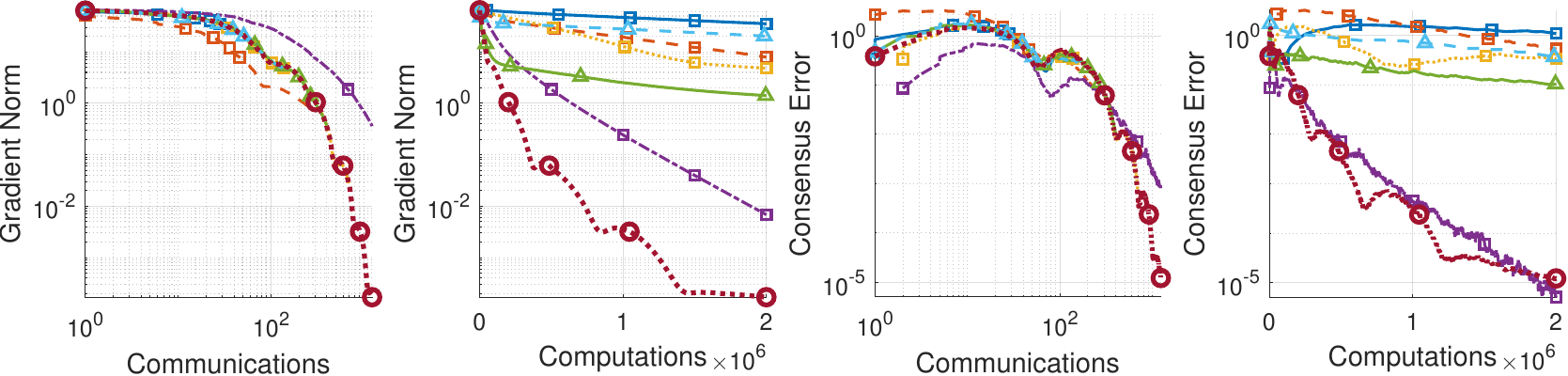}
    \caption{\texttt{Ada-SRGTA-1}}
\end{subfigure}

\begin{subfigure}{1.0\linewidth}
    \centering
    \includegraphics[width=\linewidth]{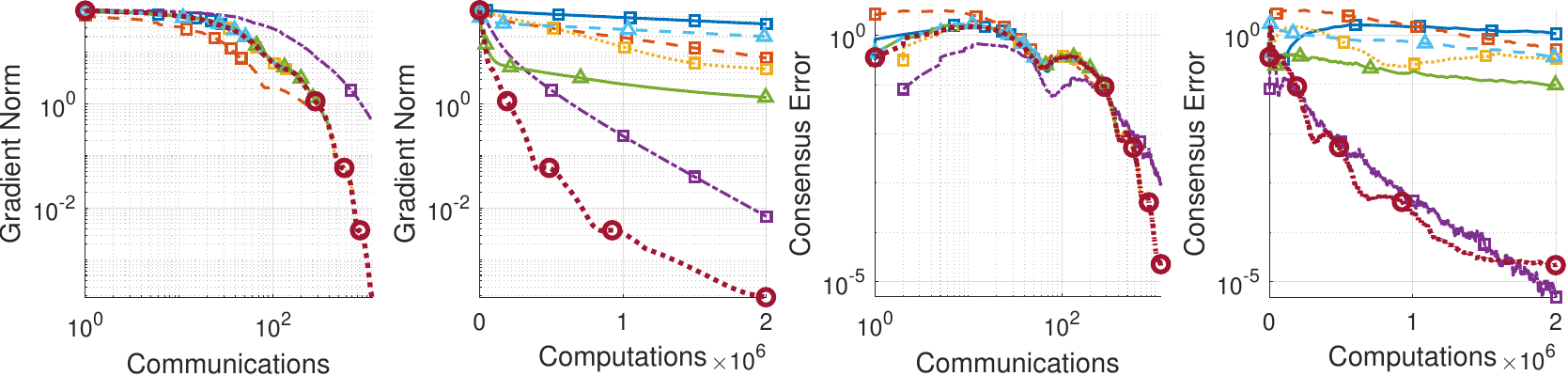}
    \caption{\texttt{Ada-SRGTA-2}}
\end{subfigure}

\begin{subfigure}{1.0\linewidth}
    \centering
    \includegraphics[width=\linewidth]{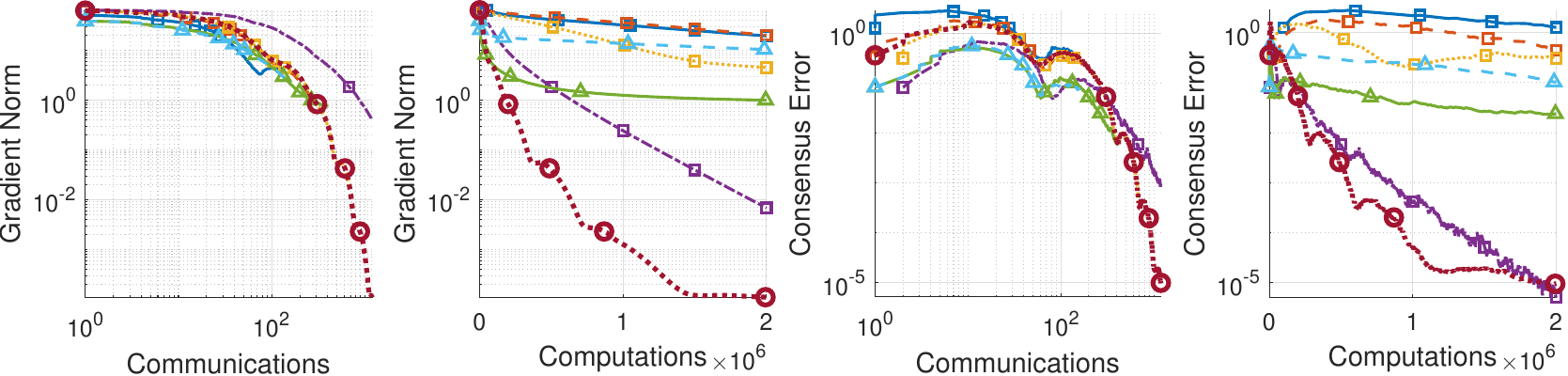}
    \caption{\texttt{Ada-SRGTA-3}}
\end{subfigure}

\vspace{1em}

\begin{subfigure}{1.0\linewidth}
    \centering
    \setlength{\fboxsep}{1pt}   
    \fbox{\includegraphics[width=\dimexpr\linewidth-2\fboxsep-2\fboxrule\relax]{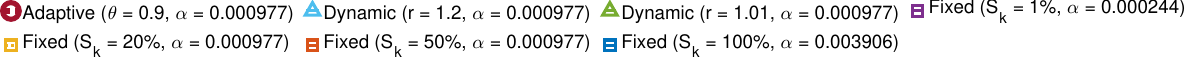}}
\end{subfigure}

\caption{Gradient Norm ($\|\nabla\phi(\bar{x}_k)\|$) and Consensus Error ($\|\xmbf_k-\xbb_k\|$) versus the number of stochastic gradient evaluations (computations) and communication rounds for all \texttt{Ada-SRGTA} methods on a synthetic quadratic problem with $n=10$ nodes, $d=10$, and $\sum_{i=1}^n n_i=50,\!000$. The experiments are conducted over a star network ($\beta=0.95$), with $n_c=1$ and $p=0.7$.}
\label{fig:quadratic_star}
\end{figure}

In \cref{fig:quadratic_star}, we report the performance of \texttt{Ada-SRGTA-1}, \texttt{Ada-SRGTA-2}, and \texttt{Ada-SRGTA-3} methods on a star network with $n_c=1$ and $p=0.7$. Adaptive sampling consistently outperforms fixed and dynamic sampling across all three methods in terms of both gradient norm and consensus error when performance is measured by stochastic gradient evaluations (``Computations''). In terms of communications, the three sampling strategies perform more similarly, although adaptive sampling retains a slight advantage.

\begin{figure}[t]
\centering

\begin{subfigure}[t]{0.33\textwidth}
  \centering
  \includegraphics[width=\linewidth]{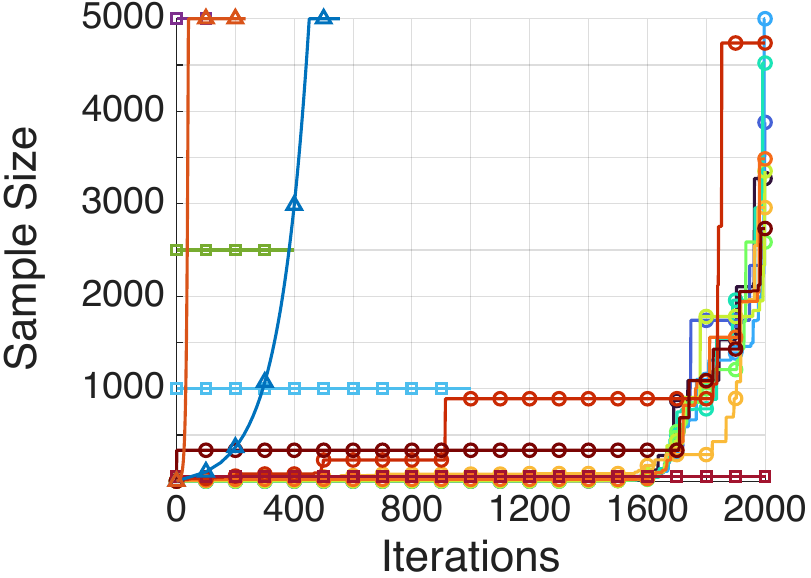}
  \caption{\texttt{Ada-SRGTA-1}}
  \label{fig:quad_sample_srgta1}
\end{subfigure}\hfill
\begin{subfigure}[t]{0.33\textwidth}
  \centering
  \includegraphics[width=\linewidth]{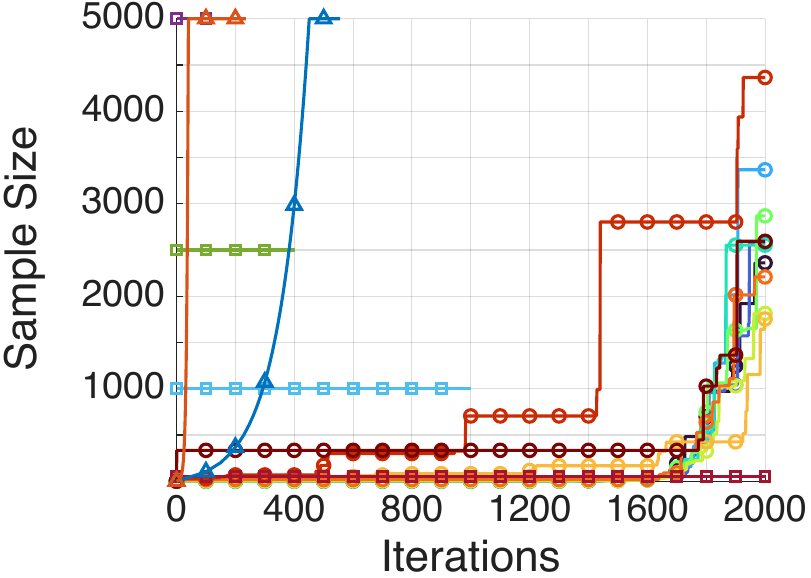}
  \caption{\texttt{Ada-SRGTA-2}}
  \label{fig:quad_sample_srgta2}
\end{subfigure}\hfill
\begin{subfigure}[t]{0.33\textwidth}
  \centering
  \includegraphics[width=\linewidth]{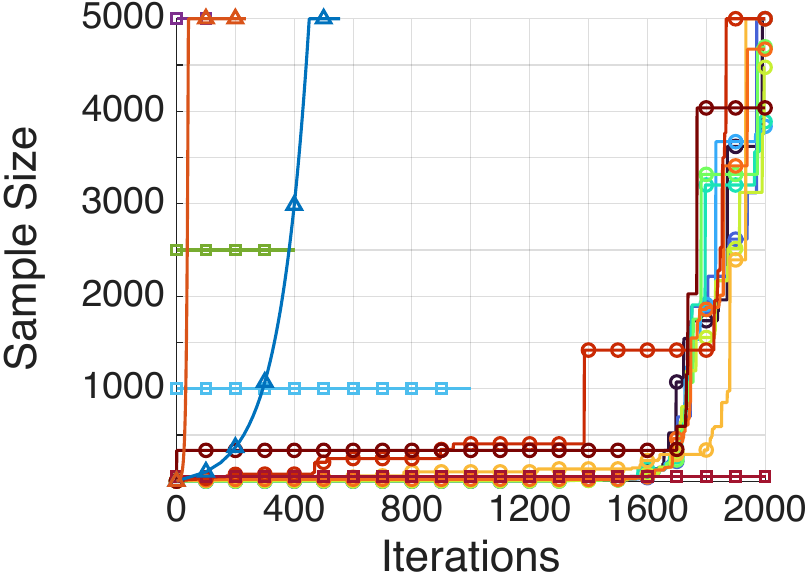}
  \caption{\texttt{Ada-SRGTA-3}}
  \label{fig:quad_sample_srgta3}
\end{subfigure}\hfill
\vspace{0.5em}
\begin{subfigure}[t]{\textwidth}
  \centering
  \includegraphics[width=\linewidth]{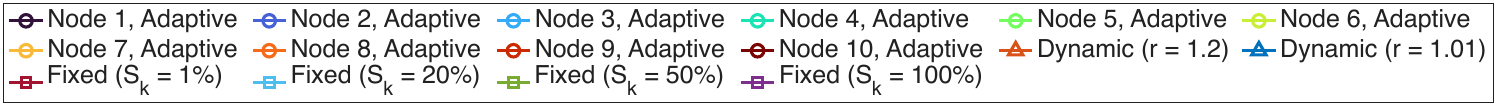}
\end{subfigure}
\caption{Sample sizes versus iterations for all \texttt{Ada-SRGTA} methods on a synthetic quadratic problem with $n=10$ nodes, $d=10$, and $\sum_{i=1}^n n_i=50,\!000$. The experiments are conducted over a star network ($\beta=0.95$), with $n_c=1$ and $p=0.7$.}
\label{fig:quad_sample_sizes}
\end{figure}

The sample size evolution shown in \cref{fig:quad_sample_sizes} explains these results. Across all three methods, adaptive sampling assigns larger sample sizes to nodes with larger $\sigma_i$ and increases their sample sizes earlier, reflecting the need for more samples to control gradient estimation error. Meanwhile, low-variance nodes often remain near the minimum sample size during early iterations, reducing computational costs. As the methods approach convergence, sample sizes increase and eventually approach the full local sample size ($n_i=5000$). In contrast, fixed sampling can use either too few or too many samples across nodes and iterations, leading to inferior performance. Although dynamic sampling increases sample sizes at a predetermined geometric rate, this rate is not tailored to individual nodes. Tuning separate growth rates for different nodes would increase the hyperparameter tuning burden. Adaptive sampling therefore allocates computational resources more efficiently by accounting for cross-node variance heterogeneity without requiring node-specific growth rate tuning.

\subsection{Logistic Regression}\label{sec:logistic}
We next consider $\ell_2$-regularized binary classification logistic regression problems of the form
\begin{align}
\label{eq:prob_logistic}
\phi(x) &= \frac{1}{n}\sum_{i=1}^n f_i(x),
\qquad
f_i(x) := \frac{1}{n_i}\sum_{j=1}^{n_i}
\log\left(1+e^{-b_{i,j}a_{i,j}^\top x}\right)
+ \frac{1}{2n_i}\|x\|^2,
\quad i=1,\ldots,n,
\end{align}
where node $i$ holds a subset of the data consisting of feature vectors $a_{i,j}\in\mathbb{R}^d$ and corresponding labels $b_{i,j}\in\{-1,1\}$, for $j=1,\ldots,n_i$. We conduct experiments on the \texttt{ijcnn1} dataset ($n=10$, $d=22$, and $\sum_{i=1}^n n_i=35,\!000$) and the \texttt{a9a} dataset ($n=10$, $d=123$, and $\sum_{i=1}^n n_i=32,\!561$)~\cite{CC01a}. The data are divided approximately equally among the nodes. We report the results for \texttt{ijcnn1} here and defer those for \texttt{a9a} to \cref{sec:apndx_num}.

\begin{figure}[H]
\centering

\begin{subfigure}{1.0\linewidth}
    \centering
    \includegraphics[width=\linewidth]{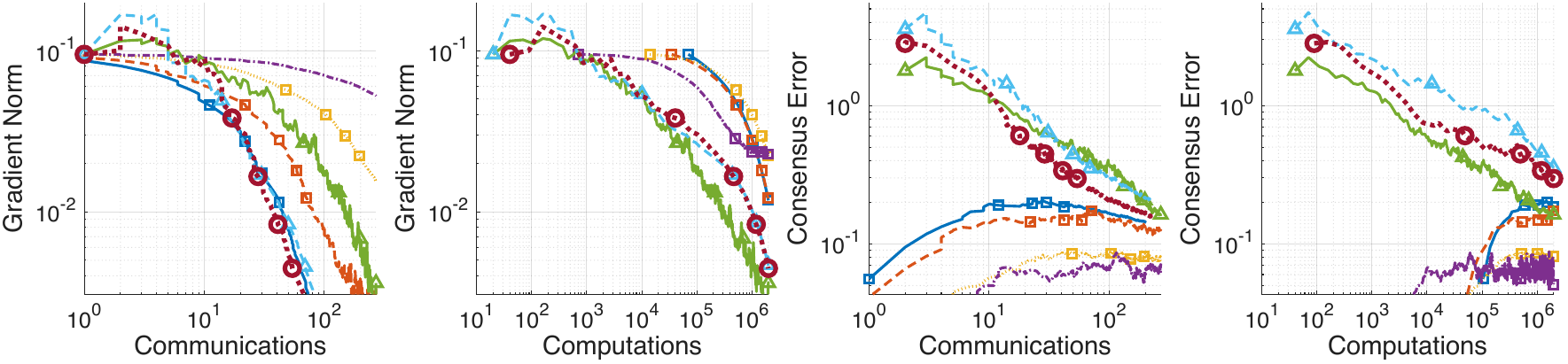}
    \caption{\texttt{Ada-SRGTA-1}}
\end{subfigure}

\begin{subfigure}{1.0\linewidth}
    \centering
    \includegraphics[width=\linewidth]{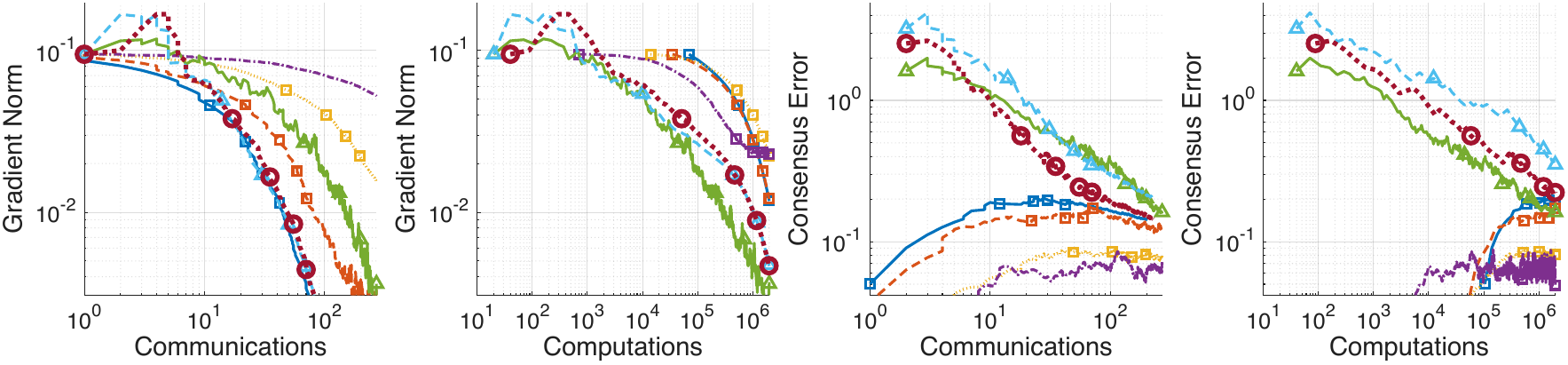}
    \caption{\texttt{Ada-SRGTA-2}}
\end{subfigure}

\begin{subfigure}{1.0\linewidth}
    \centering
    \includegraphics[width=\linewidth]{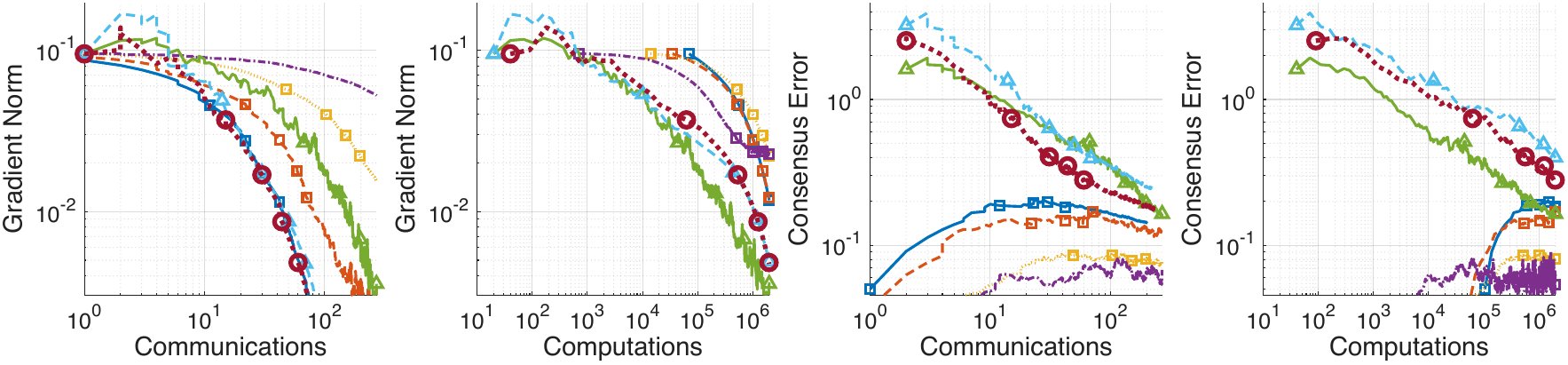}
    \caption{\texttt{Ada-SRGTA-3}}
\end{subfigure}

\vspace{1em}

\begin{subfigure}{1.0\linewidth}
    \centering
    \setlength{\fboxsep}{1pt}   
    \fbox{\includegraphics[width=\dimexpr\linewidth-2\fboxsep-2\fboxrule\relax]{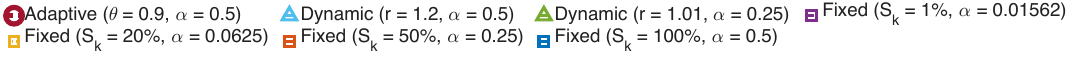}}
\end{subfigure}

\caption{Gradient Norm ($\|\nabla\phi(\bar{x}_k)\|$) and Consensus Error ($\|\xmbf_k-\xbb_k\|$) versus the number of stochastic gradient evaluations (computations) and communication rounds for all \texttt{Ada-SRGTA} methods on the \texttt{ijcnn1} binary logistic regression problem ($n=10$, $d=22$, and $\sum_{i=1}^n n_i=35,\!000$). The experiments are conducted over a line network ($\beta=0.998$), with $n_c=1$ and $p=0.7$.}
\label{fig:ijcnn1_line}
\end{figure}

\begin{figure}[H]
\centering

\begin{subfigure}{1.0\linewidth}
    \centering
    \includegraphics[width=\linewidth]{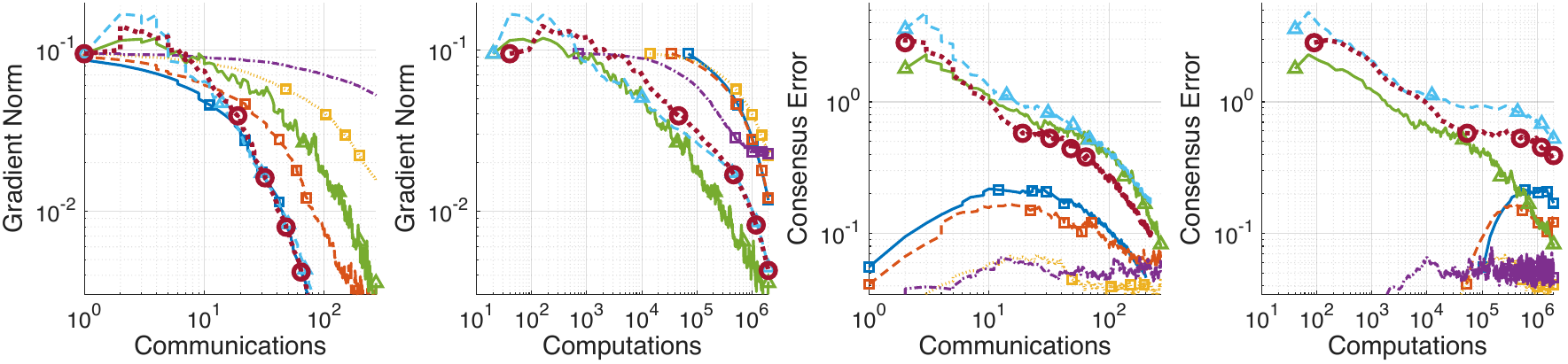}
    \caption{\texttt{Ada-SRGTA-1}}
\end{subfigure}

\begin{subfigure}{1.0\linewidth}
    \centering
    \includegraphics[width=\linewidth]{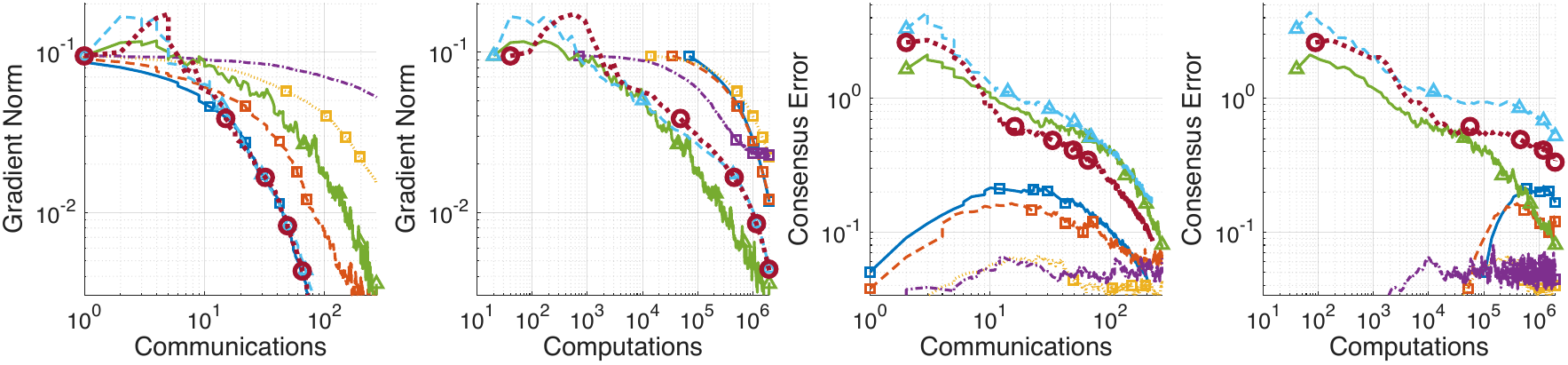}
    \caption{\texttt{Ada-SRGTA-2}}
\end{subfigure}

\begin{subfigure}{1.0\linewidth}
    \centering
    \includegraphics[width=\linewidth]{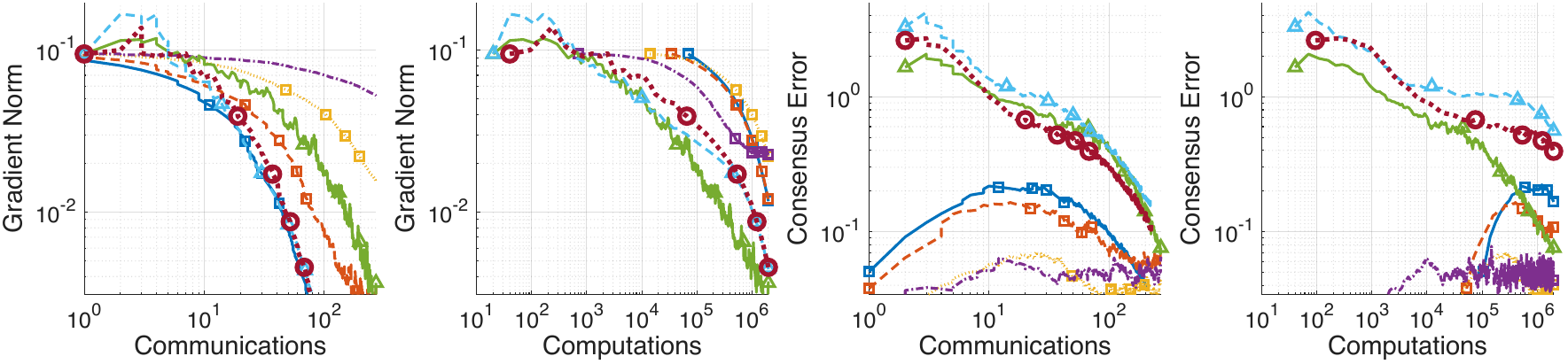}
    \caption{\texttt{Ada-SRGTA-3}}
\end{subfigure}

\vspace{1em}

\begin{subfigure}{1.0\linewidth}
    \centering
    \setlength{\fboxsep}{1pt}   
    \fbox{\includegraphics[width=\dimexpr\linewidth-2\fboxsep-2\fboxrule\relax]{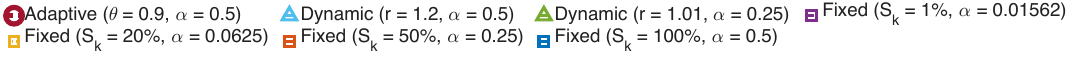}}
\end{subfigure}

\caption{Gradient Norm ($\|\nabla\phi(\bar{x}_k)\|$) and Consensus Error ($\|\xmbf_k-\xbb_k\|$) versus the number of stochastic gradient evaluations (computations) and communication rounds for all \texttt{Ada-SRGTA} methods on the \texttt{ijcnn1} binary logistic regression problem ($n=10$, $d=22$, and $\sum_{i=1}^n n_i=35,\!000$). The experiments are conducted over a star network ($\beta=0.95$), with $n_c=1$ and $p=0.7$.}

\label{fig:ijcnn1_star}
\end{figure}

\Cref{fig:ijcnn1_line,fig:ijcnn1_star} show the performance of \texttt{Ada-SRGTA-1}, \texttt{Ada-SRGTA-2}, and \texttt{Ada-SRGTA-3} methods on the logistic regression problem using the \texttt{ijcnn1} dataset over line and star networks, respectively, with $n_c=1$ and $p=0.7$. In terms of gradient norm versus stochastic gradient evaluations (``Computations''), adaptive and dynamic sampling consistently outperform fixed sampling. Fixed sampling with large sample sizes incurs a high computational cost per iteration, whereas small sample sizes fail to achieve high accuracy. In terms of communications, fixed sampling with the full sample size ($100\%$) achieves performance comparable to adaptive and dynamic sampling, owing to the relatively small number of iterations required. Adaptive and dynamic sampling exhibit similar overall performance. However, we did not tune the adaptive sampling parameter $\theta$. Moreover, since the data are divided approximately equally among the nodes, the variance levels across nodes may be similar, making a common geometric growth rate for dynamic sampling effective in this setting.

Regarding consensus error, fixed sampling with smaller sample sizes initially achieves lower error because its lower per-iteration computational cost allows more iterations and communication rounds. However, this early advantage is misleading, as the iterates remain far from the solution. By the end of the run, fixed sampling with larger sample sizes achieves consensus errors comparable to those of adaptive and dynamic sampling. Thus, although fixed sampling with small sample sizes may achieve better consensus early on, this does not necessarily translate into better optimization performance, and the proposed adaptive methods achieve competitive consensus error alongside their favorable computational efficiency.

\begin{figure}[!t]
\centering

\begin{subfigure}{\linewidth}
    \centering
    \includegraphics[width=0.66\linewidth,keepaspectratio]{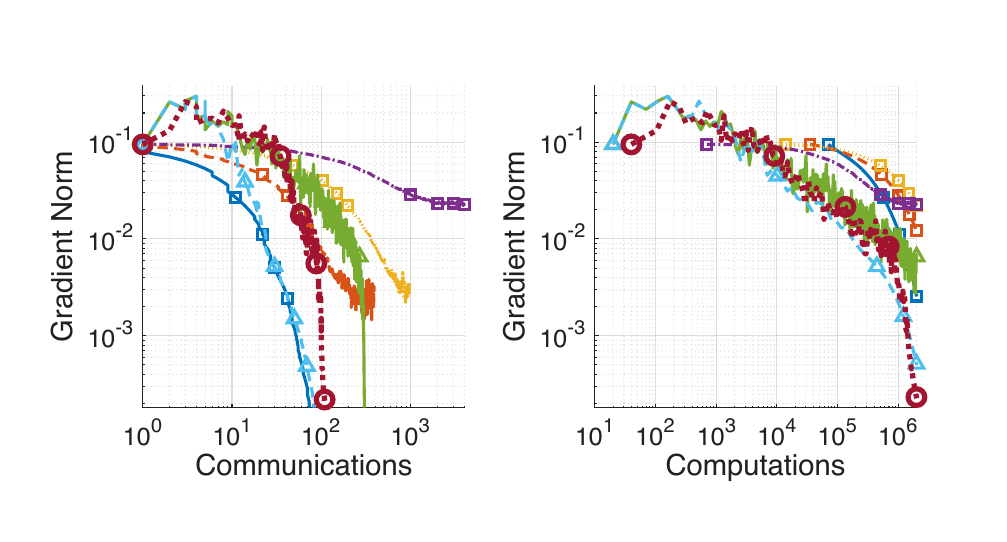}

    \vspace{-6pt}

    \setlength{\fboxsep}{1pt}
    \fbox{%
        \includegraphics[width=0.80\linewidth,keepaspectratio]{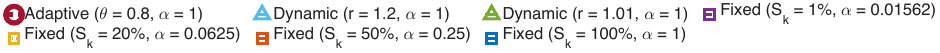}
    }

    \vspace{-3pt}
    \caption{\texttt{Ada-SRGTA-1}}
    \label{fig:ijcnn1_fully_srgta1}
\end{subfigure}

\vspace{-7pt}

\begin{subfigure}{\linewidth}
    \centering

    \begin{minipage}{0.495\linewidth}
        \centering
        \includegraphics[width=\linewidth,keepaspectratio]{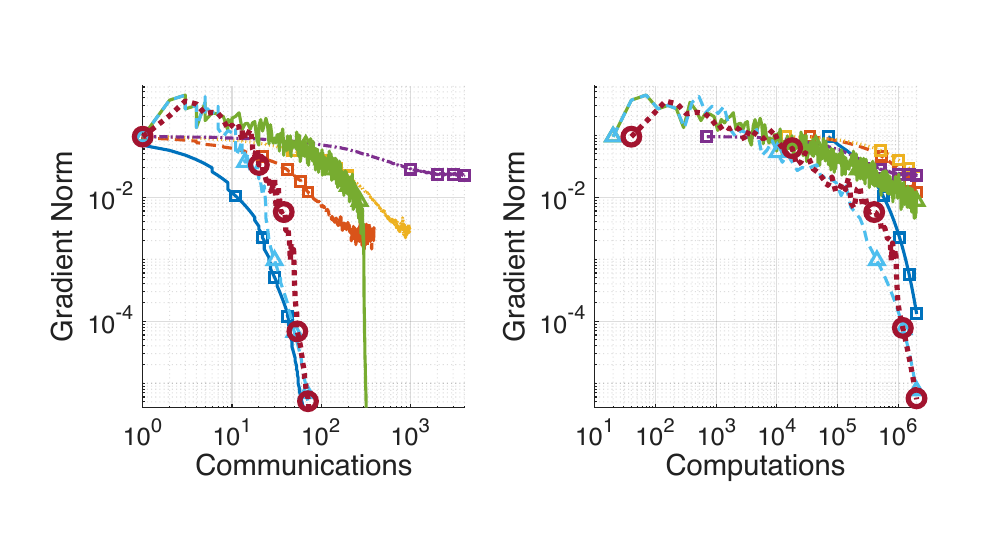}
    \end{minipage}
    \hfill
    \begin{minipage}{0.495\linewidth}
        \centering
        \includegraphics[width=\linewidth,keepaspectratio]{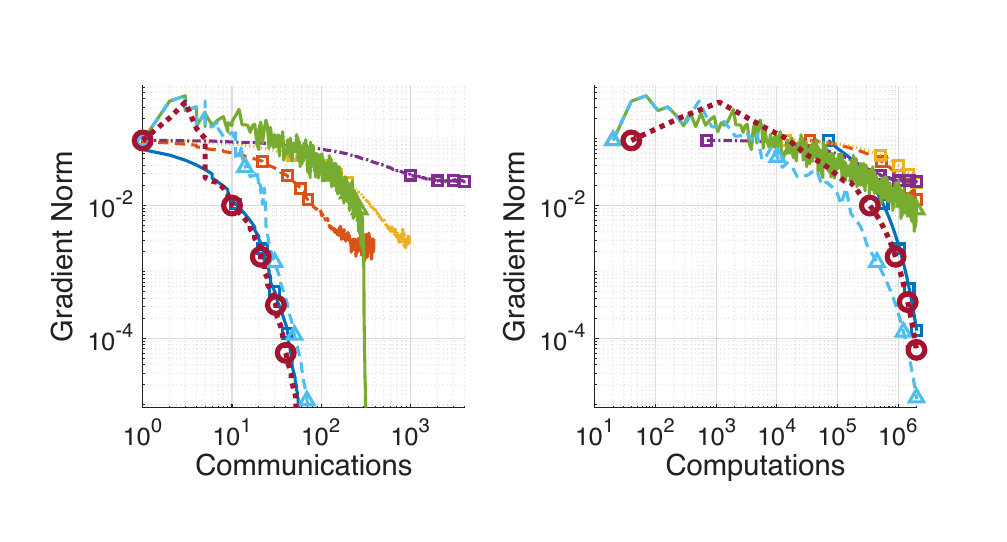}
    \end{minipage}

    \vspace{-6pt}

    \setlength{\fboxsep}{1pt}
    \fbox{%
        \includegraphics[width=0.80\linewidth,keepaspectratio]{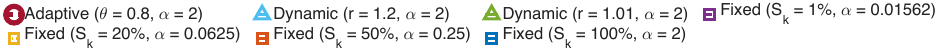}
    }

    \vspace{-3pt}
    \caption{\texttt{Ada-SRGTA-2} (left) and \texttt{Ada-SRGTA-3} (right)}
    \label{fig:ijcnn1_fully_srgta23}
\end{subfigure}

\vspace{-2pt}
\caption{Gradient Norm ($\|\nabla\phi(\bar{x}_k)\|$) versus the number of stochastic gradient evaluations (computations) and communication rounds for all \texttt{Ada-SRGTA} methods on the \texttt{ijcnn1} binary logistic regression problem ($n=10$, $d=22$, and $\sum_{i=1}^n n_i=35,\!000$). The experiments are conducted over a fully connected network ($\beta=0$), with $n_c=1$ and $p=0.7$.}
\label{fig:ijcnn1_fully}
\end{figure}

{\setlength{\emergencystretch}{1em}
Finally, \cref{fig:ijcnn1_fully} shows similar results over a fully connected network, with a few notable differences. The full sample size approach ($100\%$) performs comparably to adaptive sampling and is slightly more efficient in terms of communications, particularly for \texttt{Ada-SRGTA-2} and \texttt{Ada-SRGTA-3}. This advantage arises because the consensus error is zero over a fully connected network \mbox{when communication occurs}, allowing the full sample size method to benefit from behavior similar to deterministic centralized optimization. However, the full sample size method is generally impractical for large-scale stochastic problems. To obtain comparable performance without using full sample sizes, we reduce the adaptive sampling parameter from $\theta=0.9$ to $\theta=0.8$. Although this requires additional parameter tuning, adaptive sampling remains more practical for large-scale problems, whose computational demands are not fully captured by these full sample size logistic regression experiments.
\par}

\subsubsection{Sensitivity Analysis}
\begin{figure}[H]
\centering
\begin{subfigure}{\linewidth}
    \centering
    \includegraphics[width=\linewidth]{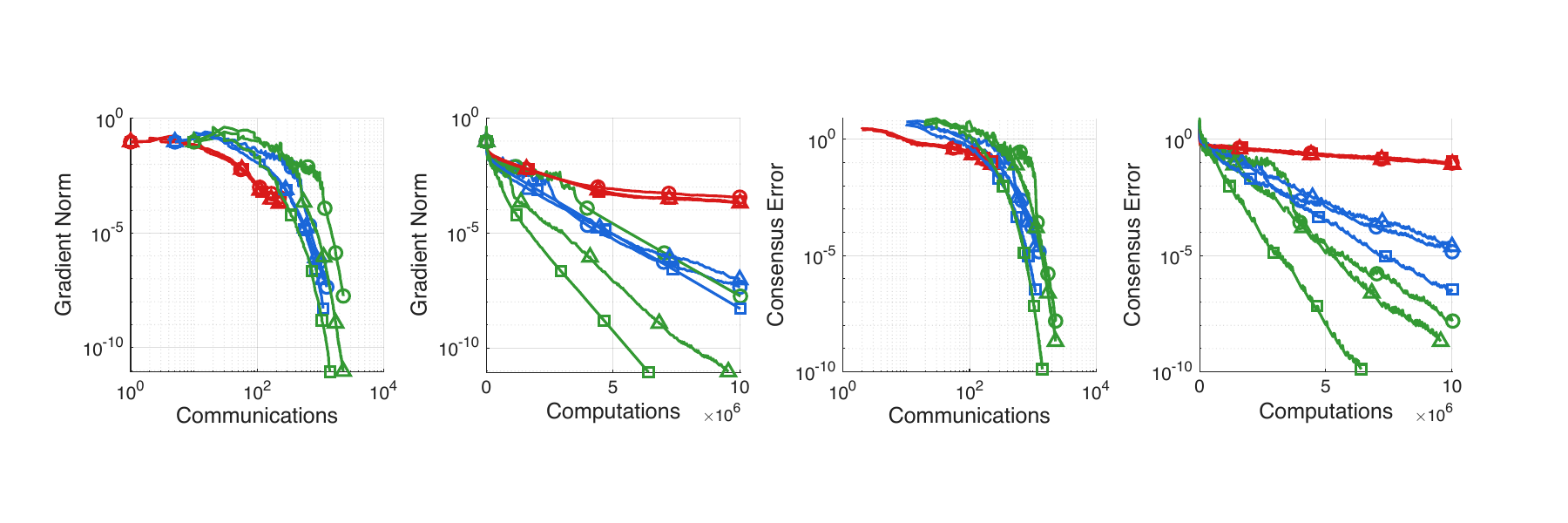}
    \par\vspace{-2em}
    \fbox{\includegraphics[width=0.8\linewidth]{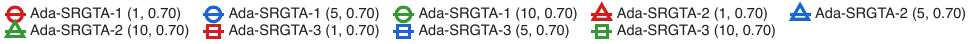}}
    \caption{Sensitivity to the number of communication steps $n_c$.}
    \label{fig:ijcnn1_star_sensitivity_nc}
\end{subfigure}

\par\vspace{2pt}
\begin{subfigure}{\linewidth}
    \centering
    \includegraphics[width=\linewidth]{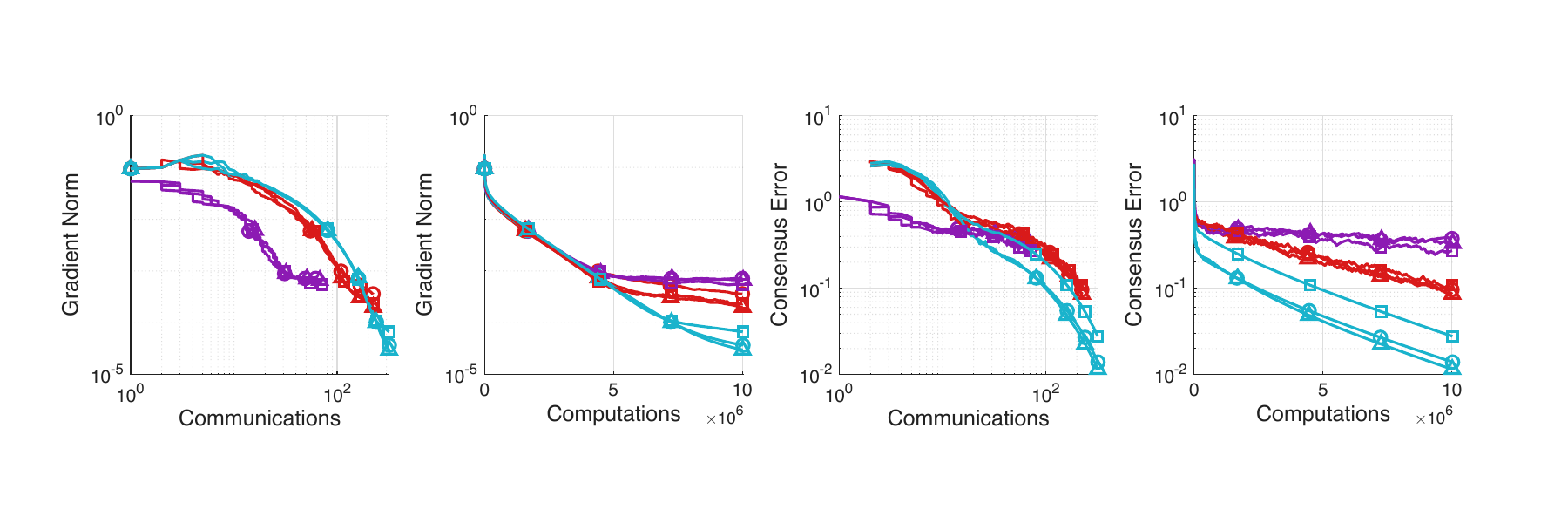}
    \par\vspace{-2em}
    \fbox{\includegraphics[width=0.8\linewidth]{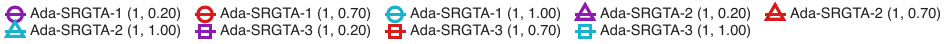}}
    \caption{Sensitivity to the communication probability $p$.}
    \label{fig:ijcnn1_star_sensitivity_p}
\end{subfigure}
\caption{Gradient Norm ($\|\nabla\phi(\bar{x}_k)\|$) and Consensus Error ($\|\xmbf_k-\xbb_k\|$) versus the number of stochastic gradient evaluations (computations) and communication rounds for all \texttt{Ada-SRGTA} methods on the \texttt{ijcnn1} binary logistic regression problem ($n=10$, $d=22$, and $\sum_{i=1}^n n_i=35,\!000$). The experiments are conducted over a star network ($\beta=0.95$), varying $n_c\in\{1,5,10\}$ with $p=0.7$ in (a) and varying $p\in\{1,0.7,0.2\}$ with $n_c=1$ in (b).}
\label{fig:ijcnn1_star_sensitivity}
\end{figure}

We investigate the sensitivity of the \texttt{Ada-SRGTA} methods to the number of communication steps $n_c$, communication probability $p$, and adaptive sampling parameter $\theta$. In \cref{fig:ijcnn1_star_sensitivity_nc}, we vary $n_c$ while keeping $p$ fixed. The second and fourth plots show that increasing $n_c$ improves both the gradient norm and consensus error in terms of computations, but slightly worsens communication efficiency. A similar trade-off arises when varying $p$, as shown in \cref{fig:ijcnn1_star_sensitivity_p}. Increasing $p$ improves both metrics in terms of computations, at the cost of slightly reduced communication efficiency during the initial iterations. This disadvantage is negligible, however, and performance eventually surpasses that obtained with smaller $p$.

\begin{figure}[H]
\centering
\begin{subfigure}{\linewidth}
    \centering
    \includegraphics[width=0.6\linewidth,keepaspectratio]{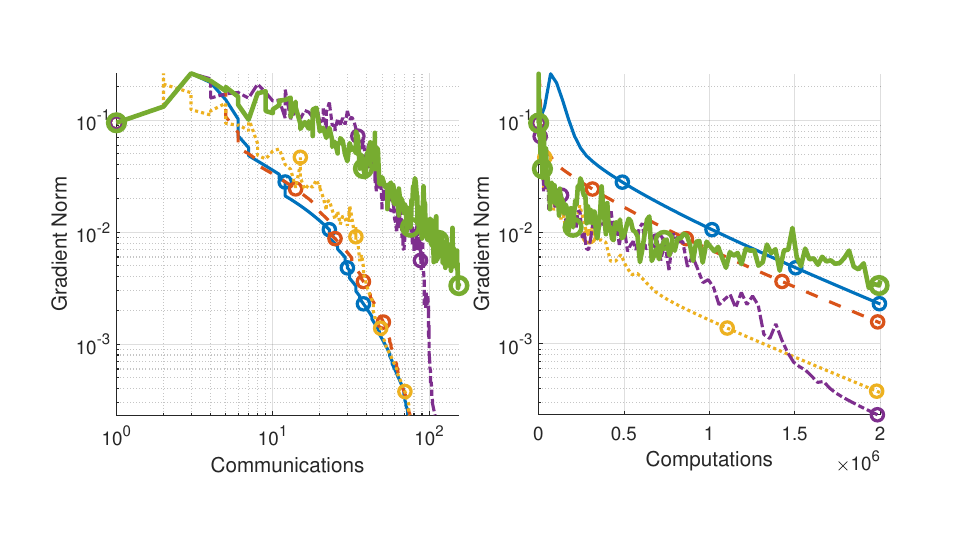}
    \par\vspace{-15pt}
    \fbox{\includegraphics[width=0.7\linewidth,keepaspectratio]{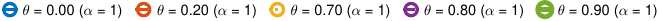}}
    \caption{Sensitivity to the adaptive sampling parameter $\theta$ for \texttt{Ada-SRGTA-1}.}
    \label{fig:ijcnn1_fully_theta_srgta1}
\end{subfigure}

\par\vspace{2pt}
\begin{subfigure}{\linewidth}
    \centering
    \begin{minipage}{0.495\linewidth}
        \centering
        \includegraphics[width=\linewidth,keepaspectratio]{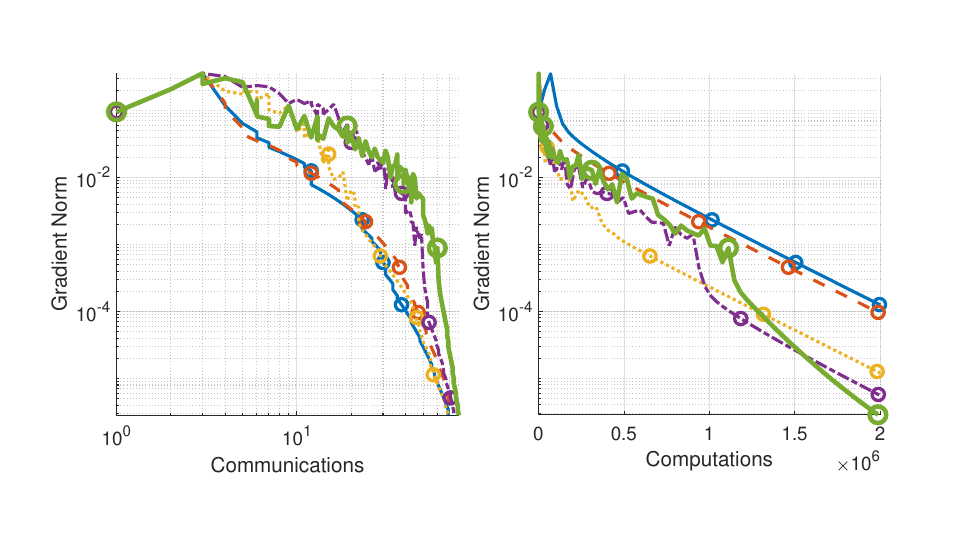}
    \end{minipage}\hfill
    \begin{minipage}{0.495\linewidth}
        \centering
        \includegraphics[width=\linewidth,keepaspectratio]{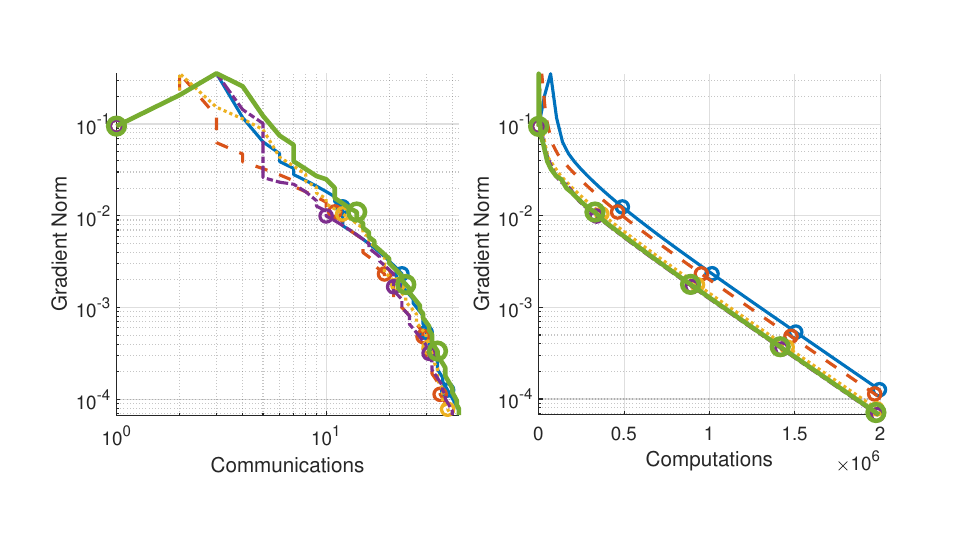}
    \end{minipage}
    \par\vspace{-10pt}
    \fbox{\includegraphics[width=0.7\linewidth,keepaspectratio]{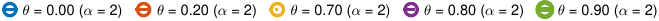}}
    \caption{Sensitivity to the adaptive sampling parameter $\theta$ for \texttt{Ada-SRGTA-2} (left) and \texttt{Ada-SRGTA-3} (right).}
    \label{fig:ijcnn1_fully_theta_srgta23}
\end{subfigure}
\caption{Gradient Norm ($\|\nabla\phi(\bar{x}_k)\|$) versus the number of stochastic gradient evaluations (computations) and communication rounds for all \texttt{Ada-SRGTA} methods on the \texttt{ijcnn1} binary logistic regression problem ($n=10$, $d=22$, and $\sum_{i=1}^n n_i=35,\!000$). The experiments are conducted over a fully connected network ($\beta=0$), with $n_c=1$ and $p=0.7$, varying $\theta\in\{0,0.2,0.7,0.8,0.9\}$ for \texttt{Ada-SRGTA-1} in (a) and for \texttt{Ada-SRGTA-2} and \texttt{Ada-SRGTA-3} in (b).}
\label{fig:ijcnn1_fully_theta_sensitivity}
\end{figure}

We next investigate the sensitivity to $\theta$ on a fully connected network. We consider $\theta\in\{0,0.2,0.7,0.8,0.9\}$; see \cref{fig:ijcnn1_fully_theta_sensitivity}. The results illustrate the trade-off between stochastic gradient accuracy and local computational effort. For \texttt{Ada-SRGTA-1} and \texttt{Ada-SRGTA-2}, smaller $\theta$ generally improves convergence in terms of communications, whereas larger values require more communication rounds to achieve comparable accuracy. This behavior is consistent with \cref{cond:relaxed_norm_test}: smaller $\theta$ imposes a stricter gradient accuracy requirement and typically increases sample sizes, yielding more accurate gradients and fewer communication rounds at the expense of additional computations. Conversely, larger $\theta$ permits smaller sample sizes, but noisier gradients may slow progress per iteration. Consequently, performance in terms of stochastic gradient evaluations is not monotonic in $\theta$, reflecting the competing effects of sample size and iteration progress. The \texttt{Ada-SRGTA-3} method is considerably less sensitive to $\theta$, particularly in terms of computations. In the limiting case $\theta=0$, the adaptive accuracy requirement reduces to the full sample size setting for the finite-sum problem. Overall, $\theta$ balances communication efficiency and local computational effort, with its impact depending on the \texttt{Ada-SRGTA} variant.

\section{Final Remarks}\label{sec:conclusion}
In this paper, we developed an adaptive sampling-based stochastic randomized gradient tracking algorithmic framework (\texttt{Ada-SRGTA}) for stochastic decentralized optimization. The framework allows for multiple communication steps at random, providing flexibility in balancing communication and computation in expectation. It also unifies different communication schemes and recovers existing algorithms as special cases. We incorporated stochastic gradient estimates of local gradients into the algorithm and developed adaptive sampling conditions based on gradient tracking vectors to control the accuracy of the stochastic gradient estimates at each node. We established linear convergence in expectation to a neighborhood of the solution when the relaxation sequences in the adaptive sampling conditions are bounded away from zero, and linear convergence in expectation to the solution when these sequences converge to zero. Furthermore, we established optimal computation and expected communication complexity bounds for the proposed framework. We compared different sampling strategies across different communication schemes and network settings on quadratic and logistic regression problems, and demonstrated the robustness and efficiency of the proposed adaptive sampling schemes.

The proposed framework has several advantages and could be extended in several directions. For example, incorporating line search mechanisms for step size selection, as well as quasi-Newton and Hessian averaging approaches for incorporating curvature information, could further enhance its empirical performance. Moreover, the framework could be extended to more complex problem settings, including constrained optimization, zeroth-order optimization, and directed communication networks.

\bibliographystyle{plain}
\bibliography{mybib}

\clearpage
\appendix
\crefalias{section}{appendix}
\section{Additional Theoretical Results}
\bcorollary
\label{cor:step_cond}
Suppose \cref{assump:mixing_matrix,assump:stochastic_gradients,assump:sc_smooth} hold, and the stochastic gradient estimation error satisfies \cref{cond:relaxed_norm_test}. Consider the specializations of \cref{alg:ada_srgta_theoretical} obtained by choosing the communication matrices according to \cref{tab:srgta_specializations}. If $n_c\geq1$, $0<p<1$, and the following parameter conditions hold for the specializations:

\noindent \texttt{Ada-SRGTA-1}:
\begin{align}
0\leq\theta &< \tfrac{ \mu(1-\eta) }{ (\mu+L)(1-\eta)+2\mu },
\label{eq:theta_srgta1} \\
0<\alpha &< \tfrac{1}{L}\min \bigg\{ (1-\theta)(1-\eta)-2\theta,\tfrac{ 2(\mu-\theta\mu-\theta L)p + 2(\mu+L)\theta + \mu(1-\eta) }{ 2(\mu+L) } \nonumber \\
&\qquad \qquad \qquad \times \left( \sqrt{ 1+ \tfrac{ 4(1-\eta) \left[ (\mu-\theta\mu-\theta L)(1-\eta)-2\mu\theta \right] (\mu+L) }{ \left[ 2(\mu-\theta\mu-\theta L)p + 2(\mu+L)\theta + \mu(1-\eta) \right]^2 } } -1 \right) \bigg\},
\label{eq:alpha_srgta1}
\end{align}

\noindent \texttt{Ada-SRGTA-2}:
\begin{align}
0\leq\theta &< \tfrac{ \mu(1-\eta) }{ (\mu+L)(1-\eta)+2\mu },
\label{eq:theta_srgta2} \\
0<\alpha &< \tfrac{1}{L}\min \bigg\{ (1-\theta)(1-\eta)-2\theta, \tfrac{ 2(\mu-\theta\mu-\theta L)\eta p + 2(\mu+L)\eta\theta + \mu(1-\eta) }{ 2\eta (\mu+L) } \nonumber \\
&\qquad \qquad \qquad \times\left( \sqrt{ 1+ \tfrac{ 4(1-\eta) \left[ (\mu-\theta\mu-\theta L)(1-\eta)-2\mu\theta \right] (\mu+L)\eta }{ \left[ 2(\mu-\theta\mu-\theta L)\eta p + 2(\mu+L)\eta\theta + \mu(1-\eta) \right]^2 } } -1 \right) \bigg\},
\label{eq:alpha_srgta2}
\end{align}

\noindent \texttt{Ada-SRGTA-3}:
\begin{align}
0\leq\theta &< \tfrac{ \mu(1-\eta) }{ (\mu+L)(1-\eta)+\mu(1+\eta) },
\label{eq:theta_srgta3} \\
0<\alpha &< \tfrac{1}{L}\min \Bigg\{ 1, \tfrac{ (1-\theta)(1-\eta)-(1+\eta)\theta }{ \eta }, \tfrac{ 2(\mu-\theta\mu-\theta L)\eta p\beta^{n_c} + (\mu+L)(1+\eta)\eta\theta + \mu(1-\eta)\eta }{ 2\eta^2(\mu+L) } \nonumber \\
&\qquad \qquad \qquad \times\left( \sqrt{ 1+ \tfrac{ 4(1-\eta) \left[ (\mu-\theta\mu-\theta L)(1-\eta) -\mu\theta(1+\eta) \right] (\mu+L)\eta^2 }{ \left[ 2(\mu-\theta\mu-\theta L)\eta p\beta^{n_c} + (\mu+L)(1+\eta)\eta\theta + \mu(1-\eta)\eta \right]^2 } } -1 \right) \Bigg\},
\label{eq:alpha_srgta3}
\end{align}
where $\eta=p\beta^{n_c}+(1-p)$. Then $\rho(P_i(n_c,p,\theta))<1$ for each $i\in\{1,2,3\}$, where $P_i(n_c,p,\theta)$ is defined in \cref{cor:srgta_cases}.

\ecorollary

\bproof
The conditions of \cref{thm:lin_conv} are satisfied for each of the three methods. In particular, $0<p<1$ and $\beta<1$ imply $\eta>0$, and hence the matrices $P_1(n_c,p,\theta)$, $P_2(n_c,p,\theta)$, and $P_3(n_c,p,\theta)$ are irreducible. The stated conditions are then obtained by substituting the corresponding values of $\beta_1$, $\beta_2$, $\beta_3$, and $\beta_4$ into the bounds in \cref{thm:lin_conv}. For \texttt{Ada-SRGTA-1} and \texttt{Ada-SRGTA-2}, the restriction $\alpha<1/L$ is redundant and can therefore be omitted from the step size bound, since $\frac{(1-\theta)(1-\eta)-2\theta}{L} \leq \frac{1}{L}$.
\eproof
The corresponding linear convergence results in \cref{thm:lin_conv}, either to a neighborhood of the solution or to the solution itself, also hold for each of the three methods under the respective choices of the sequence $\{\gamma_k\}$. The results follow by substituting the corresponding value of $\eta_4$ into the definition of $c_5$ in \eqref{eq:def_consts_5}.

\clearpage
\section{Additional Numerical Results}
\label{sec:apndx_num}

\begin{figure}[H]
\centering

\begin{subfigure}{1.0\linewidth}
    \centering
    \includegraphics[width=\linewidth]{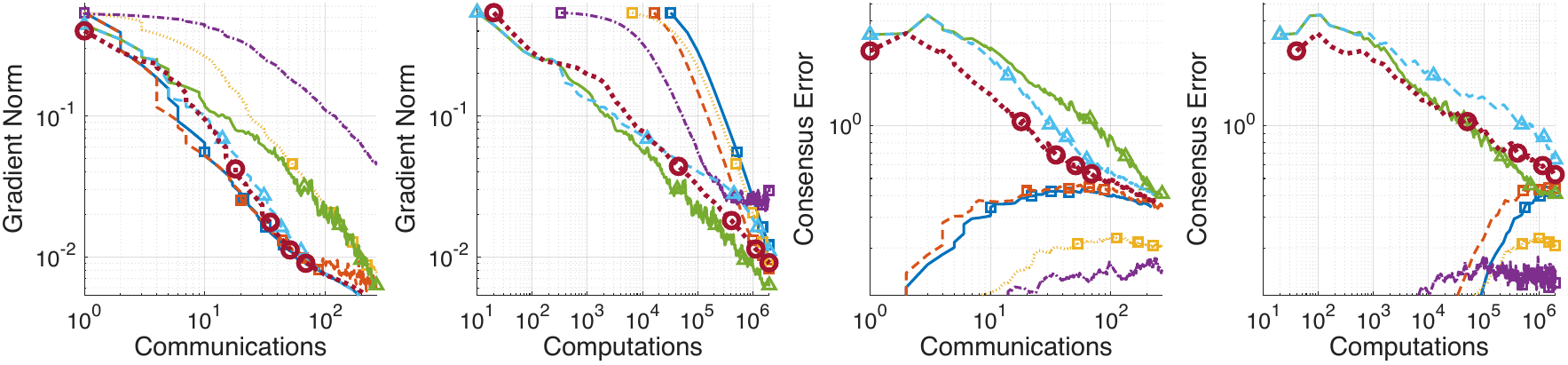}
    \caption{\texttt{Ada-SRGTA-1}}
\end{subfigure}

\begin{subfigure}{1.0\linewidth}
    \centering
    \includegraphics[width=\linewidth]{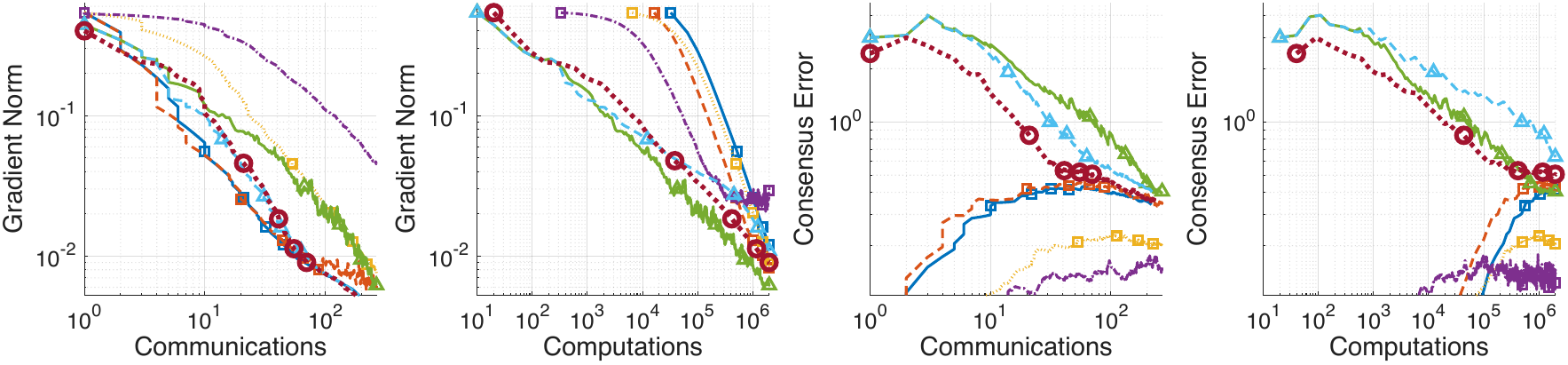}
    \caption{\texttt{Ada-SRGTA-2}}
\end{subfigure}

\begin{subfigure}{1.0\linewidth}
    \centering
    \includegraphics[width=\linewidth]{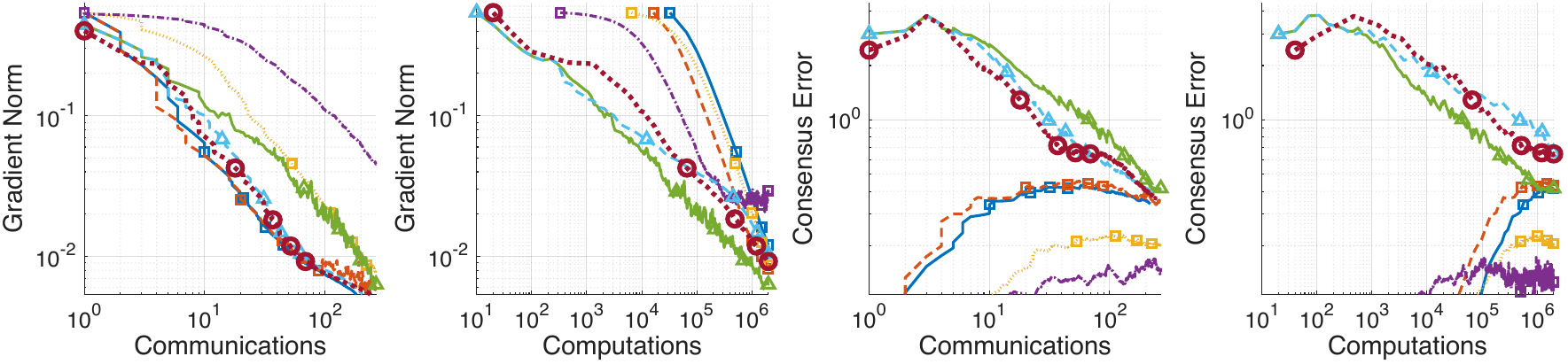}
    \caption{\texttt{Ada-SRGTA-3}}
\end{subfigure}

\vspace{1em}

\begin{subfigure}{1.0\linewidth}
    \centering
    \setlength{\fboxsep}{1pt}   
    \fbox{\includegraphics[width=\dimexpr\linewidth-2\fboxsep-2\fboxrule\relax]{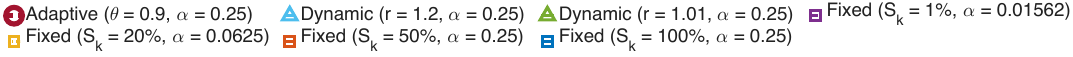}}
\end{subfigure}

\caption{Gradient Norm ($\|\nabla\phi(\bar{x}_k)\|$) and Consensus Error ($\|\xmbf_k-\xbb_k\|$) versus the number of stochastic gradient evaluations (computations) and communication rounds for all \texttt{Ada-SRGTA} methods on the \texttt{a9a} binary logistic regression problem ($n=10$, $d=123$, and $\sum_{i=1}^n n_i=32,\!561$). The experiments are conducted over a line network ($\beta=0.998$), with $n_c=1$ and $p=0.7$.}
\label{fig:a9a_line}
\end{figure}

\begin{figure}[H]
\centering
\captionsetup[subfigure]{skip=9pt}

\begin{subfigure}{1.0\linewidth}
    \centering
    \includegraphics[width=\linewidth]{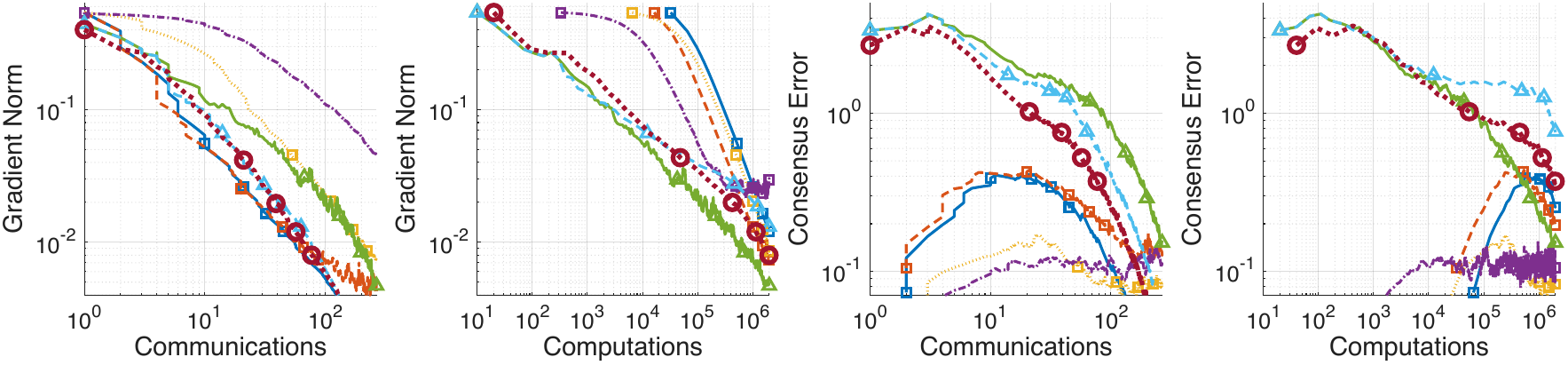}
    \par\vspace{4pt}

    \setlength{\fboxsep}{1pt}
    \fbox{\includegraphics[width=\dimexpr\linewidth-2\fboxsep-2\fboxrule\relax]{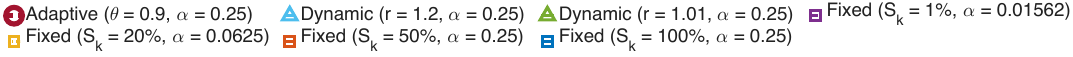}}
    \caption{\texttt{Ada-SRGTA-1}}
\end{subfigure}

\begin{subfigure}{1.0\linewidth}
    \centering
    \includegraphics[width=\linewidth]{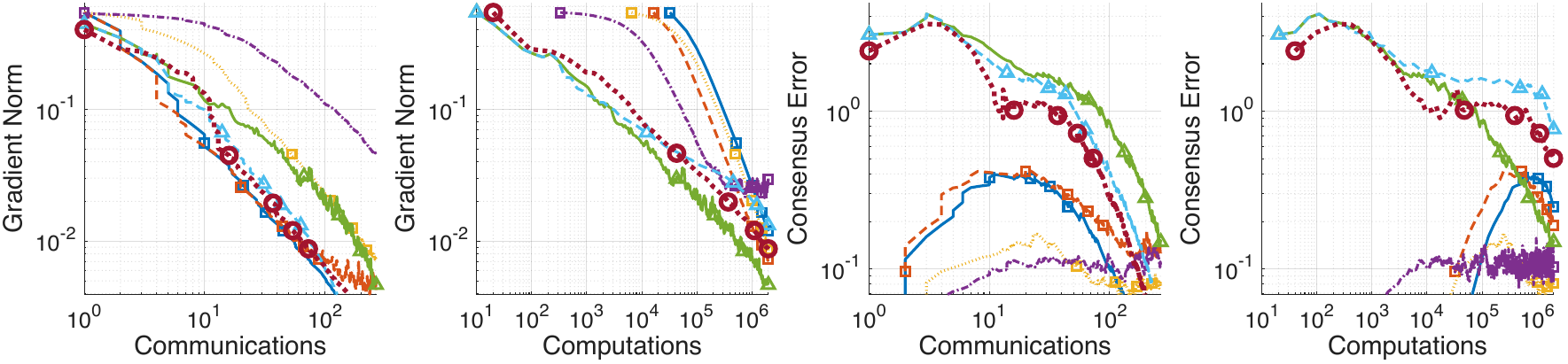}
    \par\vspace{4pt}

    \setlength{\fboxsep}{1pt}
    \fbox{\includegraphics[width=\dimexpr\linewidth-2\fboxsep-2\fboxrule\relax]{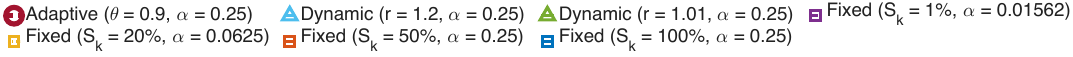}}
    \caption{\texttt{Ada-SRGTA-2}}
\end{subfigure}

\begin{subfigure}{1.0\linewidth}
    \centering
    \includegraphics[width=\linewidth]{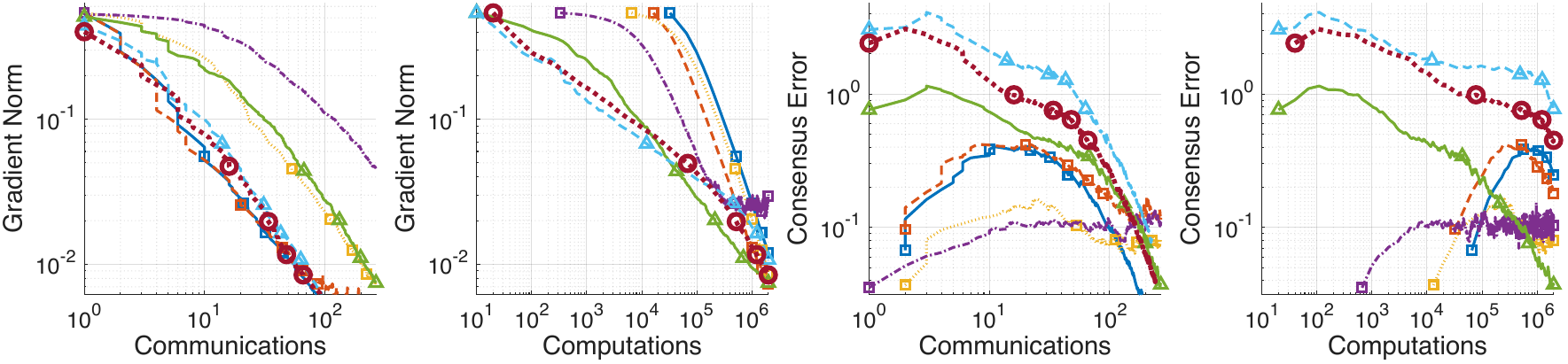}
    \par\vspace{4pt}

    \setlength{\fboxsep}{1pt}
    \fbox{\includegraphics[width=\dimexpr\linewidth-2\fboxsep-2\fboxrule\relax]{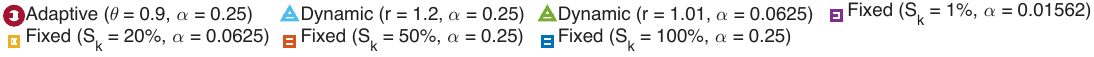}}
    \caption{\texttt{Ada-SRGTA-3}}
\end{subfigure}

\caption{Gradient Norm ($\|\nabla\phi(\bar{x}_k)\|$) and Consensus Error ($\|\xmbf_k-\xbb_k\|$) versus the number of stochastic gradient evaluations (computations) and communication rounds for all \texttt{Ada-SRGTA} methods on the \texttt{a9a} binary logistic regression problem ($n=10$, $d=123$, and $\sum_{i=1}^n n_i=32,\!561$). The experiments are conducted over a star network ($\beta=0.95$), with $n_c=1$ and $p=0.7$.}
\label{fig:a9a_star}
\end{figure}

\begin{figure}[!t]
\centering

\begin{subfigure}{\linewidth}
    \centering
    \includegraphics[width=0.66\linewidth,keepaspectratio]{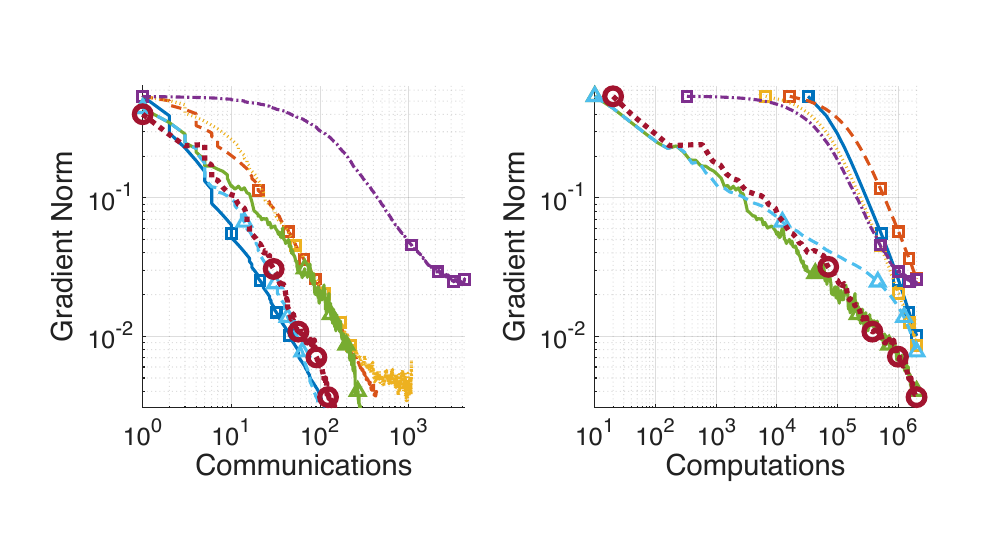}

    \vspace{-6pt}

    \setlength{\fboxsep}{1pt}
    \fbox{%
        \includegraphics[width=0.80\linewidth,keepaspectratio]{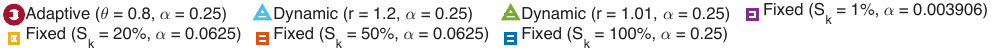}
    }

    \vspace{-3pt}
    \caption{\texttt{Ada-SRGTA-1}}
    \label{fig:a9a_fully_srgta1}
\end{subfigure}

\vspace{-7pt}

\begin{subfigure}{\linewidth}
    \centering

    \begin{minipage}{0.495\linewidth}
        \centering
        \includegraphics[width=\linewidth,keepaspectratio]{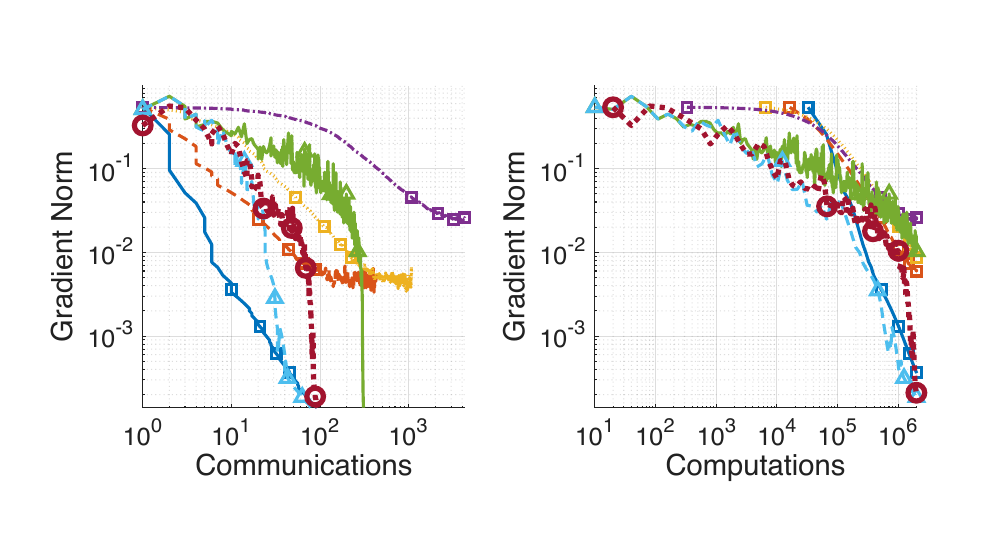}
    \end{minipage}
    \hfill
    \begin{minipage}{0.495\linewidth}
        \centering
        \includegraphics[width=\linewidth,keepaspectratio]{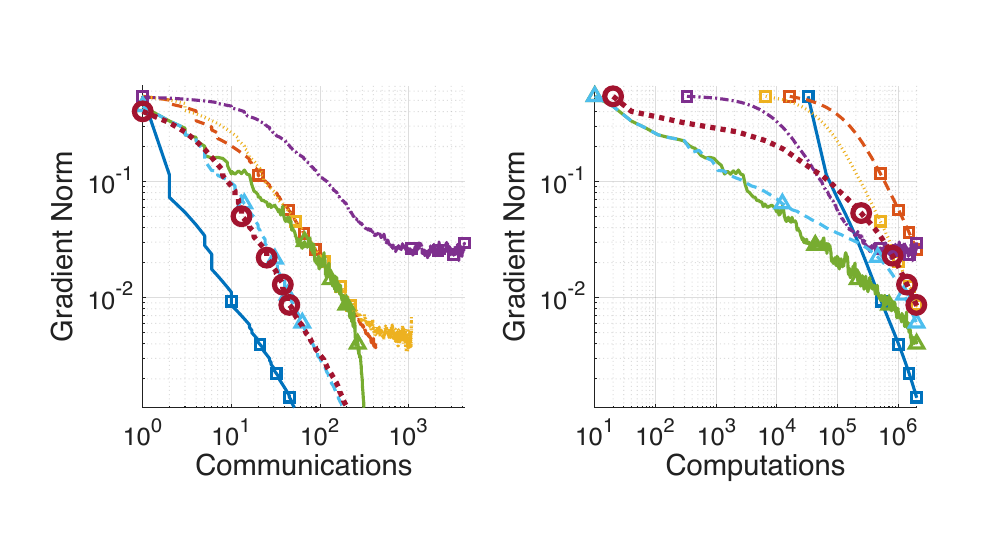}
    \end{minipage}

    \vspace{-6pt}

    \setlength{\fboxsep}{1pt}
    \fbox{%
        \includegraphics[width=0.80\linewidth,keepaspectratio]{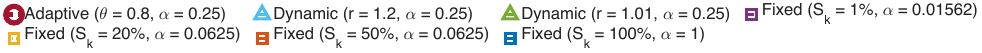}
    }

    \vspace{-3pt}
    \caption{\texttt{Ada-SRGTA-2} (left) and \texttt{Ada-SRGTA-3} (right)}
    \label{fig:a9a_fully_srgta23}
\end{subfigure}

\vspace{-2pt}
\caption{Gradient Norm ($\|\nabla\phi(\bar{x}_k)\|$) versus the number of stochastic gradient evaluations (computations) and communication rounds for all \texttt{Ada-SRGTA} methods on the \texttt{a9a} binary logistic regression problem ($n=10$, $d=123$, and $\sum_{i=1}^n n_i=32,\!561$). The experiments are conducted over a fully connected network ($\beta=0$), with $n_c=1$ and $p=0.7$.}
\label{fig:a9a_fully}
\end{figure}

We report additional results for binary logistic regression on the \texttt{a9a} dataset, using the experimental setup described in \cref{sec:experimental_setup} and \cref{sec:logistic}. The results for the line, star, and fully connected networks are shown in \cref{fig:a9a_line,fig:a9a_star,fig:a9a_fully}, respectively.\footnote{Separate legends are provided in \cref{fig:a9a_star} because the tuned step sizes ($\alpha$) differ across the
\texttt{Ada-SRGTA} variants.}

\clearpage

\clearpage

\end{document}